\pdfoutput=1
\documentclass[11pt,a4paper]{amsart}
\usepackage{combelow}
\usepackage[T1]{fontenc}
\usepackage[utf8]{inputenc}
\usepackage{lmodern}
\usepackage[expansion=false]{microtype}
\usepackage[margin=25mm,headheight=14pt]{geometry}
\usepackage{amsmath,amssymb,amsthm,mathtools}
\usepackage{booktabs,array,longtable,enumitem,needspace}
\usepackage{xcolor}
\usepackage[colorlinks=true,linkcolor=blue!40!black,citecolor=blue!40!black,urlcolor=blue!40!black]{hyperref}
\hypersetup{pdftitle={Nonexistence of weakly lim Cohen-Macaulay sequences},pdfauthor={Cristian Anghel and Filip Chindea},pdfkeywords={weakly lim Cohen-Macaulay sequences, Euler characteristic, Koszul homology, systems of parameters, local cohomology, signature, Bogomolov inequality, Horrocks splitting criterion, rational actions}}
\setlist{itemsep=3pt,topsep=5pt}
\newtheorem{theorem}{Theorem}[section]
\newtheorem{proposition}[theorem]{Proposition}
\newtheorem{lemma}[theorem]{Lemma}
\newtheorem{corollary}[theorem]{Corollary}
\newtheorem{introthm}{Theorem}

\theoremstyle{definition}
\newtheorem{definition}[theorem]{Definition}
\theoremstyle{remark}
\newtheorem{remark}[theorem]{Remark}
\newtheorem{example}[theorem]{Example}
\newcommand{\CC}{\mathbf C}
\newcommand{\QQ}{\mathbf Q}
\newcommand{\ZZ}{\mathbf Z}
\newcommand{\PP}{\mathbf P}
\newcommand{\OO}{\mathcal O}
\newcommand{\HH}{\mathrm H}
\newcommand{\mm}{\mathfrak m}
\newcommand{\nn}{\mathfrak n}
\newcommand{\rk}{\operatorname{rk}}
\newcommand{\Hom}{\operatorname{Hom}}
\newcommand{\Tor}{\operatorname{Tor}}
\newcommand{\depth}{\operatorname{depth}}
\newcommand{\coker}{\operatorname{coker}}
\newcommand{\im}{\operatorname{im}}
\newcommand{\Fbar}{\overline{\mathbf F}_p}
\newcommand{\Err}{\mathcal E}
\newcommand{\sA}{\mathcal A}
\newcommand{\sG}{\mathcal G}
\newcommand{\sU}{\mathcal U}
\newcommand{\sV}{\mathcal V}
\newcommand{\HHom}{\mathcal{H}\!\mathit{om}}
\newcommand{\col}{\operatorname{col}}
\newcommand{\ev}{\operatorname{ev}}
\newcommand{\ins}{\operatorname{ins}}
\newcommand{\cs}{c_\sigma}
\newcommand{\ch}{\operatorname{ch}}
\newcommand{\Ext}{\operatorname{Ext}}
\newcommand{\ord}{\operatorname{ord}}

\newcommand{\Cend}{C_{\rm end}}
\newcommand{\Derr}{\Delta_{\rm err}}
\newcommand{\nL}{\nn_\Lambda}
\newcommand{\su}{\mathsf u}
\newcommand{\sv}{\mathsf v}
\newcommand{\Tr}{\operatorname{Tr}}
\newcommand{\Frac}{\operatorname{Frac}}
\allowdisplaybreaks[2]
\title[Weakly lim Cohen--Macaulay sequences]{Nonexistence of weakly lim Cohen--Macaulay sequences}
\author{Cristian Anghel}
\address{Simion Stoilow Institute of Mathematics of the Romanian Academy (IMAR), 21 Calea Grivi\cb{t}ei, 010702 Bucharest, Romania}
\email{cristian.anghel@imar.ro}
\author{Filip Chindea}
\address{Simion Stoilow Institute of Mathematics of the Romanian Academy (IMAR), 21 Calea Grivi\cb{t}ei, 010702 Bucharest, Romania}
\email{fchindea@imar.ro}
\date{17 December 2026}
\subjclass[2020]{Primary 13C14, 14J60; Secondary 13D45, 13D02, 13H15, 14F06, 14J29}
\keywords{weakly lim Cohen--Macaulay sequences, Euler characteristic, Koszul homology, systems of parameters, local cohomology, signature, Bogomolov inequality, Horrocks splitting criterion, rational actions}
\begin{document}

\begin{abstract}
Let $Y$ be a smooth connected complex projective surface and $H$ an
ample globally generated divisor with $H^2<K_Y^2-8\chi(\OO_Y)$. We
show that the completion $B$ of the section ring of $(Y,H)$ at its
vertex admits no weakly lim Cohen--Macaulay sequence. More precisely,
let $A\subset B$ be the linear Noether normalization given by three
sections of $\OO_Y(H)$ with no common zero. Then every finite
$B$-module $M$ needs at least $(H^2+\eta)\rk_B M$ generators over $A$,
for some $\eta>0$ independent of $M$. This covers modules of depth
one, where Koszul homology groups may cancel, and the obstruction is already visible modulo a fixed
power of the parameter ideal. The same holds for cones over polarized
smooth projective varieties of any dimension whose surface sections
satisfy this inequality. For these cones the first partial Euler
characteristic is at least a positive multiple of the number of
generators, uniformly in the module and the parameters, and a
weighted sum of local cohomology lengths is bounded below linearly in
the rank. The surface
cones are three-dimensional counterexamples to a conjecture of
Hochster~\cite[Conjecture~10.1]{Ho} in equal characteristic zero. Arithmetic transfer
gives counterexamples in mixed characteristic $(0,p)$ for all primes
$p$ and all dimensions at least four. For surfaces, Taylor
coefficients of lifted matrices give maps between twists of
torsion-free sheaves on $Y$ that induce zero on first cohomology;
using Horrocks' criterion, we compare them with a lower bound given by
the signature. In higher dimension we transfer the estimate across an
algebra map with finite-length kernel and cokernel and compare two
parameter ideals in a double Koszul complex. On Hirzebruch--Kummer
surfaces of Anghel~\cite{An1} we find very ample polarizations whose
signature-to-degree ratio tends to one from above while
$K_Y\cdot H/H^2$ tends to infinity.
\end{abstract}
\maketitle
\tableofcontents

\section{Introduction}\label{sec:intro}

\subsection{Weakly lim Cohen--Macaulay sequences}
Let $T$ be a Noetherian local domain and fix a system of parameters
$\mathbf y$. Is there a sequence of finite $T$-modules $M_j$ of
dimension $\dim T$ for which
\[
  \frac{\ell_T(M_j/(\mathbf y)M_j)}{e_{\mathbf y}(M_j)}
  \longrightarrow 1 \,?
\]
Hochster conjectures a positive answer for complete local domains with
algebraically closed residue field \cite[Conjecture~10.1]{Ho}, with no
hypothesis on the characteristic. He introduces it as a weakening of
his mixed-characteristic Conjecture~5.2, and \cite[Conjecture~13.1]{Ho}
restates it in mixed characteristic. In positive characteristic the
sequences of Frobenius roots of \cite[Theorem~5.1]{Ho} give a positive
answer. We compute
$e_{\mathbf y}(M)$ in dimension $h=\dim T$, as $h!$ times the
coefficient of $t^h$ in the polynomial giving
$\ell_T(M/(\mathbf y)^t M)$ for $t\gg0$. Thus modules of smaller
dimension have multiplicity zero. We therefore
require $\dim M_j=\dim T$, as in \cite[Section~10, after~($\dagger$)]{Ho},
\cite[Definition~2.2]{Ma} and \cite[Section~1]{PaperI}. If multiplicity were taken in the dimension
of the module instead, the constant sequence of residue fields would
give ratio one. Our counterexamples have residue field $\CC$ in
characteristic zero and $\Fbar$ in mixed characteristic.

For a module $M$ of full dimension, the difference
$\ell_T(M/(\mathbf y)M)-e_{\mathbf y}(M)$ is the first partial Euler
characteristic of its Koszul complex,
\[
 \chi_1(\mathbf y;M)=\sum_{i\ge1}(-1)^{i-1}\ell_T H_i(\mathbf y;M).
\]
Write $\nu_T(M)$ for the minimal number of generators of $M$. A
sequence of nonzero finite modules $M_j$ of dimension $\dim T$ is
\emph{weakly lim Cohen--Macaulay} if
$\chi_1(\mathbf y;M_j)/\nu_T(M_j)\to0$. This condition does not
depend on $\mathbf y$ \cite[Definition~2.2, Lemma~2.4 and
Proposition~2.6]{Ma}.
For an \emph{ordinary} lim Cohen--Macaulay sequence each positive
Koszul homology length must be $o(\nu_T(M_j))$
\cite[Definition~1.1 and Theorem~4.6]{BHM}. If $\dim M<\dim T$, the
full Koszul Euler characteristic vanishes, so
$\chi_1(\mathbf y;M)=\ell_T(M/(\mathbf y)M)\ge\nu_T(M)$. Thus the terms
of an ordinary sequence have full dimension eventually, and the
ordinary condition implies the weak one after deleting finitely many
terms. The converse fails already over $\Bbbk[[x,y]]$
\cite[paragraph before Conjecture~10.1]{Ho}, see also
\cite[Remark~2.3]{Ma}. In \cite{PaperI} we showed that the completed
cones considered here admit no ordinary lim Cohen--Macaulay
sequence under an additional condition on the slope, and transferred
this to mixed characteristic; this disproves the existence conjecture
for ordinary sequences \cite[Theorems~1.3 and~7.2]{PaperI}. The present
paper treats the weak condition.

The distinction matters already in dimension three. If $M$ is
torsion-free over a three-dimensional local domain, then
$H_3(\mathbf y;M)=0$ and
\[
 \chi_1(\mathbf y;M)=\ell_T H_1(\mathbf y;M)-\ell_T H_2(\mathbf y;M).
\]
In depth one both lengths can be large while their difference stays
small; in the example of Appendix~\ref{hull:section}, over
$\Bbbk[[x,y,z]]$, they are $j+3$ and $j+1$. A lower bound on the larger of the two, such as
\cite[Proposition~4.3]{PaperI}, allows this cancellation. On the
cones considered here we bound the difference itself. This resolves,
for these surfaces, the depth-one case left open in
\cite[Sections~1.4 and~8.1, Remark~7.6]{PaperI}.

\subsection{Results}
Let $Y$ be a smooth connected complex projective surface and $H$ an
ample globally generated divisor. Put
\[
 d=H^2,\qquad
 \sigma=K_Y^2-8\chi(\OO_Y)=\tfrac13\bigl(K_Y^2-2c_2(Y)\bigr),\qquad
 \lambda=K_Y\cdot H/d .
\]
Thus $\sigma$ is the signature of the underlying four-manifold. Let
$R=\bigoplus_{j\ge0}H^0(Y,\OO_Y(jH))$ be the full section ring,
$\mm=R_+$ its vertex and $B$ the completion of $R_\mm$. We do not
assume that $R$ is generated in degree one.

Choose three sections $x_0,x_1,x_2$ of $\OO_Y(H)$ with no common zero;
a general triple will do. Write $\mathbf x=(x_0,x_1,x_2)$ and
$S=\CC[\mathbf x]$. The sections define a finite flat morphism
$f\colon Y\to\PP^2$ of degree $d$, and a linear Noether normalization
\[
 A=\CC[[x_0,x_1,x_2]]\subset B,\qquad \rk_A B=d,\qquad
 \nn=(x_0,x_1,x_2)A
\]
(Lemma~\ref{lem:proj}). A $B$-module of rank $r$ therefore needs at
least $dr$ generators over $A$. Our main result bounds the number of
additional generators from below.

\begin{introthm}[Linear Euler gap]\label{thm:main}
If $\sigma>d$, there exists $\eta>0$, depending only on the polarized
surface and the span of $x_0,x_1,x_2$ (by Theorem~\ref{thm:higher}(a),
it can be chosen independently of the sections), such that every finite
$B$-module $M$ satisfies
\[
 \chi_1(\mathbf x;M)=\nu_A(M)-d\,\rk_B M\ \ge\ \eta\,\rk_B M.
\]
\end{introthm}

\begin{introthm}[Nonexistence]\label{thm:nonexist}
If $\sigma>d$, neither $B$ nor $R_{\mathfrak m}$ admits a weakly lim
Cohen--Macaulay sequence. More precisely, there is an $\varepsilon>0$
such that, for either local ring $T$ and every system of parameters
$\mathbf y$ of $T$,
\[
 \chi_1(\mathbf y;M)\ge\varepsilon\,\nu_T(M)
 \qquad\text{for every finite $T$-module $M$.}
\]
The same holds over $R$ in the graded sense, with homogeneous
parameters, minimal homogeneous generator counts and total
$\CC$-dimensions of Koszul homology.
\end{introthm}

Theorems~\ref{thm:main} and~\ref{thm:nonexist} hold in every depth,
and the constant in Theorem~\ref{thm:nonexist} does not depend on the
system of parameters.
They remove the numerical hypothesis on $\lambda$ from the ordinary
local nonexistence result \cite[Theorem~1.3]{PaperI}. When $\sigma>d$,
Theorem~\ref{thm:main} also gives
$\ell_B\HH^2_\mm(M)\ge\eta\rk_BM$ for every finite $B$-module $M$
(Corollary~\ref{cor:mcm}(b)), and $B$ has no nonzero finite maximal
Cohen--Macaulay module (Corollary~\ref{cor:mcm}(a);
Theorem~\ref{thm:exact} gives a direct proof), whereas
\cite[Theorem~1.2]{OAI} excludes small Cohen--Macaulay modules when
$\sigma>2d$. Since a weakly lim Ulrich sequence
\cite[Definition~2.9]{Ma} is in particular weakly lim Cohen--Macaulay,
$B$ and $R_{\mathfrak m}$ admit no weakly lim Ulrich sequence either, so
Ma's route to Lech's conjecture through such sequences
\cite[Theorem~2.11]{Ma} is not available for them; such sequences were
already known not to exist over certain two-dimensional complete local
domains
\cite{Yh}. Our argument does not show that the
coefficient $(\sigma-d)/8$ of \cite[Section~8.3, Question~(1)]{PaperI}
works in the bound of Corollary~\ref{cor:mcm}(b) under the sole
assumption $\sigma>d$.

The three families of Hirzebruch--Kummer surfaces studied by
Anghel~\cite{An1} illustrate the role of the slope hypothesis. For the
Hesse, dual Hesse and complete quadrangle arrangements,
Theorem~\ref{thm:nonexist} applies throughout the ranges where
$d<\sigma$, listed in the table of Section~\ref{subsec:standard}
(compare \cite[Section~5.4, Table~1]{PaperI}). In
Proposition~\ref{prop:nearboundary} we vary the polarization in each
family so that $\sigma/d$ tends to one from above while $\lambda$ tends
to infinity, with $\sigma/d-1=O(m^{-2})$, where $m$ is the exponent of
the cover. Pulling back line bundles from a curve improves the error
to order $m^{-4}$ for Hesse and $m^{-3}$ for the other two families,
and no line bundle on the chosen rays does better
(Remark~\ref{rem:three-rays}; for Hesse and the complete quadrangle the
construction of the curve maps is only sketched there). Proposition~\ref{prop:other-covers}
extends the construction to other line arrangements.

\begin{introthm}[Mixed characteristic]\label{thm:mixed}
For each prime $p$ and each $h\ge4$, there is a complete normal local
domain $T_{p,h}$ of dimension $h$ and mixed characteristic $(0,p)$
with residue field $\Fbar$ that admits no weakly lim Cohen--Macaulay
sequence. One can choose these rings and systems of parameters
$\mathbf y_{p,h}$ so that, for a single $\eta_0>0$ and all $p,h$,
\[
 \chi_1(\mathbf y_{p,h};U)\ge \eta_0\,\rk_{T_{p,h}} U
 \quad\text{and}\quad
 \chi_1(\mathbf y_{p,h};U)\ge \frac{\eta_0}{1080+\eta_0}\,\nu_{T_{p,h}}(U)
\]
for every finite $T_{p,h}$-module $U$.
\end{introthm}

Theorem~\ref{thm:nonexist} supplies the hypothesis of the weak form of
the arithmetic transfer in \cite[Theorem~7.2]{PaperI}; although
\cite[Proposition~7.7]{PaperI} is stated for ordinary sequences, its
proof adds formal variables in the same way for weak ones. In
Section~\ref{subsec:transfer} we carry out this transfer directly from
Theorem~\ref{thm:main}, which gives the inequalities above. For every
prime we use the same three
rational sections on the exponent-six surface associated with the
complete quadrangle \cite[Section~7.2]{An1}; this gives a uniform
constant. We obtain these inequalities only for the systems of parameters
$\mathbf y_{p,h}$; that no weakly lim Cohen--Macaulay sequence exists
does not depend on the system of parameters
\cite[Proposition~2.6]{Ma}. Our construction leaves two questions in mixed characteristic,
analogous to those in \cite[Section~8.3, Question~(4)]{PaperI} for
ordinary sequences. Is there a counterexample of dimension three?
Can one obtain an isolated singularity?

The obstruction is already visible at a finite order that does not
depend on the module. If $M$ needs $b$ generators over $A$, they give a
surjection $(A/\nn^t)^b\twoheadrightarrow M/\nn^tM$ whose source has
length $b\binom{t+2}{3}$.

\begin{introthm}[Uniform estimate at finite order]\label{thm:finite}
Suppose $\sigma>d$. There exist an integer $Q\ge3$ and a real number
$0<\theta<1$, depending only on the polarized surface and the span of
$x_0,x_1,x_2$ (by Theorem~\ref{thm:higher}(a), they can be chosen
independently of the sections), such that for every finite $B$-module $M$ and every
$t\ge Q$,
\begin{equation}\label{eq:length}
 \ell_A(M/\mathfrak n^tM)\le
 (1-\theta)\binom{t+2}{3}\nu_A(M).
\end{equation}
In particular, for $t\ge Q$ no nonzero finite module over
$B/\mathfrak n^tB$ is free over $A/\mathfrak n^t$.
\end{introthm}

We call an integer $Q$ an \emph{admissible order} if \eqref{eq:length}
holds at $t=Q$ for some $\theta>0$ and every $M$; by
Lemma~\ref{lem:monotone} it then holds for all $t\ge Q$ with the same
$\theta$.

Dividing \eqref{eq:length} by $\binom{t+2}{3}$ and letting
$t\to\infty$ gives Theorem~\ref{thm:main} with
$\eta=d\theta/(1-\theta)$. The constants are explicit but extremely
small, and we have not tried to optimize them (Section~\ref{sec:final} and
Appendix~\ref{app:constants}).
Section~\ref{sec:power} shows that $Q$ cannot be bounded in terms of
$d$ alone.

\subsection{Higher dimension and uniformity in the parameters}\label{subsec:higher}
The estimate at finite order is also what allows us to leave the fixed
projection of a surface. Let $X$ be a smooth connected complex
projective variety of dimension $n\ge2$, and let $H$ be an ample
globally generated divisor on $X$. Write
\[
 R_X=\bigoplus_{j\ge0}H^0(X,\OO_X(jH)),\qquad \mm_X=(R_X)_+,\qquad
 B_X=\widehat{(R_X)_{\mm_X}},\qquad d=H^n ,
\]
use the same notation $\mm_X$ for the maximal ideal after completion,
and put
\[
 I(X,H)=(K_X^2-2c_2(X))\cdot H^{n-2}-(n+1)d,\qquad
 \sigma_{X,H}=d+I(X,H)/3 .
\]
For a smooth surface $Y$ cut out by $n-2$ members of $|H|$, adjunction
gives $\sigma(Y)=\sigma_{X,H}$. Thus $I(X,H)>0$ says that such a surface
section, polarized by the restriction of $H$, satisfies the hypothesis
$\sigma>d$ of Theorems~\ref{thm:main}, \ref{thm:nonexist}
and~\ref{thm:finite}. When $n=2$ we
take $Y=X$, so that $R_X=R$ and $B_X=B$. For an integer $h\ge1$ write
\[
 L_h(t)=\binom{t+h-1}{h}
\]
for the length of the order-$t$ truncation of a regular local ring of
dimension $h$; thus $L_3(t)=\binom{t+2}{3}$.

\begin{introthm}[Higher-dimensional cones]\label{thm:higher}
Assume $I(X,H)>0$.
\begin{enumerate}[label=(\alph*)]
\item There exist an integer $Q_X\ge3$ and a real number
 $0<\theta_X<1$ with the following property. For any $n+1$ sections
 $\mathbf x=(x_0,\dots,x_n)$ of $\OO_X(H)$ with no common zero, set
 $A_{\mathbf x}=\CC[[x_0,\dots,x_n]]\subset B_X$ and
 $\nn_{\mathbf x}=(\mathbf x)A_{\mathbf x}$. Then every finite
 $B_X$-module $M$ satisfies
 \begin{align}
  \ell_{A_{\mathbf x}}(M/\nn_{\mathbf x}^tM)&\le(1-\theta_X)\,L_{n+1}(t)\,\nu_{A_{\mathbf x}}(M)
  &&(t\ge Q_X), \label{eq:hd-length}\\
  \chi_1(\mathbf x;M)&=\nu_{A_{\mathbf x}}(M)-d\,\rk_{B_X}M
  \ \ge\ \theta_X\,\nu_{A_{\mathbf x}}(M). \label{eq:hd-gap}
 \end{align}
 In particular no nonzero finite
 $B_X/\nn_{\mathbf x}^tB_X$-module is free over
 $A_{\mathbf x}/\nn_{\mathbf x}^t$ for $t\ge Q_X$.
\item There is an $\varepsilon_X>0$ such that, for $T=B_X$ or
 $T=(R_X)_{\mm_X}$, every system of parameters $\mathbf y$ of $T$ and
 every finite $T$-module $M$,
 \[
  \chi_1(\mathbf y;M)\ge\varepsilon_X\,\nu_T(M).
 \]
 Neither ring admits a weakly lim Cohen--Macaulay sequence, an ordinary
 lim Cohen--Macaulay sequence or a nonzero finite maximal
 Cohen--Macaulay module.
\end{enumerate}
\end{introthm}

For $n=2$, part~(a) gives Theorem~\ref{thm:finite} and the Euler gap of
Theorem~\ref{thm:main} with constants that do not depend on the choice
of the three sections, and part~(b), together with the graded statement
in Corollary~\ref{allsop}, gives Theorem~\ref{thm:nonexist}. A
single finite truncation detects the lower bound in (b) for every
system of parameters: for $t\ge Q_X$ already
$\ell_T(M/(\mathbf y)M)-\ell_T(M/(\mathbf y)^tM)/L_{n+1}(t)$, which is
at most $\chi_1(\mathbf y;M)$, is at least $\varepsilon_X\,\nu_T(M)$
(Corollary~\ref{allsop}). The normalization by
$\nu_T(M)$ is essential. There is no common positive lower bound for
$\chi_1(\mathbf y;M)/\ell_T(M/(\mathbf y)M)$ over all systems of
parameters (Remark~\ref{rem:normalization}).

With $\lambda_{X,H}=K_X\cdot H^{n-1}/d+n-2$, the criterion for ordinary
sequences in \cite[Theorem~6.6]{PaperI} requires an integer $q\ge1$
with $q^2d<\sigma_{X,H}$ and $\lambda_{X,H}<5q$, allowing equality in
the slope when $\sigma_{X,H}>q^2d+16$; these are the conditions
\cite[(38)]{PaperI}. Theorem~\ref{thm:higher} removes
the slope condition and, throughout $\sigma_{X,H}>d$, settles the weak
behaviour left open at the end of
\cite[Section~8.3, Question~(3)]{PaperI}.
Section~\ref{coh} extends the bound on second local cohomology to a
weighted inequality for all finite $B_X$-modules
(Theorem~\ref{weighted}). It retains the constants of
\cite[Theorem~6.6]{PaperI} in their range and gives a positive constant
without the slope condition. In every dimension at least four, the
examples in Section~\ref{products} give isolated singularities outside
the numerical range of \cite[Theorem~6.6]{PaperI}. For products of the
Hesse surfaces with projective spaces this already happens at the first
exponent allowed by $I(X,H)>0$. Finally, Theorem~\ref{thm:power} shows
that under the power substitutions of Section~\ref{sec:power} the least
admissible order grows linearly, in every dimension.

\subsection{The idea of the proof}\label{subsec:idea}

\subsubsection*{The graded case}
Suppose first that $M$ is a graded maximal Cohen--Macaulay
$R$-module. Over the polynomial ring $S$ it is then free, $M\simeq\bigoplus_i S(-a_i)$. The sheaf $E$ that $M$ defines on
$Y$ therefore satisfies $f_*E\simeq\bigoplus_i\OO_{\PP^2}(-a_i)$, and
\[
 H^1(Y,E(t))=H^1\bigl(\PP^2,(f_*E)(t)\bigr)=0
 \qquad\text{for every }t.
\]
When $\sigma>d$ this is impossible. Bogomolov's inequality on $Y$ and
on the plane, combined through the Hodge index theorem, show that the
first cohomology of a nonzero torsion-free sheaf on $Y$ cannot vanish
in all twists: $\sum_t h^1(E(t))\ge\cs\rk E$ with $\cs=(\sigma-d)/8$
(Lemma~\ref{lem:surface} and Remark~\ref{rem:alltwists}). This is the
mechanism behind the graded criterion of \cite[Theorem~1.3]{PaperI};
compare \cite{An2}.

The paper runs this argument over the complete local ring $B$, whose
modules are not graded, and for modules that are not
Cohen--Macaulay. Table~\ref{tab:cases} summarizes the three stages. The
passage to higher dimension and to arbitrary systems of parameters is
described at the end of this subsection.

\subsubsection*{Modules of zero Euler defect}
A finite $B$-module $M$ with $\chi_1(\mathbf x;M)=0$ is free over $A$,
say $M\simeq A^b$. Multiplication by the $S$-module generators
$\beta_p$ of $R$ is then given by $b\times b$ matrices $X_p$ over the
power series ring $A$. These matrices are not homogeneous. We split
them into homogeneous parts and group the parts by the change of degree
$q$ they induce, recording $q$ by a formal variable~$z$. The relations
of $R$ say that the resulting series define an action of
$\sA=f_*\OO_Y$, but only after the contributions of all shifts are
added up.

In Section~\ref{sec:exact} we turn these data into one torsion-free
sheaf $L$ on $Y$, together with a map $z\colon L(1)\to L$. Here $N$ is
a truncation parameter that we may take as large as we like, and
$b_*=b/d$. The sheaf has three properties.
\begin{enumerate}[label=(\roman*)]
\item For a fixed $s$, the map $z^s\colon L(s)\to L$ induces zero on
 first cohomology in every twist.
\item The slopes of $L$ lie in $[0,N+3+\lambda]$, and
 $\rk L\ge(N+1)b_*$.
\item The kernel of $z$ has rank at most $b_*$.
\end{enumerate}
Property~(i) replaces the vanishing of the graded case: instead of the
identity, it is $z^s$ that is zero on $H^1$. To use it, we need a part
of $L$ on which $z^s$ is injective with cokernel of finite length.
Properties~(ii) and~(iii)
provide one by counting. Since $z$ maps the part of slope at least $j$,
twisted by one, into the part of slope at least $j+1$, and loses rank
at most $b_*$ at each step, every unit interval of slopes carries rank
at most $b_*$. The total rank is at least $(N+1)b_*$, so the total
shortfall of the intervals $[j,j+1)$, $0\le j\le N$, from $b_*$ is
bounded independently of $N$. Consequently $z^s$ maps the part of $L$
with slopes in $[j,j+w)$ nearly isomorphically onto the part with
slopes in $[j+s,j+s+w)$: summed over $m$ consecutive transitions, the
deviations from isomorphism are bounded independently of $m$. All the
ranks and degrees involved lie in $d^{-1}\ZZ$. For $m$ large compared
with $b$, a pigeonhole argument therefore gives a transition between
two windows of rank $wb_*$ on which $z^s$ is injective with
finite-length cokernel.

On this transition $z^s$ induces a surjection onto the first cohomology
of the target window. By~(i), however, $z^s$ induces the zero map on
first cohomology of the full sheaf $L$ in every twist. The image on
the window therefore comes from its two ends. Summed over the finite
set $J_w$ of twists of Lemma~\ref{lem:surface}, its dimension is at
most $\Cend b_*$, with $\Cend$ independent of the width $w$. The
surjection and Lemma~\ref{lem:surface} bound the same sum from below
by $\cs wb_*$. Choosing $w$ with $\cs w>\Cend$ gives a
contradiction. Section~\ref{sec:exact} carries this out in a few
pages, and proves in particular that $B$ has no maximal
Cohen--Macaulay modules.

\subsubsection*{Positive Euler defect}
For an arbitrary module, take a minimal $A$-free cover
$A^b\to M$ with kernel of rank $k$ and lift multiplication by the
$\beta_p$ to matrices $X_p$. The relations of $R$ now hold only modulo
the kernel. Modulo $\nn^Q$ they hold on a subspace of constant vectors
of codimension $\tau$, and $\tau$ is bounded above by a fixed multiple
of the length of the kernel of the reduced cover
$(A/\nn^Q)^b\to M/\nn^QM$. Theorem~\ref{thm:finite} follows from a
lower bound $\tau\ge\zeta b$ with $Q$ and $\zeta$ independent of $b$
(Proposition~\ref{prop:matrix}).

To prove that bound we repeat the construction on a chain of
subspaces and obtain a chain of sheaves $L_0\subset\dots\subset L_m$
(Section~\ref{sec:windows}). Two things change. The rank estimates
acquire an error proportional to $\tau$. More seriously, since $Q$
must not depend on $b$, neither may the number $m$ of transitions. We
can then no longer guarantee a transition on which $z^s$ is injective
with cokernel of finite length. We only know that the deviations from
isomorphism, summed over the $m$ transitions, are
$O_w(b)+O_{w,m}(\tau)$. The main technical result,
Lemma~\ref{lem:neariso}, says that the lower bound of
Lemma~\ref{lem:surface} survives for a near-isomorphism, with an error
\emph{linear} in the deviation. Linearity is essential, because only
the sum of the deviations is under control. The proof uses Horrocks'
splitting criterion on the plane to construct a map between sums of
line bundles with the same kernel and cokernel as the direct image of
the map on reflexive hulls.

\begin{table}[ht]
\centering\small
\renewcommand{\arraystretch}{1.25}
\begin{tabular}{@{}>{\raggedright\arraybackslash}p{0.2\linewidth}>{\raggedright\arraybackslash}p{0.24\linewidth}>{\raggedright\arraybackslash}p{0.24\linewidth}>{\raggedright\arraybackslash}p{0.24\linewidth}@{}}
\toprule
 & graded MCM module & module with $k=0$ & arbitrary module\\
\midrule
object on $Y$ & bundle $E$, $f_*E$ split & sheaf $L$, map $z\colon L(1)\to L$
 & chain $L_0\subset\dots\subset L_m$\\
what kills $H^1$ & $f_*E$ is split & $z^s\colon L(s)\to L$ &
 $z^s\colon L_i(s)\to L_{i+1}$\\
where $H^1$ is bounded below & all of $E$ & a transition on which $z^s$ is
 injective with finite-length cokernel & each $g_i$, with an error linear in $\varepsilon_i$
 (Corollary~\ref{cor:neariso})\\
parameters & none & $w$, then $m\gg b$ & $w$, then $m$ and $Q$
 independent of $b$\\
where & \S\ref{subsec:idea} & \S\ref{sec:exact} &
 \S\S\ref{sec:windows}--\ref{sec:final}\\
\bottomrule
\end{tabular}
\caption{The three stages of the argument.}\label{tab:cases}
\end{table}

\subsubsection*{Higher dimension and arbitrary parameters}
Theorem~\ref{thm:finite} concerns a fixed projection of a surface. In
higher dimension, cutting the completed cone $B_X$ by $n-2$ linear
parameters produces a ring $\bar B$ that maps to the completed cone $B$
over a surface section. A $\bar B$-module need not carry a compatible
action of $B$. Theorem~\ref{transfer} transfers the estimate
\eqref{eq:length} from $B$ to $\bar B$ even when the map has a nonzero
finite-length kernel. Such kernels occur for products with projective
spaces when $n\ge4$ (Remark~\ref{rem:kernel}). The estimate for
$\bar B$ lifts to an estimate at some order $\bar Q$ for a single
linear Noether normalization of $B_X$.

To change the parameters we compare, for two systems of parameters
$\mathbf x$ and $\mathbf y$ of the same ring, the lengths of the
kernels of the reduced minimal covers, which we call deficits.
Proposition~\ref{change} bounds the deficit of $\mathbf x$ at one order
by a multiple of the deficit of $\mathbf y$ at a larger order. It uses only containments between powers
of the two parameter ideals, and its proof tracks cycles in the double
Koszul complex of $\mathbf x$ and powers of $\mathbf y$. On the cone,
the $d$th power of the maximal ideal lies in every ideal generated by
$n+1$ sections with no common zero (Lemma~\ref{lem:sandwich}). This
gives uniform constants and the common order $\bar Q+(n+2)d-1$ for all
linear Noether normalizations, and the bound of
Theorem~\ref{thm:higher}(b) for all systems of parameters.

\subsection{Organization}
Section~\ref{sec:setup} sets up the projection to the plane, the Euler
defect and a presentation of $R$ over $S$, and deduces from
Theorem~\ref{thm:main} the bound of Theorem~\ref{thm:nonexist} for the
chosen sections.
Section~\ref{sec:estimates} proves two estimates for sheaves on $Y$:
the lower bound for first cohomology on a window of twists, which is
where the hypothesis $\sigma>d$ enters, and an elementary upper bound
for global sections. Section~\ref{sec:exact} treats modules of zero
Euler defect. It uses only Sections~\ref{sec:setup}
and~\ref{sec:estimates}, and introduces the sheaf construction and the
window argument in a setting without error terms.

Sections~\ref{sec:windows}--\ref{sec:final} treat arbitrary modules.
Section~\ref{sec:windows} constructs the chain of sheaves at finite
order; its proofs follow those of Section~\ref{sec:exact}.
Section~\ref{sec:neariso} proves Lemma~\ref{lem:neariso}, and
Section~\ref{sec:final} combines the two to prove
Theorems~\ref{thm:main} and~\ref{thm:finite}. Section~\ref{sec:final}
uses only the statement of Lemma~\ref{lem:neariso}, through
Corollary~\ref{cor:neariso}, so Section~\ref{sec:neariso} can be read
last. Section~\ref{sec:mixed}
proves Theorem~\ref{thm:mixed} and constructs the examples, and
Section~\ref{sec:power} shows that $Q$ depends on more than $d$.

Sections~\ref{sec:algebra}--\ref{sec:power-hd} treat higher dimension
and arbitrary systems of parameters. Section~\ref{sec:algebra} proves
Theorem~\ref{transfer} and Proposition~\ref{change}.
Section~\ref{sec:higher} proves Theorem~\ref{thm:higher} and completes
the proof of Theorem~\ref{thm:nonexist}. Section~\ref{coh} proves the
weighted bound for local cohomology, Section~\ref{products} treats
products with projective spaces, and Section~\ref{sec:power-hd}
extends Section~\ref{sec:power} to every dimension.

Appendix~\ref{app:constants} makes the constants of
Lemma~\ref{lem:neariso} explicit, and Appendix~\ref{hull:section}
gives the example of cancellation mentioned above.
Appendix~\ref{sec:poles}, which is not used elsewhere, asks how large
the denominators must be for the lifted matrices to satisfy the
relations exactly over the fraction field.

\subsection{The two supplements}
Two supplements accompany this paper in \path{anc/}; neither is used in
the proofs of Theorems~\ref{thm:main}--\ref{thm:higher}. Paper
\cite{PaperI} cites an earlier version of the present paper, with the
working title \emph{Euler defects, rational action corrections and
weakly lim Cohen--Macaulay sequences}. The results cited there as
Propositions~2.2 and~2.6, Remark~2.19(3) and Lemma~3.16 appear with
the same numbers in Supplement~\cite{Sone}.

Supplement~\cite{Sone} bounds the rank of a torsion-free module in
terms of its Euler defect $k$ for each fixed $k$ with $1\le k<d$,
under a linear lower bound on second local cohomology of reflexive
modules \cite[Theorem~3.6]{Sone}; in the graded case a graded
cohomology bound gives a quadratic rank bound in $k$
\cite[Theorem~3.10, Corollary~3.11, Theorem~3.19 and
Corollary~3.20]{Sone}. For the cones of Theorem~\ref{thm:main} we have
$\rk_B M\le k/\eta$. Supplement~\cite{Stwo} shows that on the cone over
the exponent-six surface of \cite[Section~7.2]{An1} used for
Theorem~\ref{thm:mixed}, an auxiliary
bound on the image of the relation module modulo the parameters fails
for a general choice of sections, although Theorem~\ref{thm:main}
applies \cite[Theorem~3.1]{Stwo}. Its certificates and verifier are in
\path{anc/supplement_certificates/}.

No other 2026 preprint is used as input in the proofs of
Theorems~\ref{thm:main}--\ref{thm:higher} either. Inside these proofs such preprints are cited only for context or
to attribute arguments that are reproduced in full. In particular, the
complete quadrangle surface used for Theorem~\ref{thm:mixed} is
constructed and analysed in Lemma~\ref{lem:quadrangle}, following
\cite{An1}. Theorem~\ref{weighted} uses \cite[(38) and Theorem~1.2]{PaperI} for
its constants $c_q$. The other citations of these preprints, among them
\cite{Ch}, \cite{J} and \cite{OAI}, concern the examples,
comparisons and context.

\section{The projection to the plane and the Euler defect}\label{sec:setup}

Why does the self-intersection number $H^2$ appear in a count of
generators at the vertex of the cone? This section answers the
question and fixes the notation for the surface case.

\subsection{The projection}
The sections $x_0,x_1,x_2$ of $\OO_Y(H)$ have no common zero, so they
define a morphism
\[
 f\colon Y\longrightarrow\PP^2,\qquad
 y\longmapsto[x_0(y):x_1(y):x_2(y)],
\]
with $f^*\OO_{\PP^2}(1)=\OO_Y(H)$. Put $\sA=f_*\OO_Y$ and
$S=\CC[x_0,x_1,x_2]$.

\begin{lemma}\label{lem:proj}
\begin{enumerate}[label=(\alph*)]
\item The morphism $f$ is finite and flat of degree $d$, and $\sA$ is a
 vector bundle of rank $d$ on $\PP^2$.
\item The sections $x_0,x_1,x_2$ generate a polynomial subring
 $S\subset R$, over which $R$ is finite of rank $d$, and $\mathbf x$ is
 a system of parameters at the vertex. Hence $A\subset B=R\otimes_SA$
 is finite of rank $d$.
\item $B$ is a normal domain.
\end{enumerate}
\end{lemma}
\begin{proof}
(a) If a curve $C$ lay in a fibre, then $\OO_Y(H)$ would be trivial on
$C$, whereas ampleness gives $H\cdot C>0$. Thus all fibres are finite,
and $f$ is finite since it is proper. Its image is a closed surface in
$\PP^2$, so $f$ is surjective. The inverse images of two general lines
belong to $|H|$ and meet in the fibre over their intersection, so
$\deg f=H^2=d$.

To see that $\sA$ is locally free, fix a closed point $o\in\PP^2$ and
choose regular parameters $u,v$ of $\OO_o=\OO_{\PP^2,o}$. Their
pullbacks cut out the finite fibre over $o$, so they form a system of
parameters of $\OO_{Y,y}$ at every point $y$ above $o$. Since $Y$ is
smooth, they form a regular sequence at each such point. They therefore
form a regular sequence on the finite $\OO_o$-module $\sA_o$, as one
checks at the maximal ideals of the algebra $\sA_o$. The Koszul complex
on $u,v$ gives $\Tor_1^{\OO_o}(\CC,\sA_o)=0$. If $K_0$ is the kernel of
a minimal surjection $\OO_o^a\to\sA_o$, reducing modulo $(u,v)$
therefore gives an exact sequence
\[
 0\longrightarrow K_0/(u,v)K_0\longrightarrow\CC^a
 \longrightarrow\sA_o/(u,v)\sA_o\longrightarrow0 .
\]
The last map is an isomorphism by minimality, and Nakayama's lemma
gives $K_0=0$. So $\sA$ is locally free and $f$ is flat; every
geometric fibre has length $d$, counting multiplicities.

(b) The homogeneous coordinates of the plane pull back to
$x_0,x_1,x_2$. Since $f$ is surjective, these sections are
algebraically independent. The projection formula identifies
\[
 R_j=H^0(Y,\OO_Y(jH))=H^0(\PP^2,\sA(j)).
\]
For a coherent sheaf on the plane, the sections of its nonnegative
twists form a finitely generated graded $S$-module
\cite[Tag~01YS, part~(5)]{Stacks}. Applied to $\sA$, this shows that
$R$ is finite over $S$. Its rank is $d$, since Riemann--Roch gives the
leading term $dj^2/2$ for $\dim R_j$, whereas $\dim S_j$ has leading
term $j^2/2$. In particular $R/(\mathbf x)R$ is finite-dimensional.
Every element of positive degree in this quotient is nilpotent, so the
radical of $(\mathbf x)R$ is $\mm=R_+$ and $\mathbf x$ is a system of
parameters at the vertex. Completing gives $A\subset B=R\otimes_SA$
with $\rk_AB=d$. We call this a \emph{linear Noether normalization},
since each $x_i$ has degree one in $R$.

(c) The full section ring $R$ is the ring of global functions on the
total space of the line bundle $\OO_Y(-H)$. This space is smooth and
integral, so its ring of global functions is integrally closed. The
local ring $R_\mm$ is excellent, being essentially of finite type over
$\CC$, so its completion is normal as well
\cite[Tag~0C23]{Stacks}. See also \cite[Proposition~3.2 and its
proof]{PaperI}.
\end{proof}

\subsection{The Euler defect}
Local freeness of $\sA$ on the plane does not imply that $B$ is free
over $A$ at the vertex. We measure the failure of freeness for a
finite $B$-module $M$ by writing
\[
 b=\nu_A(M),\qquad r=\rk_BM,\qquad k(M)=b-dr .
\]
We call $k(M)$ the \emph{Euler defect} of $M$. For $M=B$ it is the
excess of the length of $B/(\mathbf x)B$ at the vertex over the length
$d$ of a fibre of $f$.

\begin{lemma}\label{lem:defect}
Let $M$ be a finite $B$-module.
\begin{enumerate}[label=(\alph*)]
\item $k(M)=\chi_1(\mathbf x;M)$, and $k(M)$ is the $A$-rank of the
 kernel of a minimal $A$-free cover of $M$. In particular $k(M)\ge0$.
\item For $M\neq0$, the following are equivalent: $k(M)=0$; $M$ is free
 over $A$; $M$ is maximal Cohen--Macaulay over $B$.
\item If $r>0$ then $r\le\nu_B(M)\le b=dr+k(M)$, and
 $\ell_B(M/(\mathbf x)M)/e_{\mathbf x}(M)=1+k(M)/(dr)$. Hence a
 sequence of modules of positive rank is weakly lim Cohen--Macaulay if
 and only if $k/r\to0$.
\end{enumerate}
\end{lemma}
\begin{proof}
(a) Since $\rk_AB=d$, the $A$-rank of $M$ is $dr$. Taking ranks in a
minimal cover $0\to K\to A^b\to M\to0$ gives $\rk_AK=k(M)$. The link
with Koszul homology comes from the fact that $\mathbf x$ is a regular
system of parameters of $A$. Its Koszul complex resolves $\CC$, so
$H_i(\mathbf x;M)=\Tor_i^A(\CC,M)$, whose length over $B$ equals its
dimension over the common residue field $\CC$. Taking alternating sums
of ranks in a minimal $A$-free resolution gives
\[
 dr=\rk_AM=\sum_{i\ge0}(-1)^i\dim_\CC\Tor_i^A(\CC,M)
 =b-\chi_1(\mathbf x;M).
\]

(b) Since $K$ is torsion-free, $k(M)=0$ exactly when $K=0$, that is,
when $M$ is free over $A$. Since $(\mathbf x)B$ is primary to the
maximal ideal, $\depth_AM=\depth_BM$. By the Auslander--Buchsbaum
formula over $A$, $M$ is free over $A$ if and only if $\depth_BM=3$.

(c) For $r>0$ the multiplicity $e_{\mathbf x}(M)$ equals $dr$, and
$\ell_B(M/(\mathbf x)M)=b$. This gives the displayed ratio. A module of
rank $r$ needs at least $r$ generators, and $A$-generators generate over
$B$. Finally $k/(dr+k)\le k/\nu_B(M)\le k/r$, so for modules of
positive rank the weak condition is equivalent to $k/r\to0$. This also
explains why the ratio in Hochster's question \cite[Section~10]{Ho}
tends to one precisely under the weak condition.
\end{proof}

Theorem~\ref{thm:main}, which is proved in Section~\ref{sec:final},
gives a bound of the form of Theorem~\ref{thm:nonexist} for the chosen
sections. Let $M$ be a finite $B$-module. If $r>0$, then $k\ge\eta r$
gives
\[
 k\ge\frac{\eta}{d+\eta}\,b\ge\frac{\eta}{d+\eta}\,\nu_B(M).
\]
If $r=0$, then $k=b\ge\nu_B(M)$. The same estimates hold over
$R_\mm$, since completion preserves the generator count and the
lengths of Koszul homology. Thus, for $T=B$ or $T=R_\mm$,
\begin{equation}\label{eq:xbound}
 \chi_1(\mathbf x;M)\ \ge\ \frac{\eta}{d+\eta}\,\nu_T(M)
 \qquad\text{for every finite $T$-module $M$.}
\end{equation}
Theorem~\ref{thm:nonexist} asserts more: the same holds for every
system of parameters, with a constant that does not depend on it, and
in the graded sense. We prove this in Section~\ref{sec:higher}, as the
case $n=2$ of Corollary~\ref{allsop}, by comparing $\mathbf x$ with an
arbitrary system of parameters at finite order. The arithmetic
transfer in Section~\ref{subsec:transfer} uses only
Theorem~\ref{thm:main} and the computation leading to
\eqref{eq:xbound}.

\begin{corollary}\label{cor:mcm}
Suppose $\sigma>d$.
\begin{enumerate}[label=(\alph*)]
\item The rings $B$ and $R_{\mathfrak m}$ admit neither ordinary lim
 Cohen--Macaulay sequences nor nonzero finite maximal Cohen--Macaulay
 modules.
\item Every finite $B$-module $M$ satisfies
 $\ell_B\HH^2_\mm(M)\ge\eta\rk_BM$, with $\eta$ as in
 Theorem~\ref{thm:main}; the length may be infinite. The same holds
 over $R_\mm$.
\end{enumerate}
\end{corollary}
\begin{proof}
(a) By \eqref{eq:xbound}, no sequence of nonzero finite modules $M_j$
over $T=B$ or $T=R_\mm$ satisfies
$\chi_1(\mathbf x;M_j)/\nu_T(M_j)\to0$. An ordinary lim
Cohen--Macaulay sequence would satisfy it: the ordinary condition may
be tested on the parameters $\mathbf x$ \cite[Theorem~4.6]{BHM}, and
then each $\ell_TH_i(\mathbf x;M_j)$ with $i\ge1$ is
$o(\nu_T(M_j))$. A nonzero finite maximal Cohen--Macaulay module gives
a constant ordinary sequence. For $B$, the assertion about
maximal Cohen--Macaulay modules is also Theorem~\ref{thm:exact}, which
is proved independently of Sections~\ref{sec:windows}--\ref{sec:final}.

(b) We may assume $r=\rk_BM>0$. Let $F=M/\operatorname{tors}_BM$ and
$P=F^{**}$, with duals over $B$. The torsion submodule has dimension at
most two. Since $B$ is normal, $F$ is free at every height-one prime of
$B$, so $P/F$ has dimension at most one. The long exact sequences of
local cohomology therefore give surjections
\[
 \HH^2_\mm(M)\twoheadrightarrow\HH^2_\mm(F)\twoheadrightarrow\HH^2_\mm(P).
\]
The reflexive module $P$ has rank $r$ and depth at least two over $B$,
hence over $A$, since $(\mathbf x)B$ is primary to $\mm$. By the
Auslander--Buchsbaum formula over $A$ it has a minimal free resolution
$0\to A^{k}\xrightarrow{D}A^{b}\to P\to0$, where $b=\nu_A(P)$ and
$k=k(P)$. The entries of $D$ lie in $\nn$, so $\Ext^1_A(P,A)=\coker
D^{\mathsf T}$ needs exactly $k$ generators. Local duality over $A$
\cite[Tag~0AAK]{Stacks} identifies $\HH^2_\mm(P)=\HH^2_\nn(P)$ with the
Matlis dual of $\Ext^1_A(P,A)$. Hence the socle $0:_{\HH^2_\mm(P)}\nn$
over $A$, a
$B$-submodule, has dimension $k$ over the common residue field $\CC$,
and Theorem~\ref{thm:main} gives
\[
 \ell_B\HH^2_\mm(M)\ge\ell_B\HH^2_\mm(P)\ge k(P)\ge\eta\,r .
\]
For a finite $R_\mm$-module $M'$, the module $\HH^2_\mm(M')$ is
$\mm$-power torsion, so it is unchanged by tensoring with $B$, and
$\HH^2_\mm(M')\otimes_{R_\mm}B=\HH^2_\mm(M'\otimes_{R_\mm}B)$ by flat
base change. Ranks are also preserved, which proves the last assertion.
\end{proof}

The socle calculation in~(b) measures $k(P)$, whereas
Theorem~\ref{thm:main} bounds $k(M)$ itself. The distinction matters
in depth one.

\begin{remark}[Depth two, reflexive hulls and saturation]\label{rem:depthtwo}
Suppose that there is a constant $c_0>0$ such that
$\ell\,\HH^2_\mm(P)\ge c_0\rk_BP$ for all finite reflexive $B$-modules
$P$. This holds for the cones of \cite[Theorem~1.2]{PaperI} when the
constant there is positive, and, by Corollary~\ref{cor:mcm}(b), with
$c_0=\eta$ whenever $\sigma>d$. An argument adapted from
\cite[Theorem~1.1]{Xie} then gives $k(M)\ge\delta\rk_BM$, with
$\delta>0$ depending on $c_0$ and $B$, for every module of depth at
least two \cite[Proposition~2.2]{Sone}. In depth one, the Euler
defect can drop sharply when passing from the reflexive hull back to
the module. Over the regular local ring $(A,\nn)$ of
Appendix~\ref{hull:section}, the modules $G_j$ have depth one and
$G_j^{**}/G_j$ has finite length. Thus
$\HH^2_\nn(G_j)\simeq\HH^2_\nn(G_j^{**})$, yet $k(G_j)=2$ and
$k(G_j^{**})=j+3$ (see also \cite[Proposition~2.4]{Sone}).

Returning to $B$, let $M$ be torsion-free of positive rank. Passing to the
saturation $M^{\rm sat}\subset M^{**}$, the inverse image of
$\HH^0_\mm(M^{**}/M)$, leads to the finite-length module
$T'=M^{\rm sat}/M$: the defect $k(M)$ is the sum of the second partial
Euler characteristic $\chi_2(\mathbf x;T')=\ell H_2-\ell H_3$ and the
dimension of the kernel of a map
$\Tor_1^A(\CC,M^{\rm sat})\to\Tor_1^A(\CC,T')$
\cite[Proposition~2.6]{Sone}. The first term can be small compared with
$\nu_B(T')$ \cite[Proposition~1.1 and Lemma~1.18]{Stwo}, although
$\ell H_1(\mathbf x;T')=\nu_A(T')+\chi_2(\mathbf x;T')\ge\nu_B(T')$
is not. We therefore work with presentations of the original module.
\end{remark}

\subsection{A presentation of \texorpdfstring{$R$}{R} over \texorpdfstring{$S$}{S}}
\label{subsec:presentation}
Choose minimal homogeneous generators $1=\beta_0,\dots,\beta_{g-1}$ of
$R$ as an $S$-module, of degrees $d_p=\deg\beta_p$. By graded Nakayama
and completion, $g=\dim_\CC(R/S_+R)=\nu_A(B)$. Choose a minimal set of
homogeneous generators of the module of $S$-linear relations among the
$\beta_p$, and a homogeneous multiplication table
\[
 \beta_p\beta_{p'}=\sum_l c^l_{pp'}\beta_l,\qquad
 c^l_{pp'}\in S,\quad
 \deg c^l_{pp'}=d_p+d_{p'}-d_l\ \text{if}\ c^l_{pp'}\ne0 .
\]
For $i=0,1$ let $t_i$ be the largest degree occurring in
$\Tor_i^S(\CC,R)$, with $t_i=0$ if this space vanishes, and put
\[
 D=\max(1,t_0),\qquad C_{\rm rel}=1+\max(2D,t_1).
\]
The two Tor spaces record the degrees of minimal generators and
relations, so $d_p\le D$, and every chosen relation and product
identity has total degree less than $C_{\rm rel}$. Let $v_{\rm err}$ be
the number of linear relations plus $g^2$, the number of ordered pairs
in the table. Only these numbers enter the estimates. They depend only
on $R$ as an $S$-algebra and are unchanged by an invertible linear
change of $x_0,x_1,x_2$. Sheafifying the presentation presents $\sA$ as
a quotient of $\bigoplus_p\OO_{\PP^2}(-d_p)$; we write
$\beta_p\colon\OO(-d_p)\to\sA$ for the corresponding maps. By flat base
change the same data present $B$ over $A$.

Let $M$ be a finite $B$-module with minimal $A$-free cover
$0\to K\to A^b\xrightarrow{\pi}M\to0$. Lift multiplication by $\beta_p$
on $M$ to $X_p\in\operatorname{End}_A(A^b)$, with $X_0=1$. Substituting
the $X_p$ into a linear relation, or forming
$X_pX_{p'}-\sum_lc^l_{pp'}X_l$, gives an \emph{error matrix}. Since
$\pi X_p=\beta_p\pi$, every error has image in $K$; for example
\[
 \pi\Bigl(X_pX_{p'}-\sum_lc^l_{pp'}X_l\Bigr)
 =\Bigl(\beta_p\beta_{p'}-\sum_lc^l_{pp'}\beta_l\Bigr)\pi=0 .
\]
In particular, if $k(M)=0$ then $K=0$, and the $X_p$ satisfy all
relations exactly. Table~\ref{tab:notation} lists the notation used
from here on.

{\small
\begin{longtable}{@{}p{0.22\linewidth}>{\raggedright\arraybackslash}p{0.58\linewidth}>{\raggedright\arraybackslash}p{0.12\linewidth}@{}}
\caption{Notation.}\label{tab:notation}\\
\toprule
symbol & meaning & where\\
\midrule
\endfirsthead
\toprule
symbol & meaning & where\\
\midrule
\endhead
$d,\sigma,\lambda$ & $H^2$ (for $(X,H)$, $H^n$); $K_Y^2-8\chi(\OO_Y)$; $K_Y\cdot H/d$ & \S\S1.2, \ref{subsec:higher}\\
$S,A,B,\nn$ & $\CC[\mathbf x]$; $\CC[[\mathbf x]]$; completed cone; $(\mathbf x)A$ & \S1.2\\
$f$, $\sA$ & projection to $\PP^2$; $f_*\OO_Y$ & \S\ref{sec:setup}\\
$b,r,k$ & $\nu_A(M)$; $\rk_BM$; Euler defect $b-dr$ & \S\ref{sec:setup}\\
$\beta_p,d_p,c^l_{pp'},g$ & generators of $R$ over $S$; degrees; table; their number (in \S\ref{subsec:transfer-alg}, module generators $\beta_1,\dots,\beta_g$ of $B$ over $\Lambda$) & \S\S\ref{subsec:presentation}, \ref{subsec:transfer-alg}\\
$D,C_{\rm rel},v_{\rm err}$ & degree bounds; number of identities & \S\ref{subsec:presentation}\\
$X_p$, $X_p^{[l]}$ & lifted matrices; homogeneous parts & \S\S\ref{subsec:presentation}, \ref{sec:exact}\\
$C_*$, $J_w$, $\cs$ & $\lceil|\lambda|\rceil+6$; twists $[-w-C_*,C_*]$; $(\sigma-d)/8$ & \S\ref{sec:estimates}\\
$F_d$ & $F_d(q)=(q+1)(1+dq/2)$, the section bound & \S\ref{sec:estimates}\\
$b_*$, $s$ & $b/d$; $2D$, the shift that kills $H^1$ & \S\ref{sec:exact}\\
$q$, $\phi_q$, $\phi$, $z$ & shift; Taylor components; generating series & \S\ref{sec:exact}\\
$N$, $\sG$, $\col$ & truncation; $\bigoplus_{-D}^N\OO(n)^b$; column map & \S\ref{sec:exact}\\
$L$, $L_i$ & sheaf of an exact action; chain at finite order & \S\S\ref{sec:exact}, \ref{sec:windows}\\
$L_{\ge j}$, $r_j$, $\delta$, $s_\lambda$ & Harder--Narasimhan subsheaf; its rank; deficit; $\max(0,\lfloor\lambda+3\rfloor)$ & \S\ref{sec:exact}\\
$w$, $m$ & window width; number of transitions between windows & \S\ref{sec:exact}\\
$E_i,g_i,\rho_i,\varepsilon_i$ & windows; maps; image ranks; deviations & \S\ref{sec:exact}\\
$s_*$, $\Cend$, $C_w$ & constants of Lemmas~\ref{lem:ends-exact} and~\ref{lem:tele-exact} & \S\ref{sec:exact}\\
$P$, $Q$, $A_Q$ & orders of truncation & \S\ref{sec:windows}\\
$Z_i$, $\tau$, $C_{\rm pre}$, $\Derr$ & subspaces; codimension; constants & \S\ref{sec:windows}\\
$\Gamma_1$, $\Gamma_2(t)$, $C'_w$ & constants of Lemma~\ref{lem:neariso} & \S\ref{sec:neariso}\\
$M_w$, $\kappa$, $\zeta$, $\theta$, $\eta$ & constants of the final assembly & \S\ref{sec:final}\\
$m$, $P_m$, $E_m$, $H_m$, $L_m$ & exponent of a Kummer cover; its classes; a divisor of square zero & \S\ref{sec:mixed}\\
$\hat\sigma$, $\hat d(u)$, $\hat\kappa(u)$ & $\sigma$, degree, canonical degree, divided by $P_m^2$ & \S\S\ref{subsec:standard}--\ref{subsec:nearboundary}\\
$n$, $h$ & dimension of the variety $X$ (in Sections~\ref{sec:estimates}--\ref{sec:neariso} and Appendix~\ref{app:constants}, $n$ is a twist); dimension of a local ring, with $h=n+1$ on cones & \S\S\ref{sec:intro}, \ref{sec:higher}\\
$I(X,H)$, $\sigma_{X,H}$, $\lambda_{X,H}$ & invariants of $(X,H)$, equal to $3(\sigma-d)$, $\sigma$, $\lambda$ of a surface section & \S\ref{subsec:higher}\\
$R_X$, $\mm_X$, $B_X$ & section ring of $(X,H)$; its vertex; completed cone & \S\ref{subsec:higher}\\
$\Lambda$, $\nL$, $L_h(t)$ & power series ring in $h$ variables over a field (in \S\ref{subsec:transfer}, $V'_p[[\mathbf x]]$); its maximal ideal; $\binom{t+h-1}{h}$ & \S\S\ref{subsec:higher}, \ref{sec:final}, \ref{subsec:transfer}, \ref{sec:algebra}, \ref{sec:power-hd}\\
$A_{\mathbf z}$, $\nn_{\mathbf z}$, $J_{\mathbf z}$, $b_{\mathbf z}$ & $\Bbbk[[\mathbf z]]$; $(\mathbf z)A_{\mathbf z}$; $(\mathbf z)T$; $\ell_T(M/J_{\mathbf z}M)$, for parameters $\mathbf z$ of $T$ & \S\ref{subsec:parameters}\\
$\Delta_{\mathbf z}(u,M)$, $C_h$ & length deficit at order $u$; $\binom{2h}{h}-1$ & \S\ref{subsec:parameters}\\
$\bar R$, $\bar B$, $\bar Q$, $\bar\theta$ & surface algebra; $\bar R\otimes_SA$; order and gap for $\bar B$ & \S\ref{subsec:surfalg}\\
$Q_X$, $\theta_X$, $\varepsilon_X$ & order and constants of Theorem~\ref{thm:higher} & \S\S\ref{subsec:higher}, \ref{sec:higher}\\
$\gamma$, $c_q$ & constants of Theorem~\ref{weighted} & \S\ref{coh}\\
$Z$, $H_Z$, $d_Z$, $\lambda_Z$, $\mu$ & surface factor of $X=Z\times\PP^{n-2}$; its polarization, degree and ratio $\lambda$; the integer $n-1$ & \S\ref{products}\\
$X_q$, $H_q$ & variety and polarization after the power substitution of exponent $q$ & \S\ref{sec:power-hd}\\
$S^{(q)}$, $A^{(q)}$, $R^{(q)}$, $B^{(q)}$ & the corresponding polynomial ring, power series ring, section ring and completed cone & \S\ref{sec:power-hd}\\
$Q^{(q)}$, $a_q$, $a_\infty$ & least admissible order for $B^{(q)}$; $Q^{(q)}-1$; $\sup_qa_q/q$ & \S\ref{sec:power-hd}\\
\midrule
\multicolumn{3}{@{}l@{}}{\emph{Letters reused locally and declared where they occur}}\\
$W$ & a torsion-free sheaf in Lemma~\ref{lem:surface}; the sheaf of Lemma~\ref{lem:neariso}; a module in Theorem~\ref{transfer}; Witt vectors $W(\Fbar)$; a discrete valuation ring in Appendix~\ref{sec:poles} & \S\S\ref{sec:estimates}, \ref{sec:neariso}, \ref{subsec:transfer}, \ref{subsec:transfer-alg}, App.~\ref{sec:poles}\\
$T$ & a local ring (arbitrary in \S\S\ref{sec:intro} and~\ref{subsec:parameters}; elsewhere $B$, $R_\mm$, $B_X$, $(R_X)_{\mm_X}$ or $T_{p,h}$); an integer in Lemma~\ref{lem:boundary}(b) and Appendix~\ref{app:constants} & \S\S\ref{sec:intro}, \ref{sec:setup}, \ref{subsec:transfer}, \ref{sec:algebra}, \ref{sec:higher}; \S\ref{sec:neariso}, App.~\ref{app:constants}\\
$\kappa$, $\kappa'$ & residue fields in Appendix~\ref{sec:poles} & App.~\ref{sec:poles}\\
$K$ & kernel of a minimal free cover (\S\S\ref{sec:setup}, \ref{sec:windows}, \ref{sec:final}, \ref{subsec:parameters}; $K_Q$ its image at order $Q$; $K'$, $K''$ in the proof of Theorem~\ref{transfer}); $\operatorname{Frac}V_p$ in \S\ref{subsec:transfer}; never the canonical class, written $K_Y$, $K_X$ & \S\S\ref{sec:setup}, \ref{sec:windows}, \ref{sec:final}, \ref{subsec:transfer}, \ref{sec:algebra}\\
$F$ & $M/\operatorname{tors}_BM$ in the proof of Corollary~\ref{cor:mcm}(b); $f_*W$ in Lemma~\ref{lem:surface}; the function field of the plane in Sections~\ref{sec:exact} and~\ref{sec:windows}; the target of $g$ in Lemma~\ref{lem:neariso}; a free module in Section~\ref{sec:algebra}; $\operatorname{Frac}A$ in Appendix~\ref{sec:poles} & \S\S\ref{sec:setup}--\ref{sec:neariso}, \ref{sec:algebra}, App.~\ref{sec:poles}\\
$\rho$, $\rho_p$ & rank of the image of $g$ in Lemma~\ref{lem:neariso}; ranks in the proof of Proposition~\ref{change}; a rational action in Appendix~\ref{sec:poles} & \S\S\ref{sec:neariso}, \ref{subsec:parameters}, App.~\ref{app:constants}, \ref{sec:poles}\\
$g$ & the map $E\to F$ of Lemma~\ref{lem:neariso} (elsewhere the number of generators $\beta_p$) & \S\ref{sec:neariso}, App.~\ref{app:constants}\\
$B$, $\bar B$ & arbitrary module-finite $\Lambda$-algebras & \S\ref{subsec:transfer-alg}\\
$s$, $s_A(M)$ & an integer in Appendices~\ref{hull:section} and~\ref{sec:poles}; the order of the determinant ideal & App.~\ref{hull:section}, \ref{sec:poles}\\
\bottomrule
\end{longtable}}

\section{Two estimates for sheaves on \texorpdfstring{$Y$}{Y}}\label{sec:estimates}

We now use the map $f\colon Y\to\PP^2$ to compare rank and
cohomology. For a coherent sheaf $G$ on $Y$ write
$G(n)=G\otimes\OO_Y(nH)$, $\deg G=c_1(G)\cdot H/d$ and
$\mu(G)=\deg G/\rk G$ for $\rk G>0$. With this normalization twisting
by $H$ raises slopes by one. On $\PP^2$ we use ordinary degree and
slope, so that pullback by $f$ preserves slopes. We filter
torsion-free sheaves by their Harder--Narasimhan filtrations with
respect to $H$, whose successive quotients are semistable with strictly
decreasing slopes, and write $\mu_{\max}$, $\mu_{\min}$ for the extreme
slopes. By finiteness of $f$ and the projection formula,
\[
 H^i(Y,G(n))=H^i\bigl(\PP^2,(f_*G)(n)\bigr).
\]

On the plane, we read off first cohomology of a semistable sheaf after
a twist that puts its slope between $-2$ and $-1$; there Riemann--Roch
and Bogomolov's inequality bound $h^1$ from below by a nonnegative
multiple of the discriminant. Different factors of
$f_*W$ may need different twists. The point of the next lemma is that
a bound on the slopes of $W$ determines a finite range of twists that
works for all factors, whatever the rank. Put
\[
 C_*=\lceil|\lambda|\rceil+6,\qquad
 J_w=[-w-C_*,C_*]\cap\ZZ,\qquad \cs=\frac{\sigma-d}{8}.
\]

\begin{lemma}[First cohomology on a window]\label{lem:surface}
If the Harder--Narasimhan slopes of a torsion-free sheaf $W$ on $Y$ lie
in $[0,w)$ for a positive integer $w$, then
\[
 \sum_{t\in J_w} h^1(Y,W(t))\ge \cs\,\rk W .
\]
\end{lemma}
\begin{proof}
We adapt the argument of \cite[Section~2, especially Proposition~2.4]{PaperI}
by keeping track of the twists actually used.
We may suppose $W\ne0$. Since $f$ is finite and surjective, $F=f_*W$
is torsion-free: its torsion subsheaf is an $\sA$-submodule, hence the
direct image of a subsheaf of $W$ supported on a proper closed subset,
which vanishes.

\medskip\noindent
\textbf{Which twists are needed?}
For $F$ one has
\[
 \mu_{\max}(F)\le\mu_{\max}(W),\qquad
 \mu_{\min}(F)\ge\mu_{\min}(W)-\lambda-3 .
\]
For the first inequality let $F_1$ be the first term of the
Harder--Narasimhan filtration of $F$. The inclusion $F_1\hookrightarrow
f_*W$ corresponds by adjunction to a nonzero map $f^*F_1\to W$.
Since $f$ is finite and separable, $f^*F_1$ is semistable
\cite[Lemmas~3.2.1--3.2.2]{HL}. Thus
$\mu_{\max}(F)=\mu(f^*F_1)\le\mu_{\max}(W)$.
For the second, apply the first to
$F^*=f_*(W^*\otimes\omega_Y)(3)$, by finite duality.
Dualization negates and reverses the extremal slopes: for torsion-free
$G$ one has $\mu_{\max}(G^*)=-\mu_{\min}(G^{**})=-\mu_{\min}(G)$, since
$G$ and $G^{**}$ agree off finitely many points.

Let $(n_j,\gamma_j)$ be the ranks and slopes of the
Harder--Narasimhan factors $Q_j$ of $F$, and put
$\Delta_j=\gamma_j^2-2\ch_2(Q_j)/n_j\ge0$ by Bogomolov's
inequality \cite[Theorem~3.4.1]{HL}. Riemann--Roch on the plane gives
\[
 \frac{\chi(Q_j(n))}{n_j}
 =\frac12(\gamma_j+n+3/2)^2-\frac18-\frac{\Delta_j}{2}.
\]
This explains the choice of slopes between $-2$ and $-1$. For
these slopes the first two terms on the right have nonpositive sum.
Fix $n$ and let $U_n\subset V_n\subset F(n)$ be the terms of the
twisted filtration with slopes $>-1$ and $\ge-2$, respectively.
By Serre duality $H^2(U_n)=0$, and $H^0(F(n)/V_n)=0$ because
all the slopes of this quotient are negative. The two exact
sequences therefore give an injection and a surjection,
\[
 H^1(V_n)\hookrightarrow H^1(F(n)),\qquad
 H^1(V_n)\twoheadrightarrow H^1(V_n/U_n).
\]
In particular
\[
 h^1(F(n))\ge -\chi(V_n/U_n)
 \ge \tfrac12\sum_{-2\le\gamma_j+n\le-1}n_j\Delta_j .
\]
Every factor occurs for at least one $n\in J_w$. Indeed, take
$n=-2-\lfloor\gamma_j\rfloor$. The slope bounds
$-\lambda-3\le\gamma_j<w$ give
$-w-1\le n\le\lceil\lambda\rceil+1$. Since $\Delta_j\ge0$, we may
count each factor just once when we sum over $J_w$. This gives
\begin{equation}\label{eq:plane}
 \sum_{n\in J_w}h^1(W(n))\ \ge\
 \tfrac12\left(\sum_j n_j\gamma_j^2-2\ch_2(F)\right).
\end{equation}

\medskip\noindent
\textbf{Where the signature enters.}
We have estimated $h^1$ using the filtration of $F$ on the plane.
To introduce the invariants of $Y$, we compare this filtration
with the pushforward of the filtration of $W$. We recall the
calculation of \cite[Lemma~5.5 and Proposition~9.1]{An3}.
Write $G_i$ for the semistable factors of $W$, of ranks $r_i$,
and put $\alpha_i=\mu(G_i)-(\lambda+3)/2$.
Comparison of the linear coefficients in Riemann--Roch gives
$\mu(f_*G_i)=\alpha_i$. The constant coefficients give
\[
 2\ch_2(f_*G_i)\le d r_i\alpha_i^2-\frac{\sigma-d}{4}r_i .
\]
Indeed on $Y$, writing $\xi=c_1(G_i)/r_i$, Bogomolov and Hodge index
give
\[
 \chi(G_i)/r_i\le
 \tfrac12(\xi-K_Y/2)^2-\sigma/8
 \le \tfrac d2(\mu(G_i)-\lambda/2)^2-\sigma/8 .
\]
Subtracting $d(1+3\alpha_i/2)$ from
$d(\alpha_i+3/2)^2/2$ gives $d\alpha_i^2/2+d/8$, and
$\chi(f_*G_i)=d r_i(1+3\alpha_i/2)+\ch_2(f_*G_i)$.
The filtration of $F$ by the images of the filtration of $W$
has decreasing quotient slopes $\alpha_i$. Its polygon lies below
the Harder--Narasimhan polygon, since the degree of a subsheaf is
bounded above by that polygon at its rank. To see this, let
$F'\subset F$ have rank $r'$ and intersect it with the
Harder--Narasimhan filtration $(F_j)$ of $F$. Each quotient
$(F'\cap F_j)/(F'\cap F_{j-1})$ embeds in $Q_j$ (and vanishes if its
rank is zero, since $Q_j$ is torsion-free), so by semistability its
degree is at most $\gamma_j$ times its rank $r'_j\le n_j$. Hence
$\deg F'\le\sum_j\gamma_jr'_j$, and since the $\gamma_j$ decrease,
$0\le r'_j\le n_j$ and $\sum_jr'_j=r'$, this sum is at most the value
of the polygon at $r'$ (compare \cite[Lemmas~2.2--2.3]{PaperI} and,
for a split bundle on the plane, \cite[Lemma~2.4]{An2}). Applied to
the images of the terms of the filtration of $W$, this places the
vertices of the first polygon, and by concavity the whole polygon,
below the second. Thus
$\sum_j n_j\gamma_j^2\ge\sum_i dr_i\alpha_i^2$.
Indeed, write $\mathsf p$ and $\mathsf q$ for the upper and lower polygons,
viewed as piecewise linear functions of the rank. The difference
between the two sums is
\[
 \int\bigl((\mathsf p')^2-(\mathsf q')^2\bigr)
 =\int(\mathsf p'-\mathsf q')^2+2\int \mathsf q'(\mathsf p-\mathsf q)' .
\]
The second integral on the right is nonnegative by summation by
parts. Each drop of $\mathsf q'$ is multiplied by the nonnegative value
of $\mathsf p-\mathsf q$ at that point, and $\mathsf p-\mathsf q$ vanishes at both endpoints.

Using additivity of $\ch_2$ in \eqref{eq:plane}, we conclude that
\[
 \sum_{n\in J_w} h^1(W(n))
 \ge \frac12\sum_i\bigl(dr_i\alpha_i^2-2\ch_2(f_*G_i)\bigr)
 \ge \frac{\sigma-d}{8}\sum_i r_i .
\]
\end{proof}
\begin{remark}[All twists]\label{rem:alltwists}
The restriction to $J_w$ only serves to make the set of twists finite
and independent of $\rk W$. Summed over all twists, the same proof
gives $\sum_{t\in\ZZ}h^1(W(t))\ge\cs\rk W$ for every nonzero
torsion-free $W$, with no condition on the slopes, since every
Harder--Narasimhan factor of $f_*W$ is then accounted for in some
twist; the sum may be infinite. For vector bundles and $\sigma>d$,
\cite[Corollary~8.3(a)]{Polygons} gives the better constant
$(\sigma-d)/6$, as explained in \cite[Remark~2.9]{PaperI}. The graded
case in Section~\ref{subsec:idea} uses only the bound with
denominator eight.
\end{remark}

The use of characteristic zero is important here. We applied
Bogomolov's inequality both on the plane and on $Y$, and used
separability of the projection; below we also use Bertini's theorem for
pullbacks of general lines. In positive characteristic, iterated
Frobenius pushforwards of a line bundle can have unbounded rank and
bounded total first cohomology \cite[Remark~2.19(3)]{Sone}. In fact
every $F$-finite local ring of positive characteristic admits an
ordinary lim Cohen--Macaulay sequence \cite[Theorem~5.4]{BHM}.

The second estimate is an elementary upper bound for global sections.
A \emph{general section} means a general linear combination $x$ of
$x_0,x_1,x_2$. Its zero divisor $Y_x$ is the inverse image of a general
line in $\PP^2$. It is smooth by Bertini and integral by connectedness
of ample divisors, and it can avoid any prescribed finite set of closed
points and contain none of a prescribed finite collection of curves.
When a single section is used for several sheaves or twists, we impose
the finitely many open conditions simultaneously. The section may
depend on the sheaves, whereas the estimates are uniform.

\begin{lemma}[Global sections]\label{lem:sections}
Let $G$ be torsion-free on $Y$, and let $G_0$ be the image of
$H^0(G)\otimes\OO_Y\to G$. Then
\[
 h^0(G)-h^0(G(-1))\le\rk G_0+d\deg G_0 .
\]
Consequently, if $\mu_{\max}(G)\le q$ for an integer $q\ge0$, then
\[
 h^0(G)\le F_d(q)\rk G,\qquad F_d(q)=(q+1)(1+dq/2).
\]
\end{lemma}
\begin{proof}
Choose a general section $x$ whose zero divisor $Y_x$ avoids the
non-locally-free locus of $G_0$. Then $G_0|_{Y_x}$ is a globally
generated vector bundle of rank $\rk G_0$ and degree $d\deg G_0$ on the
smooth integral curve $Y_x$. A globally generated bundle of rank $a$
and degree $e$ on such a curve has at most $a+e$ sections: take $a$
generically independent sections and bound the sections of the torsion
cokernel by its length. Since $H^0(G_0)=H^0(G)$ and
$H^0(G_0(-1))\subset H^0(G(-1))$, restriction to $Y_x$ gives
\[
 h^0(G)-h^0(G(-1))\le h^0(G_0)-h^0(G_0(-1))\le\rk G_0+d\deg G_0 .
\]
If $\mu_{\max}(G)\le q$, then $G(-n)$ has no sections for $n>q$, and for
$0\le n\le q$ the image of its sections has degree at most $(q-n)\rk G$.
Summing the first estimate over $0\le n\le q$ gives
$h^0(G)\le\sum_{n=0}^q\bigl(1+d(q-n)\bigr)\rk G=F_d(q)\rk G$.
\end{proof}

\section{Modules of zero Euler defect}\label{sec:exact}

In this section we prove the following special case of
Theorem~\ref{thm:main}. It introduces the sheaf construction and the
window argument in a setting where the error terms vanish; the
comparison of Section~\ref{sec:neariso} is the additional ingredient of
the general case.

\begin{theorem}\label{thm:exact}
If $\sigma>d$, then $B$ has no nonzero finite maximal Cohen--Macaulay
module. Equivalently, $\chi_1(\mathbf x;M)>0$ for every nonzero
finite $B$-module $M$.
\end{theorem}

The two statements are equivalent by Lemma~\ref{lem:defect}. Throughout
this section $M$ is a nonzero finite $B$-module with $k(M)=0$, and we
derive a contradiction. By Lemma~\ref{lem:defect}, $M$ is free over
$A$. We fix an isomorphism $M\simeq A^b$, where $b=dr>0$, and put
\[
 b_*=b/d=\rk_BM .
\]
Multiplication by $\beta_p$ is a matrix $X_p\in\operatorname{Mat}_b(A)$
with $X_0=I_b$. By Section~\ref{subsec:presentation} the $X_p$ satisfy
the relations of $R$ exactly: each chosen linear relation among the
$\beta_p$ holds for the $X_p$, and
$X_pX_{p'}=\sum_lc^l_{pp'}X_l$. We also fix
\[
 s=2D
\]
(any integer $s\ge D$ would do in this section; we use the value of
Section~\ref{sec:windows}).

\subsection{Taylor components}
Write $X_p=\sum_{l\ge0}X_p^{[l]}$, where $X_p^{[l]}$ is a $b\times b$
matrix of forms of degree $l$ in $x_0,x_1,x_2$, and $X_p^{[l]}=0$ for
$l<0$. Since $\beta_p$ is homogeneous of degree $d_p$ in $R$, we say
that $X_p^{[l]}$ has \emph{shift} $q=l-d_p$. For example, a quadratic
entry in the matrix of a generator of degree three has shift $-1$.
Shifts add under composition, and nonzero parts have $q\ge-D$. For
$q\in\ZZ$ and $v\in\CC^b$ put
\[
 \phi_q(\beta_p,v)=X_p^{[q+d_p]}v ,
\]
so that $\phi_q=0$ for $q<-D$.
This column of forms of degree $q+d_p$ is a morphism
$\OO(-d_p)\to\OO(q)^b$. Each linear relation holds for the $X_p$ in
every degree separately, so these morphisms are compatible with the
presentation of $\sA$. They define $\OO_{\PP^2}$-linear maps
$\phi_q(\,\cdot\,,v)\colon\sA\to\OO(q)^b$, depending linearly on $v$.
Since $X_0=I_b$ we have $\phi_0(1,v)=v$ and $\phi_q(1,v)=0$ for
$q\neq0$.

We record all shifts at once by a formal variable $z$, putting
\[
 \phi(a,v)=\sum_{q\ge-D}z^q\phi_q(a,v)
\]
for a local section $a$ of $\sA$. The coefficient of $z^n$ is a local
section of $\OO(n)^b$; the variable $z$ records the twist and has
nothing to do with $x_0,x_1,x_2$. Each $\phi_q(a,\cdot\,)$ extends
$\OO$-linearly to $\OO(n)\otimes\CC^b\to\OO(n+q)^b$. For a series
$\xi=\sum_{n\ge-D}z^n\xi_n$ with $\xi_n$ a local section of $\OO(n)^b$
we put
\[
 \phi(a,\xi)=\sum_u z^u\sum_{q+n=u}\phi_q(a,\xi_n);
\]
each coefficient is a finite sum.

\begin{lemma}[Product identity]\label{lem:prod-exact}
For local sections $a,a'$ of $\sA$ and $v\in\CC^b$,
\[
 \phi\bigl(a,\phi(a',v)\bigr)=\phi(aa',v).
\]
In particular, all coefficients of index less than $-D$ on the left
vanish.
\end{lemma}
\begin{proof}
Both sides are $\OO$-bilinear in $(a,a')$, and $\sA$ is generated by
the images of the $\beta_p$. So we may take $a=\beta_p(h)$ and
$a'=\beta_{p'}(h')$, with $h,h'$ local sections of $\OO(-d_p)$ and
$\OO(-d_{p'})$. The coefficient of $z^q$ on the left is $hh'$ times
$\sum_{l+l'=q+d_p+d_{p'}}X_p^{[l]}X_{p'}^{[l']}v$, which is the part
of degree $q+d_p+d_{p'}$ of $X_pX_{p'}v$. On the right
$aa'=hh'\sum_lc^l_{pp'}\beta_l$, and the coefficient of $z^q$ is
$hh'\sum_lc^l_{pp'}X_l^{[q+d_l]}v$, the part of the same degree of
$\sum_lc^l_{pp'}X_lv$. The multiplication table gives equality.
\end{proof}

The vanishing below $-D$ holds only for the sum. Individual terms
$\phi_u(a,\phi_{u'}(a',v))$ with $u+u'<-D$ need not vanish. This is why
the construction below composes before it truncates.

\subsection{The sheaf \texorpdfstring{$L$}{L}}
Fix an integer $N\ge0$ and put
$\sG=\bigoplus_{n=-D}^N\OO(n)^b$. For a series
$\xi=\sum_nz^n\xi_n$ write
$[\xi]_{[-D,N]}=\sum_{n=-D}^Nz^n\xi_n\in\sG$. The sheaf
$\HHom_\OO(\sA,\sG)$ is an $\sA$-module via
$(a'\cdot\psi)(a)=\psi(aa')$. Consider the $\sA$-linear map
\begin{equation}\label{eq:col}
 \col\colon\sA\otimes_\OO\Bigl(\bigoplus_{e=0}^{N+D}\OO(e)\otimes\CC^b\Bigr)
 \longrightarrow\HHom_\OO(\sA,\sG),\qquad
 a'\otimes z^ev\longmapsto\Bigl(a\mapsto\bigl[z^e\phi(aa',v)\bigr]_{[-D,N]}\Bigr).
\end{equation}
Here $z^ev$ is local notation for $u\otimes v$ with $u$ a local frame
of $\OO(e)$: the factor $z^e$ shifts indices by $e$, $u$ multiplies the
coefficients, and the formula extends $\OO$-linearly. One should think
of
$\col(a'\otimes z^ev)$ as a column of an infinite matrix: evaluated on
$a$, it gives the action of $aa'$ on $v$, shifted by $e$ and truncated.
Since $f$ is finite, a quasi-coherent $\sA$-module on $\PP^2$ is the
same as a quasi-coherent $\OO_Y$-module. Let $L$ be the sheaf on $Y$ with
$f_*L=\im(\col)$.

\begin{lemma}\label{lem:L}
\begin{enumerate}[label=(\alph*)]
\item $L$ is torsion-free, and its Harder--Narasimhan slopes lie in
 $[0,N+3+\lambda]$.
\item Shifting the index in $\sG$ up by one and discarding index $N+1$
 induces a map $z\colon L(1)\to L$.
\item For every $t$, the map $z^s\colon L(s)\to L$ induces zero from
 $H^1(Y,L(s+t))$ to $H^1(Y,L(t))$.
\item $\rk L\ge(N+1)b_*$, and $\rk\ker\bigl(z^e\colon L(e)\to
 L\bigr)\le eb_*$ for every $e\ge1$.
\end{enumerate}
\end{lemma}
\begin{proof}
(a) By finite duality,
$\HHom_\OO(\sA,\OO(n))=f_*\bigl(\omega_Y(n+3)\bigr)$. So $L$ is a
subsheaf of $\bigoplus_{n=-D}^N\omega_Y(n+3)^b$, which is locally free
with slopes $\lambda+n+3\le N+3+\lambda$. In particular $L$ is
torsion-free. By the projection formula the source of
\eqref{eq:col} corresponds on $Y$ to
$\bigoplus_{e=0}^{N+D}\OO_Y(e)^b$, so $L$ is a torsion-free quotient of
a sum of line bundles of slopes $e\ge0$. Hence $\mu_{\min}(L)\ge0$.

(b) The shift commutes with the $\sA$-action, so it suffices to check
generators. For $e<N+D$ the shift of $\col(a'\otimes z^ev)$ is
$\col(a'\otimes z^{e+1}v)$. The only possible discrepancy is the
coefficient of index $-D-1$ of $z^e\phi(aa',v)$, which vanishes because
$\phi(aa',v)$ has no terms below $-D$. For $e=N+D$ the shift is zero,
since $z^{N+D+1}\phi(aa',v)$ has no terms of index at most $N$.

(c) We factor $f_*(z^s)$ through a sum of line bundles on the plane.
Let $\ev\colon(f_*L)(s)\to\sG(s)$ be evaluation at $1\in\sA$. Let
$\ins\colon\sG(s)=\bigoplus_{n=-D}^N\OO(n+s)^b\to f_*L$ send a local
section $\xi$ of the summand $\OO(n+s)^b$ to
$\col(1\otimes z^{n+s}\xi)$ if $n+s\le N+D$, and to zero otherwise.
This is legitimate since $n+s\ge s-D\ge0$. Both maps are
$\OO$-linear, which is all we need for cohomology on the plane. We
claim that $\ins\circ\ev=z^s$.

It suffices to check this on $\psi=\col(a'\otimes z^ev)$. Then
$\psi(1)=\sum_{\ell=-D}^Nz^\ell\phi_{\ell-e}(a',v)$. After applying
$\ins$ and evaluating at $a$, the coefficient of index $n\in[-D,N]$ is
$\sum_\ell\phi_{n-s-\ell}\bigl(a,\phi_{\ell-e}(a',v)\bigr)$, summed over
$-D\le\ell\le\min(N,N+D-s)$. A nonzero term of the full convolution
$\sum_{u+u'=n-s-e}\phi_u(a,\phi_{u'}(a',v))$ has $u'=\ell-e\ge-D$ and
$u=n-s-\ell\ge-D$. Hence $e-D\le\ell\le n-s+D\le N+D-s$, so the
restricted sum is the full convolution. By
Lemma~\ref{lem:prod-exact} it equals $\phi_{n-s-e}(aa',v)$, which is the
coefficient of index $n$ of $(z^s\psi)(a)$. Indeed, if $n-s<-D$ then
both vanish, because $n-s-e<-D$.

Since $H^1(\PP^2,\OO(n))=0$ for all $n$, the map induced by $z^s$ on
$H^1(\PP^2,(f_*L)(s+t))$ factors through zero. This is the assertion,
by finiteness of $f$.

(d) The columns with $a'=1$ and $0\le e\le N$ evaluate at $1$ to
$[z^e\phi(1,v)]_{[-D,N]}=z^ev$. So the composite of $\col$ on these
summands with evaluation at $1$ is the inclusion
$\bigoplus_{e=0}^N\OO(e)^b\hookrightarrow\sG$. Hence
$\rk(f_*L)\ge(N+1)b$, and $\rk L\ge(N+1)b_*$ since the rank on $Y$ is
$1/d$ times the rank on the plane.

For the kernel we work at the generic point of the plane, with
function field $F$, and trivialize all twists. Let
$V=(f_*L)\otimes F$; the shift $z$ is nilpotent on $V$, so $V$ is a
module over $F[[z]]$. Let $\Pi$ be the $F[[z]]$-span of the series
$\phi(a',v)$, $a'\in\sA\otimes F$, $v\in F^b$, inside
$z^{-D}F[[z]]^b$. It is free of rank at most $b$, since $F[[z]]$ is a
discrete valuation ring. The map $\Pi\to V$,
$\xi\mapsto\bigl(a\mapsto[\phi(a,\xi)]_{[-D,N]}\bigr)$, sends
$z^e\phi(a',v)$ to $\col(a'\otimes z^ev)$ for $e\le N+D$, by
Lemma~\ref{lem:prod-exact}, and to zero for larger $e$. Since only
finitely many coefficients of $\xi$ affect $[\phi(a,\xi)]_{[-D,N]}$,
the map is also compatible with combinations of these series with
coefficients in $F[[z]]$. So it is onto.
It commutes with $z$ because, again by Lemma~\ref{lem:prod-exact},
$\phi(a,\xi)$ has no terms below $-D$ for $\xi\in\Pi$. Hence $V$ is
generated by at most $b$ elements over $F[[z]]$, and
\[
 \dim_F\ker(z^e|_V)=\dim_F(V/z^eV)\le eb ,
\]
where the equality is rank--nullity for the endomorphism $z^e$ of the
finite-dimensional $F$-vector space $V$.
Dividing by $d$ gives the bound on $Y$.
\end{proof}

\subsection{Slope intervals}
For an integer $j$ let $L_{\ge j}\subset L$ be the
Harder--Narasimhan subsheaf with slopes at least $j$, and put
\[
 r_j=\rk L_{\ge j},\qquad
 \delta(j)=(N+1-j)\,b_*-r_j,\qquad
 s_\lambda=\max\bigl(0,\lfloor\lambda+3\rfloor\bigr).
\]
The function $\delta$ compares $L$ with the ideal situation in which
each of the $N+1$ unit intervals of slopes in $[0,N+1)$ carries rank
exactly $b_*$. The next lemma says that $L$ is close to this ideal.

\begin{lemma}\label{lem:slopes-exact}
\begin{enumerate}[label=(\alph*)]
\item $0\le r_j-r_{j+1}\le b_*$ for every $j$. In particular $\delta$
 is nonincreasing.
\item $-s_\lambda b_*\le\delta(j)\le0$ for $0\le j\le N+1$.
\item Let $j,e\ge0$ and $w\ge1$ be integers. The map
 $(L_{\ge j}/L_{\ge j+w})(e)\to L_{\ge j+e}/L_{\ge j+e+w}$ induced by
 $z^e$ has cokernel of rank at most $\delta(j)-\delta(j+e)$ and kernel
 of rank at most $\delta(j+w)-\delta(j+e+w)$.
\end{enumerate}
\end{lemma}
\begin{proof}
(a) The sheaf $L_{\ge j}(1)$ has all slopes at least $j+1$, so $z$ maps
it into $L_{\ge j+1}$. The kernel has rank at most $b_*$ by
Lemma~\ref{lem:L}(d), so $r_{j+1}\ge r_j-b_*$.

(b) By Lemma~\ref{lem:L}(a) we have $L_{\ge0}=L$, so
$\delta(0)=(N+1)b_*-\rk L\le0$ by Lemma~\ref{lem:L}(d). Also
$L_{\ge j}=0$ for $j>N+3+\lambda$. By (a), $r_{N+1}$ is the sum of at
most $s_\lambda$ differences $r_j-r_{j+1}\le b_*$, so
$\delta(N+1)=-r_{N+1}\ge-s_\lambda b_*$. Monotonicity gives the bounds
in between.

(c) By Lemma~\ref{lem:L}(d) the image of $L_{\ge j}(e)$ in $L_{\ge j+e}$
has rank at least $r_j-eb_*$. So the cokernel has rank at most
$r_{j+e}-r_j+eb_*=\delta(j)-\delta(j+e)$. The rank of the kernel is
the rank of the source minus that of the target plus that of the
cokernel. This is at most
$(r_j-r_{j+w})-(r_{j+e}-r_{j+e+w})+\delta(j)-\delta(j+e)
=\delta(j+w)-\delta(j+e+w)$.
\end{proof}

\subsection{Windows}
Lemma~\ref{lem:L}(c) says that $z^s$ kills first cohomology, and
Lemma~\ref{lem:surface} bounds first cohomology from below. To play
them against each other we need a part of $L$ on which $z^s$ is
injective with cokernel of finite length, with slopes in an interval of
fixed width $w$, so that
Lemma~\ref{lem:surface} applies with the fixed set of twists $J_w$. We
cut $L$ into windows of slopes $[is,is+w)$ and compare consecutive
windows.

Fix integers $w,m\ge1$ and take $N=ms+w+1$. For $0\le i\le m$ put
\[
 E_i=\bigl(L_{\ge is}/L_{\ge is+w}\bigr)(-is),
\]
and for $0\le i<m$ let $g_i\colon E_i\to E_{i+1}$ be the map induced by
$z^s$, as in Lemma~\ref{lem:slopes-exact}(c). Thus there are $m+1$
windows and $m$ transitions. Write $\rho_i$ for the rank of its
image and
\[
 \varepsilon_i=\rk\ker g_i+\rk\coker g_i+|\deg E_{i+1}-\deg E_i| .
\]
Thus $\varepsilon_i$ measures how far $g_i$ is from an isomorphism up
to finite length, and $wb_*-\rho_i$ how far the window is from carrying
its ideal rank.

\begin{lemma}\label{lem:tele-exact}
\begin{enumerate}[label=(\alph*)]
\item Each $E_i$ is torsion-free with Harder--Narasimhan slopes in
 $[0,w)$, and $0\le\deg E_i\le w\rk E_i\le w^2b_*$.
\item With $C_w=w^2+(3w+3)s_\lambda$,
 \[
  \sum_{i=0}^{m-1}\bigl(wb_*-\rho_i+\varepsilon_i\bigr)\le C_w\,b_* .
 \]
\item Each summand in (b) is nonnegative and lies in $d^{-1}\ZZ$.
\end{enumerate}
\end{lemma}
\begin{proof}
(a) The window collects the Harder--Narasimhan factors of $L$ with
slopes in $[is,is+w)$, twisted down by $is$. Its rank is
$r_{is}-r_{is+w}\le wb_*$ by Lemma~\ref{lem:slopes-exact}(a).

(b) By Lemma~\ref{lem:slopes-exact}(c) with $e=s$,
\[
 \rk\coker g_i\le\delta(is)-\delta\bigl((i+1)s\bigr),\qquad
 \rk\ker g_i\le\delta(is+w)-\delta\bigl((i+1)s+w\bigr).
\]
Both telescope when summed over $i$. Since all arguments lie in
$[0,N+1]$, each sum is at most $s_\lambda b_*$ by
Lemma~\ref{lem:slopes-exact}(b). Next,
\[
 wb_*-\rk E_i=\delta(is)-\delta(is+w)
 =\sum_{a=0}^{w-1}\bigl(\delta(is+a)-\delta(is+a+1)\bigr)
 \le\sum_{a=0}^{w-1}\bigl(\delta(is+a)-\delta(is+a+s)\bigr),
\]
because $\delta$ is nonincreasing and $s\ge1$. For each $a$ the sum
over $i$ telescopes to at most $s_\lambda b_*$. Since
$\rho_i=\rk E_i-\rk\ker g_i$, we get
$\sum_i(wb_*-\rho_i)\le(w+1)s_\lambda b_*$.

For the degrees, note that $\deg E_{i+1}-\deg E_i=\deg\coker
g_i-\deg\ker g_i$. The cokernel is a quotient of $E_{i+1}$, so it has
nonnegative degree, including its torsion. The kernel is a subsheaf of
$E_i$, so $\deg\ker g_i\le w\rk\ker g_i$. Thus each drop in degree is
at most $w\rk\ker g_i$. The total variation is the final degree minus
the initial degree plus twice the sum of the drops, so by (a)
\[
 \sum_i|\deg E_{i+1}-\deg E_i|\le w^2b_*+2w\,s_\lambda b_* .
\]
Adding the four bounds gives (b).

(c) We have $\rho_i\le\rk E_i\le wb_*$. Ranks on $Y$ are integers,
$b_*=b/d$, and degrees lie in $d^{-1}\ZZ$.
\end{proof}

Since $z^s$ kills first cohomology on all of $L$, the image of $H^1$
under $g_i$ can only come from the ends of the windows. These are the
classes of $E_i$ that do not lift to $L_{\ge is}$, and the classes of
$E_{i+1}$ that die once the slopes below $(i+1)s$ are restored. Both
are controlled by finitely many factors of rank at most $b_*$.

\begin{lemma}[End effects]\label{lem:ends-exact}
Put $s_*=\lceil|\lambda|\rceil+C_*$ and
$\Cend=(s_*+1)(s_*+2)F_d(s_*)$. For $0\le i<m$,
\[
 \sum_{t\in J_w}\dim\im H^1\bigl(g_i(t)\bigr)\le\Cend\,b_* .
\]
The constant $\Cend$ depends only on $d$ and $\lambda$, not on
$w,m,N$ or $b$.
\end{lemma}
\begin{proof}
Put $X=L(-is)$ and $X'=L(-(i+1)s)$, so that $z^s$ gives a map $X\to X'$
that is zero on $H^1$ in every twist. Write $X_{\ge a}$ for the
Harder--Narasimhan subsheaf with slopes at least $a$ and $X_{<a}$ for
the quotient, and similarly for $X'$. Then $E_i=X_{\ge0}/X_{\ge w}$,
and $E_{i+1}$ is a subsheaf of $X'_{<w}$ with quotient $X'_{<0}$. Fix
$t\in J_w$ and suppress the twist. The composite
\[
 H^1(X_{\ge0})\xrightarrow{\ \alpha\ }H^1(E_i)\xrightarrow{H^1(g_i)}
 H^1(E_{i+1})\xrightarrow{\ \gamma\ }H^1(X'_{<w})
\]
vanishes, since it factors through $H^1(X)\to H^1(X')$. Hence
$\dim\im H^1(g_i)\le\dim\coker\alpha+\dim\ker\gamma$, and
\[
 \dim\im H^1(g_i(t))\le h^2\bigl(X_{\ge w}(t)\bigr)+h^0\bigl(X'_{<0}(t)\bigr).
\]
We bound both terms through the subquotients $X_{\ge j}/X_{\ge j+1}$.
Their Harder--Narasimhan slopes lie in $[j,j+1)$, and their ranks are
at most $b_*$ by Lemma~\ref{lem:slopes-exact}(a).

Let $G$ be such a subquotient of $X_{\ge w}$, so $j\ge w$. By Serre
duality $h^2(G(t))=h^0(G(t)^\vee\otimes\omega_Y)$, which vanishes
unless $\mu_{\min}(G(t))\le\lambda$, hence unless $j+t\le\lambda$.
Write $t=-w-C_*+a$ and $j=w+j'$; then $a,j'\ge0$ and
$a+j'\le\lambda+C_*\le s_*$. Since $\mu_{\min}(G(t))\ge j+t\ge-C_*$,
the sheaf $G(t)^\vee\otimes\omega_Y$ has maximal slope at most
$\lambda+C_*\le s_*$, and Lemma~\ref{lem:sections} gives
$h^2(G(t))\le F_d(s_*)b_*$. Now let $G$ be such a subquotient of
$X'_{<0}$, so $j\le-1$. Then $h^0(G(t))$ vanishes unless
$\mu_{\max}(G(t))\ge0$, hence unless $j\ge-t$. This forces
$1\le t\le C_*$, and then $\mu_{\max}(G(t))<t\le s_*$, so
$h^0(G(t))\le F_d(s_*)b_*$. Both $h^2$ and $h^0$ are subadditive in
exact sequences. There are at most $(s_*+1)(s_*+2)/2$ pairs in the
first range and at most $C_*(C_*+1)/2$ in the second, which proves the
lemma.
\end{proof}

\subsection{Proof of Theorem~\ref{thm:exact}}
Choose $w$ with $\cs w>\Cend$. This is possible because $\Cend$ does
not depend on $w$. Then choose $m>C_wb$ and put $N=ms+w+1$. By
Lemma~\ref{lem:tele-exact}, the $m$ summands
$wb_*-\rho_i+\varepsilon_i$ are nonnegative elements of $d^{-1}\ZZ$
with sum at most $C_wb_*<m/d$. So one of them vanishes.

For this $i$ we have $\rho_i=wb_*$ and $\varepsilon_i=0$. The kernel of
$g_i$ is torsion-free of rank zero, hence zero. The cokernel is a
torsion sheaf of degree $\deg E_{i+1}-\deg E_i=0$; since $H$ is ample,
it has finite support. Hence $H^1(g_i(t))$ is onto for every $t$, and
$E_{i+1}$ has rank $wb_*$ and slopes in $[0,w)$.
Lemmas~\ref{lem:surface} and~\ref{lem:ends-exact} give
\[
 \cs w\,b_*\le\sum_{t\in J_w}h^1\bigl(E_{i+1}(t)\bigr)
 =\sum_{t\in J_w}\dim\im H^1\bigl(g_i(t)\bigr)\le\Cend\,b_* .
\]
Since $b_*>0$, this contradicts the choice of $w$.\qed

\begin{remark}[What changes when $k>0$]\label{rem:changes}
The proof used the exactness of the relations in three places, and
each is replaced in Sections~\ref{sec:windows}--\ref{sec:final}.
\begin{enumerate}[label=(\arabic*)]
\item The relations hold only on a subspace of constant vectors, and
 only up to a fixed order $Q$. The space $\CC^b$ is replaced by a
 chain $Z_0\subset\dots\subset Z_{m+1}$ of subspaces of codimension
 $O(\tau)$, and $L$ by a chain $L_0\subset\dots\subset L_m$, with
 $z^s\colon L_i(s)\to L_{i+1}$. The lower bound for $\rk L$ in
 Lemma~\ref{lem:L}(d) acquires an error $\Derr$ proportional to $\tau$
 (Proposition~\ref{prop:chain}).
\item The order $Q$ grows with $N$, hence with $m$, and must not
 depend on $b$. So we cannot take $m>C_wb$, and there need not be a
 transition with $\varepsilon_i=0$. Lemma~\ref{lem:neariso} replaces the
 last step: the lower bound of Lemma~\ref{lem:surface} survives for
 $g_i$ up to an error linear in $\varepsilon_i$.
\item Finally $\tau$ is converted into a length: it is at most
 $v_{\rm err}$ times the length of the kernel $K_Q$ of the reduced cover
 $(A/\nn^Q)^b\to M/\nn^QM$ (Section~\ref{sec:final}).
\end{enumerate}
\end{remark}

\section{Approximate actions at finite order}\label{sec:windows}

We now drop the assumption $k=0$. Let $M$ be an arbitrary finite
$B$-module, with minimal cover $A^b\to M$ and lifted matrices $X_p$ as
in Section~\ref{subsec:presentation}. The relations of $R$ hold for the
$X_p$ only modulo the kernel of the cover. We work modulo $\nn^Q$, with
$Q$ fixed in advance, and on subspaces of constant vectors on which the
errors vanish to that order. The construction of
Section~\ref{sec:exact} then goes through on a chain of such subspaces,
with errors controlled by their codimension. Throughout, $s=2D$.

\subsection{Errors at finite order}
\begin{definition}\label{def:errors}
Fix integers $m,N\ge1$ and put
\[
 P=N+5D+5,\qquad Q=P+C_{\rm rel}+1,\qquad A_Q=A/\nn^Q .
\]
For $b\times b$ matrices $X_0=I_b,X_1,\dots,X_{g-1}$ over $A_Q$ let
$\Err_1,\dots,\Err_{v_{\rm err}}$ be the error matrices of
Section~\ref{subsec:presentation}, and put
\[
 Z_{m+1}=\bigl\{v\in\CC^b:\Err_\ell v=0\text{ in }A_Q^b
 \text{ for all }\ell\bigr\},\qquad \tau=b-\dim Z_{m+1}.
\]
\end{definition}

Thus $\tau$ is the rank of a linear map over $\CC$. Since
$Q=P+C_{\rm rel}+1$, a vector lies in $Z_{m+1}$ precisely when the
coefficient matrices of every error through degree $P+C_{\rm rel}$
kill it.

The construction of Section~\ref{sec:exact} multiplies vectors by
coefficient matrices of the $X_p$ and then applies the relations
again. The coefficient matrices need not preserve $Z_{m+1}$, so we pass
to smaller subspaces one step at a time. Use the unique representatives
of degree less than $Q$ to write
$X_p=\sum_\alpha X_{p,\alpha}\mathbf x^\alpha$ with
$X_{p,\alpha}\in\operatorname{Mat}_b(\CC)$.

\begin{lemma}[Nested subspaces]\label{lem:nested}
For $i=m,\dots,0$ put
$Z_i=Z_{i+1}\cap\bigcap_{p,\,|\alpha|\le P+D}X_{p,\alpha}^{-1}(Z_{i+1})$.
Then $Z_0\subset\dots\subset Z_{m+1}$, the matrices $X_{p,\alpha}$ with
$|\alpha|\le P+D$ map $Z_i$ into $Z_{i+1}$, and
\[
 b-\dim Z_i\le C_{\rm pre}\,\tau,\qquad
 C_{\rm pre}=\Bigl(1+g\binom{P+D+3}{3}\Bigr)^{m+1}.
\]
\end{lemma}
\begin{proof}
The first two assertions hold by construction. Taking an inverse image
under a linear map cannot increase codimension, and there are
$g\binom{P+D+3}{3}$ pairs $(p,\alpha)$ with $|\alpha|\le P+D$. Hence
the codimension of $Z_i$ is at most $1+g\binom{P+D+3}{3}$ times that
of $Z_{i+1}$, and induction from $Z_{m+1}$ gives the bound.
\end{proof}

\begin{remark}\label{rem:bbg}
Lemma~\ref{lem:nested} is a finite-order analogue of the inverse-image
construction of \cite[Lemmas~5.4--5.5]{BBG}, which is stated over a
field. Over $A$ the same idea applies to the full matrices of every
finite $B$-module $M$, torsion included. Let $\pi\colon A^b\to M$ be a
minimal cover with kernel $K$ of rank $k$, lift the $\beta_p$ to $X_p$
with $X_0=I_b$, and let $\Err_1,\dots,\Err_{v_{\rm err}}$ be the error
matrices over $A$. Put
\[
 \mathsf U_0=\bigcap_\ell\ker\Err_\ell,\qquad
 \mathsf U_1=\mathsf U_0\cap\bigcap_{p=0}^{g-1}X_p^{-1}\mathsf U_0,\qquad
 \gamma_0=(g+1)v_{\rm err}.
\]
Then $\mathsf U_1$ is $A$-reflexive and stable under every $X_p$, the
restrictions define an exact unital $B$-action, $\pi|_{\mathsf U_1}$ is
$B$-linear, and
\[
 \rk_A\mathsf U_1\ge b-\gamma_0k,\qquad \rk_A\ker\pi|_{\mathsf U_1}\le k,\qquad
 \rk_A\coker\pi|_{\mathsf U_1}\le\gamma_0k.
\]
Indeed, $\mathsf U_1$ is the kernel of the map between finite free modules
obtained by stacking all $\Err_\ell$ and $\Err_\ell X_p$. Each component
has image in $K$, which gives the rank bound, and a kernel of a map
between free modules over the regular ring $A$ is reflexive. For
$u\in \mathsf U_1$ one has $X_pu\in \mathsf U_0$ and
$X_{p'}X_pu=\sum_lc^l_{p'p}X_lu\in \mathsf U_0$, so $X_p\mathsf U_1\subset \mathsf U_1$, and
all relations hold on $\mathsf U_1$. The remaining bounds follow from
$\pi X_p=\beta_p\pi$, $\ker\pi|_{\mathsf U_1}\subset K$ and the fact that
$\coker\pi|_{\mathsf U_1}$ is a quotient of $A^b/\mathsf U_1$. For torsion-free $M$,
the same kernel construction appears in \cite[Proposition~3.1]{Sone},
over more general local domains. The rank estimate alone does not
control $\nu_A(\mathsf U_1)$, which is why we apply the construction to Taylor
coefficients instead.
\end{remark}

\subsection{Taylor components}
Write $X_p^{[l]}$ for the part of degree $l<Q$ of $X_p$, zero for
$l<0$, and give it the shift $q=l-d_p$ as in Section~\ref{sec:exact}.

\begin{lemma}\label{lem:prod}
For $-D\le q\le P$, the rule $\phi_q(\beta_p,v)=X_p^{[q+d_p]}v$ defines
a morphism $\sA\otimes Z_{m+1}\to\OO(q)^b$, with $\phi_0(1,v)=v$ and
$\phi_q(1,v)=0$ for $q\ne0$. Let $\phi=\sum_{q=-D}^Pz^q\phi_q$. For
$v\in Z_i$ with $i\le m$, the coefficients of $\phi(a,v)$ are sections
of twists of $Z_{i+1}$, and
\[
 \phi\bigl(a,\phi(a',v)\bigr)=\phi(aa',v)\quad
 \text{in indices }q\le N+2D .
\]
For $q<-2D$ both sides vanish, since every term on either side has
index at least $-2D$.
\end{lemma}
\begin{proof}
Let $v\in Z_{m+1}$. For a chosen generator of the relation module of
total degree $e$, the morphisms $\phi_q(\beta_p,v)$ satisfy that
relation if and only if the component of degree $q+e$ of the
corresponding error vanishes on $v$. It does, since
$q+e\le P+C_{\rm rel}<Q$; components of negative degree are zero
anyway. As in Section~\ref{sec:exact}, the morphisms therefore factor
through the presentation of $\sA$, and $X_0=I_b$ gives the values at
$1$.

For $v\in Z_i$ with $i\le m$, the form
$X_p^{[q+d_p]}v=\sum_{|\alpha|=q+d_p}\mathbf x^\alpha X_{p,\alpha}v$
involves only $|\alpha|\le P+D$, so it is a section of
$\OO(q+d_p)\otimes Z_{i+1}$ by Lemma~\ref{lem:nested}. On a local
section $h$ of $\OO(-d_p)$ the value $\phi_q(\beta_p(h),v)=hX_p^{[q+d_p]}v$
is therefore a section of $\OO(q)\otimes Z_{i+1}$. In particular the
left side of the identity is defined.

For the identity we may take $a=\beta_p(h)$ and $a'=\beta_{p'}(h')$,
as in the proof of Lemma~\ref{lem:prod-exact}. Up to the factor $hh'$,
the coefficients of index $q$ are
$\sum_{\ell+\ell'=q+d_p+d_{p'}}X_p^{[\ell]}X_{p'}^{[\ell']}v$ on the
left, with $\ell,\ell'\ge0$, and $\sum_lc^l_{pp'}X_l^{[q+d_l]}v$ on the
right. Their difference is the component of degree
$q+d_p+d_{p'}\le N+4D$ of the product error applied to $v$, which
vanishes since $v\in Z_{m+1}$ and $N+4D<Q$. The cutoff $q\le P$ in the
definition of $\phi$ loses no terms: the shifts $\ell-d_p$ and
$\ell'-d_{p'}$ are at least $-D$ and add up to $q\le N+2D$, so neither
exceeds $N+3D\le P$. For $q<-D$ the right side vanishes; as in
Section~\ref{sec:exact}, only the sum on the left does.
\end{proof}

\subsection{The chain of sheaves}
For $0\le i\le m$ define
\[
 \col_i\colon\sA\otimes_\OO\Bigl(\bigoplus_{e=0}^{N+D}\OO(e)\otimes Z_i\Bigr)
 \longrightarrow\HHom_\OO(\sA,\sG)
\]
by formula \eqref{eq:col}, with $\phi$ as in Lemma~\ref{lem:prod}, and
let $L_i$ be the sheaf on $Y$ with $f_*L_i=\im(\col_i)$. By definition
$\phi(aa',v)$ has no terms below index $-D$. Put
\[
 b_*=b/d,\qquad \Derr=\frac{N+1}{d}\,C_{\rm pre}\,\tau .
\]

\begin{proposition}\label{prop:chain}
\begin{enumerate}[label=(\alph*)]
\item $L_0\subset\dots\subset L_m$ are torsion-free with
 Harder--Narasimhan slopes in $[0,N+3+\lambda]$, and the shift induces
 maps $z\colon L_i(1)\to L_i$ compatible with the inclusions.
\item For $i<m$ the map $z^s\colon L_i(s)\to L_{i+1}$ induces zero on
 $H^1$ in every twist.
\item $\rk L_i\ge(N+1)b_*-\Derr$.
\item $\rk\ker\bigl(z^e\colon L_i(e)\to L_i\bigr)\le eb_*$ for $e\ge1$.
\end{enumerate}
If $Z_i=\CC^b$ for all $i$, the sheaves $L_i$ coincide. When the
matrices are the reductions of an exact action over $A$, this common
sheaf is the sheaf $L$ of Section~\ref{sec:exact}.
\end{proposition}
\begin{proof}
(a) The inclusions $Z_i\subset Z_{i+1}$ give $L_i\subset L_{i+1}$. The
proofs of Lemma~\ref{lem:L}(a) and~(b) apply verbatim.

(b) We adapt the proof of Lemma~\ref{lem:L}(c). By
Lemma~\ref{lem:prod}, the value $\psi(1)$ of a local section $\psi$ of
$f_*L_i$ lies in $\bigoplus_{n=-D}^N\OO(n)\otimes Z_{i+1}$. So
evaluation at $1$ is a map
$\ev\colon(f_*L_i)(s)\to\bigoplus_{n=-D}^N\OO(n+s)\otimes Z_{i+1}$,
and we let $\ins$ send a local section $\xi$ of the summand of index
$n$ to $\col_{i+1}(1\otimes z^{n+s}\xi)$ if $n+s\le N+D$, and to zero
otherwise. For $\psi=\col_i(a'\otimes z^ev)$, the coefficient of index
$n$ of $(\ins\circ\ev)(\psi)(a)$ is again the full convolution
$\sum_{u+u'=q}\phi_u(a,\phi_{u'}(a',v))$ at $q=n-s-e$, with
$\phi_u=0$ outside $[-D,P]$. If $q<-2D$ this sum is empty and
$\phi_q(aa',v)=0$. Otherwise $-2D\le q\le N-s$, and
Lemma~\ref{lem:prod} identifies the sum with $\phi_q(aa',v)$. Hence
$\ins\circ\ev=z^s$, and the conclusion follows as before.

(c) The columns with $a'=1$ and $0\le e\le N$ evaluate at $1$ to
$z^ev$, $v\in Z_i$. Hence $\rk(f_*L_i)\ge(N+1)\dim Z_i\ge
(N+1)(b-C_{\rm pre}\tau)$ by Lemma~\ref{lem:nested}, and dividing by
$d$ gives (c).

(d) We work at the generic point, as in the proof of
Lemma~\ref{lem:L}(d). Let $\Pi_i$ be the $F[[z]]$-span of the series
$\phi(a',v)$, $a'\in\sA\otimes F$, $v\in Z_i\otimes F$, inside
$z^{-D}(Z_{i+1}\otimes F)[[z]]$; it is free of rank at most $b$.
Extend $\phi(a,\cdot\,)$ to such series $\xi=\sum_\ell z^\ell\xi_\ell$
by $[z^u]\phi(a,\xi)=\sum_{q=-D}^P\phi_q(a,\xi_{u-q})$. By
Lemma~\ref{lem:prod}, the coefficients of $\phi(a,\phi(a',v))$ of index
below $-D$ vanish, and those of index in $[-D,N]$ agree with those of
$\phi(aa',v)$. The argument of Lemma~\ref{lem:L}(d) then shows that
$\xi\mapsto\bigl(a\mapsto[\phi(a,\xi)]_{[-D,N]}\bigr)$ is an
$F[[z]]$-linear surjection from $\Pi_i$ onto $(f_*L_i)\otimes F$ that
kills $z^{N+D+1}\Pi_i$. The bound follows as before.
\end{proof}

\subsection{Slope intervals and windows}
Let $r_{i,j}=\rk L_{i,\ge j}$ and $\delta(i,j)=(N+1-j)b_*-r_{i,j}$.

\begin{lemma}\label{lem:slopes}
\begin{enumerate}[label=(\alph*)]
\item $0\le r_{i,j}-r_{i,j+1}\le b_*$. The function $\delta$ is
 nonincreasing in each index, and
 $-s_\lambda b_*\le\delta(i,j)\le\Derr$ for $0\le j\le N+1$.
\item For $i'\in\{i,i+1\}$ with $i'\le m$ and integers $j,e\ge0$,
 $w\ge1$, the map
 $(L_{i,\ge j}/L_{i,\ge j+w})(e)\to L_{i',\ge j+e}/L_{i',\ge j+e+w}$
 induced by $z^e$ has cokernel of rank at most
 $\delta(i,j)-\delta(i',j+e)$ and kernel of rank at most
 $\delta(i,j+w)-\delta(i',j+e+w)$.
\end{enumerate}
\end{lemma}
\begin{proof}
(a) The first assertion follows from Proposition~\ref{prop:chain}(d)
as in Lemma~\ref{lem:slopes-exact}(a), so $\delta$ is nonincreasing in
$j$. Since $L_i\subset L_{i+1}$, functoriality of Harder--Narasimhan
filtrations gives $L_{i,\ge j}\subset L_{i+1,\ge j}$, so $\delta$ is
nonincreasing in $i$. The bounds at $j=0$ and $j=N+1$ follow from
Proposition~\ref{prop:chain}(a) and~(c) as in
Lemma~\ref{lem:slopes-exact}(b).

(b) The map $L_i(e)\to L_{i'}$ is $z^e$ followed by an inclusion, so
its kernel has rank at most $eb_*$ by Proposition~\ref{prop:chain}(d).
The image of $L_{i,\ge j}(e)$ in $L_{i',\ge j+e}$ therefore has rank at
least $r_{i,j}-eb_*$, and the rest of the proof of
Lemma~\ref{lem:slopes-exact}(c) applies.
\end{proof}

Fix integers $w,m\ge1$ and take $N=ms+w+1$. For $0\le i\le m$ put
\[
 E_i=\bigl(L_{i,\ge is}/L_{i,\ge is+w}\bigr)(-is),
\]
for $0\le i<m$ let $g_i\colon E_i\to E_{i+1}$ be the map induced by
$z^s$, and define $\rho_i$ and $\varepsilon_i$ as in
Section~\ref{sec:exact}.

\begin{lemma}[Telescoping]\label{lem:tele}
\[
 \sum_{i=0}^{m-1}\bigl(wb_*-\rho_i+\varepsilon_i\bigr)
 \le w^2b_*+(3w+3)\bigl(s_\lambda b_*+\Derr\bigr).
\]
\end{lemma}
\begin{proof}
Lemma~\ref{lem:tele-exact}(a) holds verbatim for these windows. By
Lemma~\ref{lem:slopes}(b) with $e=s$ and $i'=i+1$,
\[
 \rk\coker g_i\le\delta(i,is)-\delta\bigl(i+1,(i+1)s\bigr),\qquad
 \rk\ker g_i\le\delta(i,is+w)-\delta\bigl(i+1,(i+1)s+w\bigr).
\]
These now telescope along the diagonals $(i,is+a)$. All arguments lie
in $[0,N+1]$, so each diagonal sum is at most $s_\lambda b_*+\Derr$ by
Lemma~\ref{lem:slopes}(a). Similarly, monotonicity in both indices and
$s\ge1$ give
\[
 wb_*-\rk E_i=\delta(i,is)-\delta(i,is+w)
 \le\sum_{a=0}^{w-1}\bigl(\delta(i,is+a)-\delta(i+1,(i+1)s+a)\bigr).
\]
The degree estimate in the proof of Lemma~\ref{lem:tele-exact}(b)
applies verbatim and gives
$\sum_i|\deg E_{i+1}-\deg E_i|\le w^2b_*+2w(s_\lambda b_*+\Derr)$.
Adding the bounds as there proves the lemma.
\end{proof}

\begin{lemma}[End effects]\label{lem:ends}
For $0\le i<m$,
\[
 \sum_{t\in J_w}\dim\im H^1(g_i(t))\le\Cend\,b_*,
\]
with $\Cend$ as in Lemma~\ref{lem:ends-exact}.
\end{lemma}
\begin{proof}
The proof of Lemma~\ref{lem:ends-exact} applies with $X=L_i(-is)$ and
$X'=L_{i+1}(-(i+1)s)$. The map $X\to X'$ induced by $z^s$ is zero on
$H^1$ in every twist by Proposition~\ref{prop:chain}(b), and the
subquotients $X_{\ge j}/X_{\ge j+1}$ and $X'_{\ge j}/X'_{\ge j+1}$ have
rank at most $b_*$ by Lemma~\ref{lem:slopes}(a).
\end{proof}

\section{First cohomology of near-isomorphisms}\label{sec:neariso}

Consider a map $g\colon E\to F$ of torsion-free sheaves with slopes in
$[0,w)$. If $g$ is an isomorphism, the image of $H^1(g(t))$ has
dimension $h^1(E(t))$, and Lemma~\ref{lem:surface} applies directly.
Section~\ref{sec:final} needs a version for maps that are only close to
an isomorphism, with an error \emph{linear} in the distance from an
isomorphism. The idea is to factor $g^{**}$ through a sheaf $W$ whose
rank is close to the generic rank of $g$, and to control $h^1(W(t))$
by the image of $H^1(g(t))$, using the same $W$ for all twists in
$J_w$.

\begin{lemma}[Comparison for near-isomorphisms]\label{lem:neariso}
Fix an integer $w\ge1$. Let $E,F$ be torsion-free sheaves on $Y$ with
Harder--Narasimhan slopes in $[0,w)$, and let $g\colon E\to F$ have
image of rank $\rho$. Put
\[
 \varepsilon=\varepsilon(g)=\rk E+\rk F-2\rho+|\deg F-\deg E| .
\]
There is a torsion-free sheaf $W$ with Harder--Narasimhan slopes in
$[0,w)$ and a factorization $E^{**}\to W\to F^{**}$ of $g^{**}$ such
that
\[
 \rho\le\rk W\le\rho+\Gamma_1\varepsilon,\qquad
 h^1(W(t))\le\dim\im H^1(g(t))+\Gamma_2(t)\,\varepsilon
 \quad(t\in J_w).
\]
The constants $\Gamma_1,\Gamma_2(t)$ depend only on $w$, $t$ and the
polarized surface with its projection; Appendix~\ref{app:constants}
gives explicit values.
\end{lemma}

The same proof works for any nonempty finite set $J\subset\ZZ$ of
twists in place of $J_w$, with $u=\max_{t\in J}|t|$ in
Appendix~\ref{app:constants} and constants depending on $J$. We only
need $J=J_w$, the set of twists in Lemma~\ref{lem:surface}.

\begin{corollary}\label{cor:neariso}
If $\sigma>d$, then in the situation of Lemma~\ref{lem:neariso}
\[
 \sum_{t\in J_w}\dim\im H^1(g(t))\ge \cs\,\rho-C'_w\,\varepsilon(g),
 \qquad C'_w=\sum_{t\in J_w}\Gamma_2(t).
\]
\end{corollary}
\begin{proof}
Apply Lemma~\ref{lem:surface} to $W$.
\end{proof}

Why not simply take $W=\im g$? The two exact sequences associated with
$g$ give
\[
 h^1((\im g)(t))\le\dim\im H^1(g(t))+h^2((\ker g)(t))+h^0((\coker g)(t)),
\]
but both error terms can grow quadratically in $\varepsilon$. For
example, on $\PP^2$ consider the map $\OO^{j+1}\to\OO(1)^j$ given by
$(v_i)\mapsto(xv_i+yv_{i+1})_{0\le i<j}$ for independent linear forms
$x,y$. Its kernel is $\OO(-j)$, generated by the relation
$((-x)^iy^{j-i})_{0\le i\le j}$, and its cokernel is supported at
$x=y=0$ with length $j(j+1)/2$, by additivity of Euler
characteristics. Here $w=2$ suffices and $\varepsilon=j+1$. We will
bound first differences in the twist instead.

The proof has four main steps. First, the kernel and
cokernel of $g$ have small rank and degree, so their sections and top
cohomology change by $O(\varepsilon)$ from one twist to the next
(Lemma~\ref{lem:firstdiff}). Second, we push $g$ to the plane and use
Horrocks' criterion to present the classes killed by $H^1(g)$ as
boundaries of sections of a sum of line bundles
(Lemma~\ref{lem:split}); first differences show that only summands of
large twist matter (Lemma~\ref{lem:boundary}). Third, we glue these
summands to $E$ to kill those classes, which replaces the cokernel of
$g$ (Lemma~\ref{lem:replace-coker}). Fourth, we replace the remaining
kernel by a sum of line bundles without first cohomology in the
relevant twists (Lemma~\ref{lem:replace-ker}). A last step restores the
lower slope bound.

For a sheaf with torsion, the lower slope bound refers to its
torsion-free quotient, and degrees always include the divisorial part
of the torsion. We use the conventions $\mu_{\min}(0)=+\infty$ and
$\mu_{\max}(0)=-\infty$. Throughout this section, $O(\varepsilon)$
denotes a quantity bounded in absolute value by a constant times
$\varepsilon$, where the constant depends only on $w$, $J_w$ and the
polarized surface with its projection, and, for an estimate at a fixed
twist $n$, also on $n$ and on the fixed thresholds $T$ and $a_0$
chosen below. We use only finitely many such estimates; their
constants are made explicit in Appendix~\ref{app:constants}.

\subsection{Two tools}
The first tool produces sections in large positive degrees. Recall the
general sections of Section~\ref{sec:estimates}.

\begin{lemma}[Sections in positive degrees]\label{lem:generators}
Let $G$ be a torsion-free sheaf on $Y$ with $\rk G=O(\varepsilon)$, and
suppose that the image $G_0$ of $H^0(G)\otimes\OO_Y\to G$ has
$\deg G_0=O(\varepsilon)$. For any fixed positive integer $a_0$ there is
a map
\[
 \bigoplus_{i=1}^{n_G}\OO_Y(a_i)\longrightarrow G,
 \qquad a_i\ge a_0,\qquad n_G=O(\varepsilon),
\]
whose map on global sections has cokernel of dimension
$O(\varepsilon)$.
\end{lemma}
\begin{proof}
Let $x$ and $y$ be two general sections, with $Y_x$ avoiding the
non-locally-free locus of $G_0$. Put $\mathsf S_n=H^0(G_0(-n))$ and
$\mathsf Q_n=\mathsf S_n/x\mathsf S_{n+1}$ for $n\ge0$. These spaces
vanish for $n\gg0$ since $G_0$ is torsion-free. The spaces
$\mathsf Q_n$ inject into $H^0(Y_x,G_0|_{Y_x}(-n))$, and
$\dim\mathsf Q_0=O(\varepsilon)$ by the curve estimate in the proof of
Lemma~\ref{lem:sections}. Multiplication by $y$ injects
$\mathsf Q_{n+1}$ into $\mathsf Q_n$, since $y|_{Y_x}\ne0$ and
$G_0|_{Y_x}$ is locally free.

To generate the $\mathsf S_n$ for $n\ge a_0$ by multiplication by
$x,y$ towards smaller indices, choose lifts of bases modulo
$x\mathsf S_{n+1}+y\mathsf S_{n+1}$. Their total number is
\[
 \sum_{n\ge a_0}\dim\bigl(\mathsf S_n/(x\mathsf S_{n+1}+y\mathsf S_{n+1})\bigr)
 =\sum_{n\ge a_0}(\dim\mathsf Q_n-\dim\mathsf Q_{n+1})
 =\dim\mathsf Q_{a_0}\le\dim\mathsf Q_0=O(\varepsilon).
\]
Each chosen vector in $\mathsf S_n$ gives a map
$\OO_Y(n)\to G_0\to G$. Descending induction expresses $\mathsf
S_{a_0}$ in terms of these vectors, with coefficients of degree
$n-a_0$ in $x,y$. Multiplying by $x^{a_0}$ gives coefficients of degree
$n$, so the image on global sections contains $x^{a_0}\mathsf S_{a_0}$.
Its codimension in $\mathsf S_0=H^0(G)$ is
$\sum_{n=0}^{a_0-1}\dim\mathsf Q_n\le a_0\dim\mathsf Q_0$.
\end{proof}

The second tool describes the classes in $H^1(\bar E(n))$ that vanish
under $H^1(\bar g(n))$ for a map $\bar g$ of vector bundles on the
plane. Each such class gives an extension
$0\to\bar E\to\bar{\mathcal Z}\to\OO(-n)\to0$ in which it is the
boundary of $1$ after twisting by $n$. We combine these extensions for
a basis of each kernel, and use Horrocks' criterion to obtain two sums
of line bundles. For related evaluation kernels see
\cite[Proposition~2.10, Lemma~2.11 and Proposition~2.12]{Sone}.

\begin{lemma}[A split presentation]\label{lem:split}
Let $\bar g\colon\bar E\to\bar F$ be a map of vector bundles on $\PP^2$.
There is a commutative diagram with exact top row
\[
 \begin{array}{ccccccccc}
 0&\to&\bar E&\to&\bar{\mathcal Z}&\xrightarrow{q}&\sV&\to&0\\
 &&\downarrow\bar g&&\downarrow h\\
 &&\bar F&=&\bar F .
 \end{array}
\]
Here $h$ is surjective, and both $\sV$ and $\sU=\ker h$ are sums of
line bundles. For every $n$ the boundary map from $H^0(\sV(n))$ has
image $\ker H^1(\bar g(n))$.
\end{lemma}
\begin{proof}
For each $n$ choose a basis of $\ker H^1(\bar g(n))$, and take one
summand $\OO(-n)$ of $\sV_1$ for each vector. There are finitely many
summands by Serre vanishing and duality. The vectors specify an
extension of $\sV_1$ by $\bar E$ via
$\operatorname{Ext}^1(\OO(-n),\bar E)=H^1(\bar E(n))$. Each class maps
to zero under $H^1(\bar g(n))$, so the pushout along $\bar g$ splits
and $\bar g$ extends over the middle term. Add a split summand $\sV_2$
with one $\OO(-n)$ for each member of degree $n$ of a finite
homogeneous generating set of $\Gamma_*\bar F=\bigoplus_n
H^0(\bar F(n))$. To see finite generation, note that
$H^0(\bar F(n))=0$ for $n\ll0$ by duality and Serre vanishing, and a
surjection $\OO(-n_0)^a\twoheadrightarrow\bar F$ induces a surjection on
sections in all sufficiently large twists by Serre vanishing for its
kernel; only finitely many intermediate degrees remain. Use the chosen
generators to map $\sV_2$ to $\bar F$. This gives the diagram with
$\sV=\sV_1\oplus\sV_2$. The map $\Gamma_*h$ is onto, and so is $h$, by
sheafification. The chosen vectors occur as boundaries of the constant
sections of the corresponding summands after twisting. All boundaries
are killed by $H^1(\bar g(n))$ because $h$ exists. This proves the
boundary assertion.

Since $H^1(\sV(n))=0$, the boundary calculation gives
\[
 H^1(\bar{\mathcal Z}(n))\simeq H^1(\bar E(n))/\ker H^1(\bar g(n)).
\]
Under this identification $H^1(h(n))$ is injective. Since $h$ is a
surjection of vector bundles, its kernel $\sU$ is locally free.
Surjectivity on sections and injectivity on first cohomology give
$H^1(\sU(n))=0$ for every $n$, and Horrocks' criterion \cite{Hor} gives
the splitting of $\sU$.
\end{proof}

In \cite[Appendix~C]{Sone} we give a second proof of
Lemma~\ref{lem:split} using derived graded sections. The two graded
complexes become isomorphic after cancelling contractible summands.

\subsection{The steps of the proof}
Fix $E$, $F$ and $g$ as in Lemma~\ref{lem:neariso}. If $\rho=0$, then
$g=0$ since $F$ is torsion-free, and $W=0$ works. We assume $\rho>0$.
The quotients $E^{**}/E$ and $F^{**}/F$ have finite support, and
passing to double duals preserves degrees and slopes, as one sees by
intersecting subsheaves of the hulls with the original sheaves. In
each twist $H^1(E(t))\to H^1(E^{**}(t))$ is onto, so the commutative
square for $g$ and $g^{**}$ shows that the image on $H^1$ can only
decrease. We may therefore replace $E,F,g$ by their double duals and
assume that $E$ and $F$ are locally free. Put
\[
 K_g=\ker g,\qquad C_g=\coker g .
\]
The image of $g$ is torsion-free, so $K_g$ is locally free by the depth
lemma on a smooth surface. We have $\mu_{\max}(K_g)<w$,
$\mu_{\min}(C_g)\ge0$ and $\deg C_g-\deg K_g=\deg F-\deg E$. Write
$\Delta u(n)=u(n)-u(n-1)$.

\begin{lemma}[First differences]\label{lem:firstdiff}
\begin{enumerate}[label=(\alph*)]
\item $\rk K_g+\rk C_g+|\deg K_g|+|\deg C_g|=O(\varepsilon)$. Every
 quotient of $K_g$ has degree at least $-O(\varepsilon)$, and every
 subsheaf of $C_g$ has degree at most $O(\varepsilon)$. These estimates
 persist under fixed twists.
\item For each fixed $n$,
 \[
  \Delta h^0(C_g(n))=O(\varepsilon),\qquad
  \Delta h^i(K_g(n))=O(\varepsilon)\quad(0\le i\le2).
 \]
\end{enumerate}
\end{lemma}
\begin{proof}
(a) The ranks are $\rk K_g=\rk E-\rho$ and $\rk C_g=\rk F-\rho$, both
at most $\varepsilon$. Moreover $\deg K_g\le w\rk K_g$ and
$\deg C_g\ge0$, so the relation between the degrees bounds both. Here
we use degrees of all quotients, including torsion quotients. The
lower bound for quotients of $K_g$ follows by bounding the degree of
the kernel from above, and the upper bound for subsheaves of $C_g$
follows by bounding the degree of the quotient from below.

(b) Let $\Sigma_n\subset C_g(n)$ be the subsheaf generated by global
sections; it has degree $O(\varepsilon)$ by (a). Choose a general
section $x$ that acts injectively on $C_g$ and such that $Y_x$ misses
the finitely many points where $\Sigma_n$ modulo its torsion is not
locally free. Then $x$ is a nonzerodivisor on $\Sigma_n$ and on its
torsion-free quotient, so the torsion of $\Sigma_n|_{Y_x}$ is the
restriction of the torsion subsheaf of $\Sigma_n$, and the quotient by
it is a vector bundle on $Y_x$. The sequence
$0\to\Sigma_n(-1)\to\Sigma_n\to\Sigma_n|_{Y_x}\to0$ gives
$0\le\Delta h^0(C_g(n))\le h^0(\Sigma_n|_{Y_x})$; the lower bound holds
because $x$ acts injectively on $C_g$. Riemann--Roch gives
$\deg(\Sigma_n|_{Y_x})=d\deg\Sigma_n$, including the length of its
torsion. Applying the curve estimate of Lemma~\ref{lem:sections} to the
globally generated vector bundle quotient and adding this length gives
the first bound.

For $K_g(n)$, the upper slope bound and Lemma~\ref{lem:sections}
control $h^0$ at any fixed twist. Put $G=K_g^\vee\otimes\omega_Y$. By
duality, $|\Delta h^2(K_g(n))|=h^0(G(1-n))-h^0(G(-n))$. We apply the
first estimate of Lemma~\ref{lem:sections} to $G(1-n)$. A subsheaf $U$
of $G(1-n)$ induces a generically surjective map
$K_g\to U^\vee\otimes\omega_Y(1-n)$, so
$\deg U\le(\lambda+1-n)\rk U+O(\varepsilon)$ by the quotient bound for
$K_g$. Finally
\[
 \Delta\chi(K_g(n))=d\deg K_g+d\rk K_g\bigl(n-(1+\lambda)/2\bigr)
\]
by Riemann--Roch, which gives the bound for $h^1$ as well.
\end{proof}

For the second step, write $\bar E=f_*E$, $\bar F=f_*F$, $\bar g=f_*g$,
and similarly $\bar K_g$, $\bar C_g$. Since $f$ is finite and flat,
$\bar E$ and $\bar F$ are vector bundles. Apply Lemma~\ref{lem:split}
to $\bar g$, and write $\sU=\bigoplus_i\OO(u_i)$ and
$\sV=\bigoplus_j\OO(v_j)$. Restricting $q$ to $\sU$ gives
$\varphi=q|_{\sU}$ and an exact sequence
\[
 0\longrightarrow\bar K_g\longrightarrow\sU
 \xrightarrow{\varphi}\sV\longrightarrow\bar C_g\longrightarrow0 .
\]
Indeed $\ker\varphi=\sU\cap\bar E=\ker\bar g$. Since $q$ and $h$ are
surjective with kernels $\bar E$ and $\sU$, they identify
$\sV/\varphi(\sU)\simeq\bar{\mathcal Z}/(\bar E+\sU)\simeq\bar F/\im\bar
g=\bar C_g$. Thus the map to $\bar C_g$ sends a local section of $\sV$
to the class of the image under $h$ of any local lift to
$\bar{\mathcal Z}$. Put $I=\im\varphi$ and
\[
 \mathsf N_n=\coker\bigl(H^0(\sU(n))\to H^0(\sV(n))\bigr),\qquad
 \mathsf L_n=\im\bigl(H^0(\sV(n))\to H^0(\bar C_g(n))\bigr).
\]
A class in $\mathsf N_n$ is a section of $\sV(n)$ modulo sections
coming from $\sU(n)$, and $\mathsf L_n$ records which of these classes
survive in $\bar C_g$. We identify cohomology on the plane with that on
$Y$ whenever the sheaf is a finite pushforward.

\begin{lemma}[Boundary maps and positive summands]\label{lem:boundary}
\begin{enumerate}[label=(\alph*)]
\item There is an exact sequence
 $0\to H^1(K_g(n))\to\mathsf N_n\to\mathsf L_n\to0$, and
 $\mathsf L_n=\ker\bigl(\partial_n\colon H^0(C_g(n))\to H^2(K_g(n))\bigr)$
 for the composite $\partial_n$ of the two boundary maps obtained by
 splitting the four-term sequence above at $I$. For each fixed
 $n$, $0\le\Delta\dim\mathsf L_n=O(\varepsilon)$ and
 $\Delta\dim\mathsf N_n=O(\varepsilon)$.
\item Fix an integer $T>\max_{t\in J_w}|t|$ such that
 $H^i(Y,\OO_Y(a+t))=0$ for $i>0$, $a\ge T$ and $t\in J_w$. The sums
 $\sU_+$, $\sV_+$ of the summands of twist at least $T$ form a
 subcomplex, whose kernel $K_+$ and cokernel $C_+$ on the plane satisfy
 \[
  \rk K_++\rk C_++|\deg K_+|+|\deg C_+|=O(\varepsilon).
 \]
\item For $t\in J_w$, the image of $H^0(\sV_+(t))$ has codimension
 $O(\varepsilon)$ in $\mathsf L_t$.
\end{enumerate}
\end{lemma}
\begin{proof}
(a) Split the sequence at $I$. Since $H^1(\sU(n))=0$, the space
$H^0(I(n))/\im H^0(\sU(n))$ is identified with $H^1(\bar K_g(n))$, and
the second boundary $H^1(I(n))\to H^2(\bar K_g(n))$ is injective. This
gives the exact sequence and the description of $\mathsf L_n$. For a
general section $x$, multiplication by $x$ maps $H^0(C_g(n-1))$
injectively to $H^0(C_g(n))$ and maps $H^2(K_g(n-1))$ onto
$H^2(K_g(n))$, since $K_g|_{Y_x}$ has no second cohomology. Both boundary maps commute with $x$, so
$x\mathsf L_{n-1}\subset\mathsf L_n$ and $\Delta\dim\mathsf L_n\ge0$.
Modulo $x\mathsf L_{n-1}$, the elements of $\mathsf L_n$ coming from
$xH^0(C_g(n-1))$ inject into the kernel of $x$ on $H^2(K_g(n-1))$, via
$\partial_{n-1}$ on their unique preimages. The remaining dimension is
at most $\Delta h^0(C_g(n))$. Hence
\[
 \Delta\dim\mathsf L_n\le\Delta h^0(C_g(n))-\Delta h^2(K_g(n))
 =O(\varepsilon)
\]
by Lemma~\ref{lem:firstdiff}, and the exact sequence gives the bound
for $\mathsf N_n$.

(b) There are no maps from a summand of twist at least $T$ to a summand
of smaller twist, so $\sU_+\to\sV_+$ is a subcomplex. Since $\dim\mathsf
N_n-h^0(K_g(n))=h^0(\sV(n))-h^0(\sU(n))$ and $\Delta h^0(\OO(a)(n))=
\max(a+n+1,0)$ on the plane, we get
\begin{align*}
 \left.\Delta\bigl(\dim\mathsf N_n-h^0(K_g(n))\bigr)\right|_{n=-T}
 &=\sum_j\max(v_j-T+1,0)-\sum_i\max(u_i-T+1,0)\\
 &=\deg C_+-(T-1)\rk C_+-\deg K_++(T-1)\rk K_+ .
\end{align*}
The left side is $O(\varepsilon)$ by (a) and
Lemma~\ref{lem:firstdiff}. The inclusion $K_+\subset\bar K_g$ gives
$\rk K_+\le d\rk K_g$ and $\mu_{\max}(K_+)\le\mu_{\max}(K_g)<w$, by the
pushforward estimate in the proof of Lemma~\ref{lem:surface}. Set
\[
 \gamma_+=\deg C_+-(T-1)\rk C_+,\qquad
 \gamma'_+=\deg K_+-(T-1)\rk K_+ ,
\]
so that $\gamma_+-\gamma'_+=O(\varepsilon)$. Since $C_+(-T)$ is a
quotient of the globally generated sheaf $\sV_+(-T)$, it has
nonnegative degree, and since $T\ge1$,
\[
 0\le\rk C_+\le\gamma_+,\qquad
 \gamma'_+\le\deg K_+\le dw\rk K_g=O(\varepsilon).
\]
Thus $\gamma_+$ and $\gamma'_+$ are both $O(\varepsilon)$. The bound on
$\rk K_+$ and the fact that $T$ is fixed now give (b).

(c) At $-T$, all sections of $\sV(-T)$ come from $\sV_+(-T)$. So the
image of $H^0(\sV_+(t))$ in $\mathsf L_t$ contains
$x^{T+t}\mathsf L_{-T}$ for one general $x$ regular on $C_g$, and (a)
applies to the finitely many intervening indices.
\end{proof}

By Lemma~\ref{lem:boundary}(c), the image of $H^0(\sV_+(t))$ has
codimension $O(\varepsilon)$ in $\mathsf L_t$ for each $t\in J_w$.
We enlarge the source to kill the boundary classes in $H^1(E(t))$
coming from $H^0(\sV_+(t))$. We then replace the remaining kernel,
treating all twists in $J_w$ at once.

For the third step, put $\bar{\mathcal Z}_+=q^{-1}(\sV_+)$. Pull its
extension back to $Y$ and push it out along the evaluation map
$f^*\bar E\to E$, to obtain
\[
 0\longrightarrow E\longrightarrow\mathcal Z\longrightarrow f^*\sV_+
 \longrightarrow0 .
\]
The maps $g$ and $f^*\bar{\mathcal Z}_+\xrightarrow{f^*h}f^*\bar F\to
F$ agree on $f^*\bar E$ after evaluation, so they define a map
$\mathcal Z\to F$. The inclusion $\sU_+\subset\bar{\mathcal Z}_+$
induces a lift $f^*\sU_+\to\mathcal Z$ of $f^*\varphi|_{f^*\sU_+}$,
which is killed by $\mathcal Z\to F$. Set
\[
 \mathcal Z'=\coker(f^*\sU_+\to\mathcal Z),\qquad
 \mathcal P'=\im(\mathcal Z'\to F),\qquad
 \mathcal K'=\ker(\mathcal Z'\to F).
\]
Then $E\to\mathcal Z'\to F$ is a factorization of $g$, and
$\im g\subset\mathcal P'\subset F$, so that $\mathcal P'/\im g\subset
C_g$.

\begin{lemma}[Replacing the cokernel]\label{lem:replace-coker}
\begin{enumerate}[label=(\alph*)]
\item For $t\in J_w$,
 \[
  \dim\im\bigl(H^1(\mathcal Z'(t))\to H^1(\mathcal P'(t))\bigr)
  \le\dim\im H^1(g(t))+O(\varepsilon).
 \]
\item $\rk\mathcal K'=O(\varepsilon)$, and every quotient of
 $\mathcal K'$ has degree at least $-O(\varepsilon)$.
\end{enumerate}
\end{lemma}
\begin{proof}
(a) Fix $t\in J_w$ and suppress the twist. The maps
\[
 H^1(E)\twoheadrightarrow H^1(\mathcal Z)\twoheadrightarrow
 H^1(\mathcal Z')
\]
are onto, since $H^1(f^*\sV_+)=0$ and
$H^2(\im(f^*\sU_+\to\mathcal Z))=0$; for the latter use
$H^2(f^*\sU_+)=0$ and $\dim Y=2$. Let $\alpha\colon H^1(E)\to
H^1(\mathcal P')$ and $\beta=H^1(g)$, so that $\ker\alpha\subset
\ker\beta$. The left side of (a) is the rank of $\alpha$, and its
excess over the rank of $\beta$ is $\dim(\ker\beta/\ker\alpha)$.

The boundary from $H^0(\sV)$ factors through $\mathsf N_t$ onto
$\ker\beta$, because $\sU$ lifts to $\bar{\mathcal Z}$. On
$H^1(K_g)\subset\mathsf N_t$ it is induced by $K_g\to E$, by the map of
short exact sequences $(\bar K_g,\sU,I)\to(\bar E,\bar{\mathcal
Z},\sV)$. These classes die under $\alpha$, since $K_g\to\mathcal P'$
is zero. Classes coming from $H^0(\sV_+)$ already die in
$H^1(\mathcal Z)$, by naturality of the boundary. Here we use that the
composite $\bar E\to f_*f^*\bar E\to f_*E=\bar E$ of the unit and the
pushforward of evaluation is the identity, by adjunction, so that
pullback followed by evaluation gives the canonical identification
$H^1(\bar E(t))=H^1(E(t))$. The two vanishings give a surjection
\[
 \mathsf L_t/\im\bigl(H^0(\sV_+(t))\to\mathsf L_t\bigr)
 \twoheadrightarrow\ker\beta/\ker\alpha ,
\]
whose source has dimension $O(\varepsilon)$ by
Lemma~\ref{lem:boundary}(c).

(b) The lift $f^*\sU_+\to\mathcal Z$ lies over
$f^*\sU_+\to f^*\sV_+$. Taking cokernels and using flatness of $f$
gives an exact sequence
\[
 f^*K_+\longrightarrow E\longrightarrow\mathcal Z'
 \longrightarrow f^*C_+\longrightarrow0 .
\]
Put $\mathcal J_0=\im(f^*K_+\to E)\subset K_g$. Compare
$0\to E/\mathcal J_0\to\mathcal Z'\to f^*C_+\to0$ with
$0\to\im g\to F\to C_g\to0$. The left vertical map is onto with kernel
$K_g/\mathcal J_0$, and the snake lemma gives
\[
 0\to K_g/\mathcal J_0\to\mathcal K'\to\mathcal D'\to0,\qquad
 \mathcal D'=\ker(f^*C_+\to C_g).
\]
In particular $\rk\mathcal K'=O(\varepsilon)$ by
Lemmas~\ref{lem:firstdiff} and~\ref{lem:boundary}(b). The quotient
bound holds for quotients of $K_g$. The sheaf $f^*C_+$ is globally
generated, of rank and degree $O(\varepsilon)$ by
Lemma~\ref{lem:boundary}(b). Its image in $C_g$ has degree at most
$O(\varepsilon)$, so $\deg\mathcal D'\ge-O(\varepsilon)$. Every
subsheaf of $\mathcal D'$ is a subsheaf of $f^*C_+$ with globally
generated quotient, so it has degree at most $O(\varepsilon)$. This
proves the quotient bound for $\mathcal D'$, and hence for
$\mathcal K'$.
\end{proof}

For the fourth step, the map $\mathcal Z'\to\mathcal P'$ already has
the required image on first cohomology, up to $O(\varepsilon)$. Its
kernel $\mathcal K'$ may still contribute too much to
$H^1(\mathcal Z'(t))$. We replace $\mathcal K'$ by a sum of line
bundles whose first cohomology vanishes in every twist in $J_w$, while
keeping control of the boundary map into $H^2(\mathcal K'(t))$.

\begin{lemma}[Replacing the kernel]\label{lem:replace-ker}
There is a torsion-free sheaf $W_0$ with $\mu_{\max}(W_0)<w$ and
$\rk W_0\le\rho+O(\varepsilon)$, and a factorization $E\to W_0\to F$
of $g$, such that
\[
 h^1(W_0(t))\le\dim\im H^1(g(t))+O(\varepsilon)\qquad(t\in J_w).
\]
\end{lemma}
\begin{proof}
Choose a positive integer $a_0$ so large that $\lambda-t-a<w$ and
$H^1(\omega_Y(-a-t+t'))=0$ for all $a\ge a_0$ and $t,t'\in J_w$. For
each $t\in J_w$ apply Lemma~\ref{lem:generators}, with this $a_0$, to
$\mathcal T_t=\HHom(\mathcal K',\omega_Y)(-t)$. This sheaf is
torsion-free of rank $O(\varepsilon)$, and all its subsheaves have
degree at most $O(\varepsilon)$ by Lemma~\ref{lem:replace-coker}(b).
Indeed a subsheaf $U$ induces a generically surjective map
$\mathcal K'\to\HHom(U,\omega_Y)(-t)$, and comparison of degrees gives
the bound. Maps from $\mathcal K'$ to a line bundle factor through
$\mathcal K'/\operatorname{tors}(\mathcal K')$, and duality identifies
$H^2(\mathcal K'(t))^*$ with $\Hom(\mathcal K'(t),\omega_Y)$ for every
coherent $\mathcal K'$. The sections given by
Lemma~\ref{lem:generators} for all $\mathcal T_t$ together define a map
\[
 \mathcal K'\longrightarrow\mathcal Q=\bigoplus_{t\in J_w}
 \bigoplus_{i=1}^{n_t}\omega_Y(-a_{ti}-t),\qquad
 \sum_{t\in J_w}n_t=O(\varepsilon).
\]
For each $t\in J_w$, the kernel of
$\iota_t\colon H^2(\mathcal K'(t))\to H^2(\mathcal Q(t))$ has dimension
$O(\varepsilon)$. Indeed, by Serre duality the dual of the part of
$\iota_t$ on the summands indexed by $t$ is precisely the map
$\bigoplus_iH^0(\OO_Y(a_{ti}))\to H^0(\mathcal T_t)$ of
Lemma~\ref{lem:generators}, and the other summands can only decrease
the dimension of the kernel.

Push out $0\to\mathcal K'\to\mathcal Z'\to\mathcal P'\to0$ along
$\mathcal K'\to\mathcal Q$; this requires no injectivity and gives
$0\to\mathcal Q\to W_0\to\mathcal P'\to0$. Since $H^1(\mathcal Q(t))=0$,
naturality of the boundary shows that
\[
 h^1(W_0(t))=\dim\ker\partial'_t+\dim(\im\partial'_t\cap\ker\iota_t),
\]
where $\partial'_t\colon H^1(\mathcal P'(t))\to H^2(\mathcal K'(t))$
is the boundary for $\mathcal Z'$. Its kernel is the image of
$H^1(\mathcal Z'(t))$, so Lemma~\ref{lem:replace-coker}(a) gives the
estimate for $h^1(W_0(t))$. The sheaf $W_0$ is torsion-free with
$\mu_{\max}(W_0)<w$, since the same holds for $\mathcal Q$ and for
$\mathcal P'\subset F$. We still have the factorization
$E\to\mathcal Z'\to W_0\to F$ of $g$. Finally
$\rk W_0=\rk\mathcal P'+\rk\mathcal Q\le\rho+\rk C_g+O(\varepsilon)$.
\end{proof}

\begin{proof}[Proof of Lemma~\ref{lem:neariso}]
Let $W$ be the Harder--Narasimhan subsheaf of the sheaf $W_0$ of
Lemma~\ref{lem:replace-ker} with slopes at least zero. Its slopes lie
in $[0,w)$. The map from $E$ factors through $W$, since $E$ has slopes
at least zero, so $\rk W\ge\rho$. The quotient $W_0/W$ has rank
$O(\varepsilon)$ and maximum slope below zero. For $t\in J_w$,
Lemma~\ref{lem:sections} therefore gives
\[
 h^1(W(t))\le h^1(W_0(t))+h^0\bigl((W_0/W)(t)\bigr)
 \le\dim\im H^1(g(t))+O(\varepsilon).
\]
Appendix~\ref{app:constants} makes the constants explicit.
\end{proof}

Looking back, the error terms in this section come from sheaves of
rank $O(\varepsilon)$: the kernel and cokernel $K_g$, $C_g$ of $g$
(Lemma~\ref{lem:firstdiff}(a)), the kernel and cokernel $K_+$, $C_+$ of
$\sU_+\to\sV_+$ on the plane (Lemma~\ref{lem:boundary}(b)), the sheaf
$\mathcal K'$ (Lemma~\ref{lem:replace-coker}(b)), the sum $\mathcal Q$
in the proof of Lemma~\ref{lem:replace-ker}, and the quotient $W_0/W$
above. No bound on the ranks of the sums of line bundles $\sU$, $\sV$
of Lemma~\ref{lem:split}, or of their parts $\sU_+$, $\sV_+$, is
needed, and the constants of Appendix~\ref{app:constants} do not
involve them. The full sums enter only through the spaces $\mathsf N_n$
and $\mathsf L_n$, which describe $\ker H^1(g(n))$ by boundaries and
whose first differences are controlled by $K_g$ and $C_g$. Only the
summands of twist at least $T$ are glued to $E$; they enter the
estimates through $K_+$, $C_+$ and the image of $H^0(\sV_+(t))$ in
$\mathsf L_t$, since their pullbacks have no higher cohomology in the
twists of $J_w$.

\section{Proof of Theorems~\ref{thm:main} and~\ref{thm:finite}}\label{sec:final}

We now combine Sections~\ref{sec:windows} and~\ref{sec:neariso}. The
next proposition is the finite-order analogue of the proof of
Theorem~\ref{thm:exact}, with Lemma~\ref{lem:neariso} in place of an
exact window.

\begin{proposition}\label{prop:matrix}
Assume $\sigma>d$. There exist integers $w,m$ and a real number
$\zeta>0$ such that, with $N=ms+w+1$ and $Q=N+5D+5+C_{\rm rel}+1$,
every system of matrices over $A_Q$ as in Definition~\ref{def:errors}
satisfies $\tau\ge\zeta b$.
\end{proposition}
\begin{proof}
Apply Corollary~\ref{cor:neariso} to each $g_i$ and bound the left side
by Lemma~\ref{lem:ends}:
\[
 \cs\rho_i\le\Cend b_*+C'_w\varepsilon_i .
\]
Adding $\cs(wb_*-\rho_i)$ and using $\rho_i\le wb_*$ gives, with
$M_w=\max(\cs,C'_w)$,
\[
 (\cs w-\Cend)\,b_*\le\cs(wb_*-\rho_i)+C'_w\varepsilon_i
 \le M_w\bigl(wb_*-\rho_i+\varepsilon_i\bigr).
\]
Summing over $i$ and applying Lemma~\ref{lem:tele} gives
\[
 m(\cs w-\Cend)\,b_*\le M_w\bigl[C_wb_*+(3w+3)\Derr\bigr],
 \qquad C_w=w^2+(3w+3)s_\lambda .
\]
The constant $\Cend$ does not depend on $w$, whereas $M_w$ may grow
with $w$. We therefore first choose $w$ with $\cs w>\Cend$, and then
$m$ with $\kappa=m(\cs w-\Cend)-M_wC_w>0$. This fixes $N$, $P$, $Q$ and
$C_{\rm pre}$ before the size $b$ of the matrices is chosen; in
contrast with Section~\ref{sec:exact}, $m$ does not depend on $b$.
Substituting $\Derr=(N+1)C_{\rm pre}\tau/d$ and $b_*=b/d$ gives
$\tau\ge\zeta b$ with
$\zeta=\kappa/\bigl(M_w(3w+3)(N+1)C_{\rm pre}\bigr)$.
\end{proof}

It remains to turn the bound on $\tau$ into a bound on lengths. Write
\[
 A_t=A/\nn^t,\qquad B_t=B/\nn^tB,\qquad
 \ell_t=\ell_A(A_t)=\binom{t+2}{3}=L_3(t).
\]
We first explain how an estimate at one order persists.
The argument works for a power series ring in any number of variables
over a field, and we state it in the generality needed in
Sections~\ref{sec:algebra}--\ref{sec:power-hd}. Recall that
$L_h(t)=\binom{t+h-1}{h}$.

\begin{lemma}\label{lem:monotone}
Let $\Lambda=\Bbbk[[z_1,\dots,z_h]]$ be a power series ring over a
field $\Bbbk$, with maximal ideal $\nL$, where $h\ge1$. For any finite
$\Lambda$-module $M$, the sequence $\ell_\Lambda(M/\nL^tM)/L_h(t)$,
$t\ge1$, is nonincreasing and converges to $\rk_\Lambda M$. In
particular, for any finite $A$-module $M$, the sequence
$\ell_A(M/\nn^tM)/\ell_t$ is nonincreasing and converges to $\rk_AM$.
\end{lemma}
\begin{proof}
A minimal cover gives
$\operatorname{gr}_{\nL}M=\Bbbk[z_1,\dots,z_h]^b/\mathfrak J$ for a
graded submodule $\mathfrak J$. Fix a monomial order on this free
module and replace $\mathfrak J$ by its initial monomial submodule. The
Hilbert function is unchanged, as follows by row reduction in each
degree. Let $n_i$ be the number of degree-$i$ monomials in this
submodule. From each such monomial $\mathbf z^\gamma e_j$ count the $h$
products by the $z_l$, assigning weight $\gamma_l+1$ to the product by
$z_l$. The total outgoing weight is $(i+h)n_i$. A monomial in degree
$i+1$ receives weight at most the sum of its exponents, namely $i+1$.
Thus
\[
 (i+h)n_i\le(i+1)n_{i+1},\qquad
 \frac{n_i}{\binom{i+h-1}{h-1}}\le\frac{n_{i+1}}{\binom{i+h}{h-1}} .
\]
The normalized dimensions of the quotient in degree $i$ are therefore
nonincreasing. Their averages over $0\le i<t$, with weights
$\binom{i+h-1}{h-1}$, are the stated ratios. Additivity of multiplicity
in dimension $h$ and regularity of $\Lambda$ give
$\ell_\Lambda(M/\nL^tM)=(\rk_\Lambda M)t^h/h!+O(t^{h-1})$, which proves
the limit.
\end{proof}

\begin{proof}[Proof of Theorem~\ref{thm:finite}]
Choose $Q$ and $\zeta$ by Proposition~\ref{prop:matrix}. Let $M$ be a
finite $B$-module, put $M_Q=M/\nn^QM$ and $b=\nu_A(M)=\nu_{A_Q}(M_Q)$,
and suppose $b>0$. We relate the estimate of
Proposition~\ref{prop:matrix} to the length of the kernel of a minimal
cover
\[
 0\longrightarrow K_Q\longrightarrow A_Q^b\xrightarrow{\pi}M_Q
 \longrightarrow0 .
\]
We may take it to be the reduction of a minimal cover
$0\to K\to A^b\to M\to0$; then $K_Q=K/(K\cap\nn^QA^b)$ is the image of
$K$ in $A_Q^b$, which may be smaller than $K/\nn^QK$. Lift the actions of the $\beta_p$ on $M_Q$ to endomorphisms $X_p$ of
the free module, with $X_0=I_b$. Each error maps into $K_Q$, since
$\pi X_p=\beta_p\pi$. The joint map on constant vectors that defines
$\tau$ therefore takes values in $K_Q^{v_{\rm err}}$. Since length over
$A_Q$ equals complex dimension,
\[
 \zeta b\le\tau\le v_{\rm err}\ell_A(K_Q)
 =v_{\rm err}\bigl(b\ell_Q-\ell_A(M_Q)\bigr).
\]
This proves \eqref{eq:length} at $t=Q$ with
$\theta=\min\{1/2,\zeta/(v_{\rm err}\ell_Q)\}>0$, and
Lemma~\ref{lem:monotone} proves it for every $t\ge Q$. A nonzero finite
$B_t$-module free over $A_t$ would have length $\ell_t\nu_A(M)$, which
is impossible.
\end{proof}

\begin{proof}[Proof of Theorem~\ref{thm:main}]
Dividing \eqref{eq:length} by $\ell_t$ and letting $t\to\infty$ gives
$dr\le(1-\theta)b$ by Lemma~\ref{lem:monotone}. Consequently
\[
 \chi_1(\mathbf x;M)=b-dr\ge\theta b\ge\frac{d\theta}{1-\theta}\,r ,
\]
and we may take $\eta=d\theta/(1-\theta)$.
\end{proof}

\begin{remark}[Direct comparison with generic rank]\label{rem:direct}
One can also deduce the Euler gap directly from
Proposition~\ref{prop:matrix}. Lift the actions on $M$ to a minimal
$A$-free cover before truncation. Each error matrix has rank at most $k$
over $\operatorname{Frac}A$, since its image lies in the kernel of the
cover. For any $u\in\CC^3$, substituting $\mathbf x=uz$ gives a matrix
of rank at most $k$ over $\CC((z))$, by vanishing of minors. Over
$\CC[[z]]$ it factors through a free module of rank at most $k$, so the
coefficient of $z^j$ has rank at most $(j+1)k$. For each degree $j$,
$\binom{j+2}{2}$ suitably chosen evaluations recover every homogeneous
polynomial of that degree by interpolation. Thus the common kernel of
the evaluations of the degree-$j$ part equals the common kernel of its
coefficient matrices. Intersecting over the errors and $0\le j<Q$ gives
\[
 \zeta b\le\tau\le v_{\rm err}k\sum_{j=0}^{Q-1}(j+1)\binom{j+2}{2}.
\]
This proof uses only the rank of the kernel of the cover, also in
depth one.
\end{remark}

\section{Arithmetic transfer and examples}\label{sec:mixed}

Our examples live on the Hirzebruch--Kummer surfaces that
Anghel~\cite{An1} used for the Eisenbud--Schreyer--Weyman Ulrich
problem. We first recall the complete quadrangle surfaces for all
exponents at once (Section~\ref{subsec:arith}). We then prove
Theorem~\ref{thm:mixed} by spreading the exponent-six example over the
Witt vectors and comparing its modules with modules over the complex
cone (Section~\ref{subsec:transfer}). Section~\ref{subsec:standard}
lists the three families of \cite{An1} and the standard polarizations
covered by Theorems~\ref{thm:main}, \ref{thm:nonexist}
and~\ref{thm:finite}, and
Section~\ref{subsec:nearboundary} constructs very ample polarizations
on them whose ratio $\sigma/d$ tends to one from above while $\lambda$
tends to infinity. Products of these surfaces with projective spaces
are treated in Section~\ref{products}. In this section $m$ denotes the
exponent of the cover.

\subsection{The complete quadrangle surfaces}\label{subsec:arith}
Fix four rational points in the plane, no three collinear, and choose
linear equations over $\QQ$ for the six lines joining them. These forms
embed the plane in $\PP^5$. For $m\ge2$ let $X_m$ be its inverse image
under the coordinatewise $m$th power map, and let $Y_m\to X_m$ be the
blow-up of the reduced singular locus $\Sigma_m$. Write $P_m$ for the
pullback of a hyperplane of $X_m$ and $E_m$ for the reduced exceptional
divisor. This is Anghel's projective model with its polarization
\cite[Sections~3, 4 and~7.2]{An1}; we recall it for every exponent,
since Sections~\ref{subsec:standard} and~\ref{subsec:nearboundary} use
it as well. Our $P_m$ is the class denoted by $A_m$ in \cite{An1} and
\cite[Section~5.4]{PaperI}.

\begin{lemma}\label{lem:quadrangle}
Let $m\ge2$.
\begin{enumerate}[label=(\alph*)]
\item $X_m$ is a geometrically integral complete intersection of type
 $(m,m,m)$, finite and flat of degree $m^5$ over the plane. Its
 singular points are the $4m^2$ geometric points over the four triple
 points of the arrangement, and each is analytically a cone over a smooth plane
 curve of degree $m$.
\item $Y_m$ is smooth, and its exceptional curves are smooth plane
 curves of degree $m$ with normal bundle $\OO(-1)$. The class
 $P_m+b(2P_m-E_m)$ is very ample for every integer $b\ge1$; in
 particular $3P_m-E_m$ is very ample.
\item $P_m^2=m^3$, $P_m\cdot E_m=0$, $E_m^2=-4m^3$ and
 $K_{Y_m}=(m-2)(3P_m-E_m)$.
\item $e(Y_m)=m^3(2m^2-10m+15)$ and $3\sigma(Y_m)=(m^2-10)m^3$, where
 $e$ is the topological Euler characteristic.
\end{enumerate}
\end{lemma}
\begin{proof}
(a) On each standard affine chart, the coordinatewise $m$th power map
of $\PP^5$ is finite and free of rank $m^5$, with basis the monomials
whose exponents in the five affine coordinates are less than $m$. Base
change to the plane shows that $X_m$ is finite and flat of degree $m^5$
over the plane. Over $\CC$, the valuations along the first five lines
show that the ratios of their equations to the sixth are independent
modulo $m$th powers. Kummer theory gives a field of degree $m^5$ at the
generic point. Since $X_m$ is flat over the plane, the finite algebra on each
affine open of the base injects into this field after extension to
$\CC$, so $X_m$ is geometrically integral. At points over just one or
two lines, the vanishing forms are part of a regular system of
parameters, and the other roots define \'etale covers; so $X_m$ is
smooth there. Above each of the four triple points there are $m^2$
geometric points. After adjoining the nonvanishing roots \'etale
locally, the linear relation among the three vanishing forms gives the
equation $u^m+av^m+bw^m=0$ with $ab\ne0$.

(b) Blowing up the vertex of such a cone resolves it, with exceptional
curve the smooth plane curve of degree $m$ and normal bundle $\OO(-1)$.
The three products of coordinates of opposite edges generate the ideal
sheaf of the reduced singular locus twisted by two
\cite[Lemma~7.3]{An1}. Indeed, at a common zero at least three
coordinates vanish, so the point lies over a triple point; there the
opposite coordinates are units, and the products generate the maximal
ideal. If a nonzero ideal sheaf $\mathcal I$ on an integral scheme
becomes generated by global sections $s_0,\dots,s_r$ after a twist by
a line bundle, its Rees algebra is a quotient of a polynomial algebra
in $r+1$ variables and is a domain. So the blow-up along $\mathcal I$
is an integral closed subscheme of the product with $\PP^r$ that
agrees with the graph of $[s_0:\dots:s_r]$ off the centre, that is,
the closure of that graph. Hence, as in \cite[Lemma~4.1]{An1},
$Y_m$ is the closure of the graph of the resulting map
$X_m\dashrightarrow\PP^2$ inside $X_m\times\PP^2$, and the two
hyperplane classes restrict to $P_m$ and $2P_m-E_m$. The class
$P_m+b(2P_m-E_m)$ is the restriction of $\OO(1,b)$ on
$\PP^5\times\PP^2$, hence very ample for $b\ge1$.

(c) The first number is the degree of $X_m$, and $P_m\cdot E_m=0$
since $E_m$ is contracted to points. There are $4m^2$ exceptional
curves, each of self-intersection $-m$. Adjunction gives
$K_{X_m}=\OO_{X_m}(3m-6)$, and the discrepancy at each vertex is $2-m$,
so $K_{Y_m}=(m-2)(3P_m-E_m)$.

(d) The complement of the arrangement has Euler characteristic two, the
six open lines have total Euler characteristic $-6$, and the
arrangement has three ordinary double points. Over a triple point each
exceptional curve has Euler characteristic $m(3-m)$. Counting points
in the fibres over each stratum gives
\begin{align*}
 e(Y_m)&=2m^5-6m^4+3m^3+4m^2\cdot m(3-m)=m^3(2m^2-10m+15),\\
 3\sigma(Y_m)&=K_{Y_m}^2-2e(Y_m)=5(m-2)^2m^3-2e(Y_m)=(m^2-10)m^3.
 \qedhere
\end{align*}
\end{proof}

\subsection{Mixed characteristic}\label{subsec:transfer}
For Theorem~\ref{thm:mixed} we take $Y=Y_6$ and $H=3P_6-E_6$. By
Lemma~\ref{lem:quadrangle}, $K_Y=4H$, $d=1080$ and $\sigma=1872>d$. The
pair is defined over $\QQ$, since the reduced singular locus is defined
over $\QQ$ even if its geometric points are not individually rational.
We need this in Lemma~\ref{lem:compare}, which embeds the coefficient
field in $\CC$ over $\QQ$. For the complete quadrangle it is immediate,
since the six lines are themselves defined over $\QQ$; this and the small
degree $d=1080$ are why we use this surface. The lines of the Hesse and
dual Hesse arrangements of Section~\ref{subsec:standard} need a primitive
cube root of unity $\omega$, which lies in $W(\overline{\mathbf F}_p)$ for
$p\ne3$ but not in $\operatorname{Frac}W(\overline{\mathbf F}_3)$. These
surfaces would also do: the linear forms can be normalized so that
$\omega\mapsto\omega^2$ permutes them, and Galois descent, with the
Galois group acting on the Kummer coordinates through this permutation,
gives a $\QQ$-form of the pair $(Y_m,H_m)$ of
Section~\ref{subsec:standard} whose base change to $\CC$ is the given
pair. We do not need them.
Choose three sections $\mathbf x=(x_0,x_1,x_2)$ of $\OO_Y(H)$ over
$\QQ$ with no common zero. Such triples form a nonempty open subset of
the affine space of triples, in which the rational points are dense. We
apply Theorem~\ref{thm:main} over $\CC$ with these sections and fix the
resulting constant $\eta$.

For each $p$ and $h$ we construct a ring and compare its modules with
modules over this one complex cone; this is why the same constant works
for all $p$ and $h$. For ordinary sequences, \cite[Remark~3.3]{J} gives a four-dimensional
construction with residue field $\mathbf F_p$; it relies on
\cite[Main claim~1.1]{Ch} through \cite[Corollary~3.2]{J}. Here we adapt \cite[Theorem~7.2 and
Proposition~7.7]{PaperI} by normalizing over the polynomial ring in the
chosen sections.

Let $V_p=W(\Fbar)$ be the complete discrete valuation ring of Witt
vectors, $K=\operatorname{Frac}V_p$, and $R_K$ the section ring over
$K$ of the rational pair. Let $\mathcal R$ be the integral closure of
$V_p[\mathbf x]$ in $\operatorname{Frac}(R_K)$. For $h\ge4$ take $h-4$
further variables $\mathbf u$ and put
\[
 V'_p=V_p[[\mathbf u]],\qquad \Lambda=V'_p[[\mathbf x]],\qquad
 T_{p,h}=\mathcal R\otimes_{V_p[\mathbf x]}\Lambda .
\]
The prime $p$ and the three sections give four parameters, and
$\mathbf u$ supplies the remaining $h-4$. In this
subsection $\Lambda$ denotes this regular local ring of mixed
characteristic, and not a power series ring over a field as in
Lemma~\ref{lem:monotone}.

\begin{lemma}[Spreading out]\label{lem:spread}
\begin{enumerate}[label=(\alph*)]
\item $\mathcal R$ is graded, finite of rank $d$ over
 $V_p[\mathbf x]$, with $\mathcal R_0=V_p$ and
 $\mathcal R[1/p]=R_K$, and $\mathcal R/(p,\mathbf x)$ is local.
\item $T_{p,h}$ is the completion of $\mathcal R[\mathbf u]$ at
 $(p,\mathcal R_+,\mathbf u)$. It is a complete normal local domain of
 dimension $h$ and mixed characteristic $(0,p)$ with residue field
 $\Fbar$, finite of rank $d$ over $\Lambda$.
\end{enumerate}
\end{lemma}
\begin{proof}
(a) $\mathcal R$ is finite over $V_p[\mathbf x]$ by excellence, of rank
$d$. Since $R_K$ is normal and finite over $K[\mathbf x]$, localization
gives $\mathcal R[1/p]=R_K$. Thus $\mathcal R$ is also the integral
closure of $V_p[\mathbf x]$ in the graded ring $R_K$, and it is graded
by \cite[Tag~077G]{Stacks}. Applying the augmentation $R_K\to K$ to an
integral equation for an element of $\mathcal R_0$ shows that
$\mathcal R_0=V_p$, by normality of $V_p$. Hence
$\mathcal R/(p,\mathbf x)$ is a finite-dimensional connected graded
$\Fbar$-algebra, and therefore local.

(b) By (a), $(p,\mathcal R_+,\mathbf u)$ is the unique prime of
$\mathcal R[\mathbf u]$ over $(p,\mathbf x,\mathbf u)$. Completion
commutes with finite modules, and the $(p,\mathbf x,\mathbf u)$-adic
and $(p,\mathcal R_+,\mathbf u)$-adic filtrations are cofinal, which
gives the description of $T_{p,h}$. Since $\mathcal R[\mathbf u]$ is
excellent and normal, $T_{p,h}$ is a complete normal local domain with
residue field $\Fbar$ \cite[Tag~0C23]{Stacks}. Flatness of completion
preserves the inclusion of the polynomial subring and the generic rank
$d$. So $T_{p,h}$ is finite of rank $d$ over $\Lambda$, of dimension
$h$ and mixed characteristic $(0,p)$. No smoothness of the special
fibre is needed.
\end{proof}

To compare with the complex cone we need a change of coefficients that
preserves the generic rank of a module and can only decrease the number
of generators.

\begin{lemma}[Comparison with the complex cone]\label{lem:compare}
There is an injective ring map $\Lambda\hookrightarrow A=\CC[[\mathbf
x]]$, fixing $\mathbf x$, such that $T_{p,h}\otimes_\Lambda A\simeq B$.
For a finite $T_{p,h}$-module $U$ put $U'=U\otimes_\Lambda A$. Then
\[
 \rk_BU'=\rk_{T_{p,h}}U,\qquad \nu_A(U')\le\nu_\Lambda(U),
\]
and for $\mathbf y=(p,\mathbf u,\mathbf x)$ we have
$\chi_1(\mathbf y;U)=\nu_\Lambda(U)-d\rk_{T_{p,h}}U$.
\end{lemma}
\begin{proof}
The field $\operatorname{Frac}V'_p$ has cardinality at most that of the
continuum, since $\Fbar$ is countable. It therefore embeds in $\CC$ over
$\QQ$: map a transcendence basis to an algebraically independent subset
of $\CC$ and extend over the algebraic part. Applying this embedding to
the coefficients of series in $\mathbf x$ gives an injection
$\Lambda\hookrightarrow A$. As $p$ becomes a unit, and both the pair
and the three sections are defined over $\QQ$,
\[
 T_{p,h}\otimes_\Lambda A
 \simeq R_K\otimes_{K[\mathbf x]}A
 \simeq R_\CC\otimes_{\CC[\mathbf x]}A
 \simeq B .
\]
Here we use that global sections in each degree commute with field
extension, and Lemma~\ref{lem:proj}(b). A presentation matrix of $U$ over $\Lambda$ has the same generic rank
over $A$, by injectivity and the criterion by minors. Hence
$d\rk_BU'=\rk_AU'=\rk_\Lambda U=d\rk_{T_{p,h}}U$. Generators remain
generators after base change, so $\nu_A(U')\le\nu_\Lambda(U)$, even
though the coefficient map is not local. Finally, $\mathbf y$
generates the maximal ideal of the regular local ring $\Lambda$, which
has the same residue field as $T_{p,h}$. Computing Koszul homology over
$\Lambda$ as in Lemma~\ref{lem:defect}(a) gives the formula for
$\chi_1$.
\end{proof}

\begin{proof}[Proof of Theorem~\ref{thm:mixed}]
Let $U$ be a finite $T_{p,h}$-module. By Lemma~\ref{lem:compare} and
Theorem~\ref{thm:main} applied to $U'$,
\[
 \chi_1(\mathbf y;U)=\nu_\Lambda(U)-d\rk_{T_{p,h}}U
 \ \ge\ \nu_A(U')-d\rk_BU'\ \ge\ \eta\rk_{T_{p,h}}U .
\]
We may therefore take $\eta_0=\eta$ for all $p$ and $h$. As for
\eqref{eq:xbound}, the same inequality and
$\nu_{T_{p,h}}(U)\le\nu_\Lambda(U)$ give
$\chi_1(\mathbf y;U)\ge\eta\,\nu_{T_{p,h}}(U)/(d+\eta)$, which is the
second inequality since $d=1080$. Parameter independence
\cite[Proposition~2.6]{Ma}, which holds over any Noetherian local ring,
completes the proof.
\end{proof}

\begin{remark}\label{rem:hochster}
For $\mathbf y$ as above, the length-to-multiplicity ratio of any
positive-rank $T_{p,h}$-module is at least $1+\eta_0/d$. More
generally, let $T$ be either $B$ or $T_{p,h}$ and fix any system of
parameters $\mathbf z$ of $T$. For every finite $T$-module $U$ of
positive rank, the associativity formula and $\rk_TU\le\nu_T(U)$ give
\[
 0\le\frac{\chi_1(\mathbf z;U)}{\nu_T(U)}
 \le e_{\mathbf z}(T)\left(
 \frac{\ell_T(U/(\mathbf z)U)}{e_{\mathbf z}(U)}-1\right).
\]
Here $\chi_1(\mathbf z;U)\ge0$: with $h=\dim T$, the monomials of
degree less than $t$ in $\mathbf z$ give
$\ell_T(U/(\mathbf z)^tU)\le L_h(t)\,\ell_T(U/(\mathbf z)U)$, and one
compares the coefficients of $t^h$.
Convergence of the length-to-multiplicity ratio to one would therefore
give a weakly lim Cohen--Macaulay sequence. Since $B$ is complete with
residue field $\CC$, Theorem~\ref{thm:nonexist} gives a counterexample
to \cite[Conjecture~10.1]{Ho} in equal characteristic zero. In mixed
characteristic, Theorem~\ref{thm:mixed} gives counterexamples to both
\cite[Conjectures~10.1 and~13.1]{Ho}. In each case the modules have
full dimension and multiplicities are taken with respect to $\dim T$
parameters, as in Section~\ref{sec:intro}. This convention matters: with
multiplicity taken in the dimension of the module, the constant
sequence of residue fields would already have ratio one.
\end{remark}

The rings $T_{p,h}$ are far from having isolated singularities. Put
$\mathfrak q=(\mathbf x)\Lambda$ and $\mathfrak P=\mathcal R_+T_{p,h}$.

\begin{proposition}\label{prop:singular}
Let $T=T_{p,h}$.
\begin{enumerate}[label=(\alph*)]
\item $T_{\mathfrak P}$ is not Cohen--Macaulay. In particular, the
 singular locus of $T$ contains the closed set $V(\mathfrak P)$, of
 dimension $h-3$.
\item Some local cohomology module of $T$ below the top degree has
 infinite length. This distinguishes $T$ from the localized section
 rings of \cite[Example~11.10]{BHM}.
\end{enumerate}
\end{proposition}
\begin{proof}
(a) We have $T/\mathfrak P=V'_p$, of dimension $h-3$. Since
$\mathcal R/(\mathbf x)$ is finite and graded over $V_p$, its
positive-degree ideal is nilpotent. Thus $\mathfrak P$ is the unique
prime over $\mathfrak q$, and
$T_{\mathfrak P}=T\otimes_\Lambda\Lambda_{\mathfrak q}$. If
$T_{\mathfrak P}$ were Cohen--Macaulay, its parameters $\mathbf x$
would form a regular sequence, and it would be free over the regular
local ring $\Lambda_{\mathfrak q}$ by Auslander--Buchsbaum. Every
element of $\Lambda\setminus\mathfrak q$ has nonzero constant term in
$V'_p$ and maps to a unit in $A$. Hence the coefficient map of
Lemma~\ref{lem:compare} factors through $\Lambda_{\mathfrak q}$, and $B$
would be free over $A$, contradicting Theorem~\ref{thm:main} for $M=B$.
If the localization of $T$ at a prime containing $\mathfrak P$ were
regular, then so would be $T_{\mathfrak P}$. Compare
\cite[Remark~7.6]{PaperI}.

(b) For the rings of \cite[Example~11.10]{BHM}, local cohomology below
the top degree has finite length by normality and
\cite[Lemma~11.8]{BHM}. If this held for $T$, local duality over the
complete regular ring $\Lambda$ \cite[Tag~0AAK]{Stacks} would give
finite length for $\Ext^i_\Lambda(T,\Lambda)$ for all $i>0$, and these
modules would vanish at $\mathfrak q$. But by (a), a minimal free
resolution of $T_{\mathfrak P}$ over $\Lambda_{\mathfrak q}$ has
positive finite length, and its last differential has entries in the
maximal ideal. Dualizing gives a nonzero Ext module in that degree.
\end{proof}

\subsection{The three Hirzebruch--Kummer families}\label{subsec:standard}
This completes the proofs of Theorems~\ref{thm:main}, \ref{thm:mixed}
and~\ref{thm:finite}; that of Theorem~\ref{thm:nonexist} is completed
in Section~\ref{sec:higher}. The rest of this section, which is not
used there, compares the new criterion with the earlier numerical ones
by varying the polarization. Anghel~\cite[Sections~5 and~7]{An1} used three families of polarized
surfaces for the Ulrich problem, and we studied ordinary lim
Cohen--Macaulay sequences on their cones in \cite[Section~5.4]{PaperI}.
Besides the complete quadrangle, the arrangements are the twelve lines
of the four singular members of the Hesse pencil, and the nine lines of
the dual Hesse arrangement $(x^3-y^3)(y^3-z^3)(z^3-x^3)=0$. In each case
$X_m$ is the exponent-$m$ Kummer cover, $Y_m$ is the blow-up of its
reduced singular locus $\Sigma_m$, $P_m$ is the pullback of the
hyperplane class and $E_m$ is the reduced exceptional divisor, as in
Section~\ref{subsec:arith}. We normalize intersection numbers by
$P_m^2$ and write $\hat\sigma=\sigma(Y_m)/P_m^2$. For the standard
polarizations $H_m$ the numbers are as follows \cite[Proposition~3.6,
Corollary~3.7 and Section~8]{An1}, \cite[Table~1]{PaperI}.
\[
\begin{array}{lcccccc}
 \toprule
 \text{Arrangement}&P_m^2&H_m&H_m^2/P_m^2&\hat\sigma&K_{Y_m}\cdot H_m/P_m^2&H_m^2<\sigma\\
 \midrule
 \text{Hesse}&m^9&4P_m-E_m&7&3m^2-11&18m-21&m\ge3\\
 \text{Dual Hesse}&m^6&6P_m-E_m&24&2m^2-13&24m-30&m\ge5\\
 \text{Complete quadrangle}&m^3&3P_m-E_m&5&(m^2-10)/3&5(m-2)&m\ge6\\
 \bottomrule
\end{array}
\]
In each row $H_m$ is very ample for every $m\ge2$, by
\cite[Lemma~4.1, Proposition~5.1 and Lemmas~7.1 and~7.3]{An1}; for the
complete quadrangle see also Lemma~\ref{lem:quadrangle}(b), and for
Hesse the case $u=0$ of Lemma~\ref{lem:pencil}. For dual Hesse we rely on
\cite[Lemma~7.1]{An1}. Thus
Theorems~\ref{thm:main}, \ref{thm:nonexist} and~\ref{thm:finite} apply
in the full range of the last column. In particular neither the local
ring at the vertex nor its completion admits a weakly lim
Cohen--Macaulay sequence.

Two standard pairs were left open in \cite[Corollary~5.4 and
Remark~5.6]{PaperI}: dual Hesse at $m=7$, with
$(\lambda,\sigma/d)=(23/4,85/24)$, and the complete quadrangle at $m=8$,
with $(\lambda,\sigma/d)=(6,18/5)$. In both cases $\lambda>5$ and
$\sigma/d<4$, so the local criterion of \cite[Theorem~1.3]{PaperI} does
not apply. The completed cones were already known to have no small
Cohen--Macaulay module \cite[Corollary~9.3]{An3}, and in
\cite[Corollary~5.7]{PaperI} we excluded ordinary sequences after
changing the polarizations. Theorem~\ref{thm:nonexist} excludes weakly
lim, and hence also ordinary, sequences for the standard polarizations
themselves.

For the complete quadrangle at $m=6$ we recover the surface of
\cite[Corollary~4.3]{An2} and \cite[Section~7]{Ch}, used in
Section~\ref{subsec:transfer}; there $P_6$ is denoted by $J$ in
\cite[Section~3]{Stwo}. For this cone, \cite[Corollary~3.2]{J} deduces
ordinary nonexistence from \cite[Main claim~1.1]{Ch}, and an
unconditional proof appears in \cite[Corollary~5.4]{PaperI}.

\subsection{Very ample polarizations near the signature bound}\label{subsec:nearboundary}
For the standard polarizations in the table, $H_m^2/\sigma$ tends to
zero. On the same surfaces we can make this ratio tend to one from
below, while $\lambda$ tends to infinity. The idea is to add to $H_m$
multiples of a globally generated divisor $L_m$ with $L_m^2=0$. Adding
$uL_m$ raises the degree by $2uH_m\cdot L_m$, and for every integer
$u\ge0$ it keeps the polarization very ample. For dual Hesse we also use fractional multiples, pulled back
from a plane curve. For real $u\ge0$ we write
\[
 \hat d(u)=\frac{(H_m+uL_m)^2}{P_m^2},\qquad
 \hat\kappa(u)=\frac{K_{Y_m}\cdot(H_m+uL_m)}{P_m^2},
\]
so that $\lambda=\hat\kappa(u)/\hat d(u)$ on the ray $H_m+uL_m$.

\begin{lemma}[Hesse and the complete quadrangle]\label{lem:pencil}
For Hesse put $\nu=3$, and for the complete quadrangle put $\nu=2$. Let
$L_m=\nu P_m-E_m$. Then $L_m$ is globally generated, $L_m^2=0$,
$H_m=P_m+L_m$ and $H_m\cdot L_m=\nu P_m^2$. For every $m\ge2$ and every
integer $u\ge0$, the divisor $H_m+uL_m$ is very ample.
\end{lemma}
\begin{proof}
For Hesse, multiplying the three Kummer coordinates of each triangle
gives four cubics. Their common zeros lie over the nine base points of
the pencil. Each base point lies on one line of each triangle, and above
it the four cubics are the four local Kummer coordinates times units.
They therefore generate $\mathcal I_{\Sigma_m}(3)$. For the complete
quadrangle, the three products for opposite edges generate
$\mathcal I_{\Sigma_m}(2)$, as in the proof of
Lemma~\ref{lem:quadrangle}(b). In each case the Rees algebra
construction gives a closed immersion
\[
 j_m\colon Y_m\hookrightarrow X_m\times\PP^\nu,\qquad
 j_m^*\OO(1,0)=\OO_{Y_m}(P_m),\qquad j_m^*\OO(0,1)=\OO_{Y_m}(\nu P_m-E_m)
\]
\cite[Lemma~4.1, Proposition~5.1 and Lemma~7.3]{An1}. Thus $L_m$ is
globally generated. Since $P_m\cdot E_m=0$ and $E_m^2=-\nu^2P_m^2$, we
have $L_m^2=0$, and $H_m=P_m+L_m$ gives $H_m\cdot L_m=P_m\cdot L_m=\nu
P_m^2$. Finally $\OO_{Y_m}(H_m+uL_m)=j_m^*\OO(1,u+1)$, and the
Segre--Veronese embedding of bidegree $(1,u+1)$ proves very ampleness.
For the complete quadrangle this is Lemma~\ref{lem:quadrangle}(b) with
$b=u+1$.
\end{proof}

For dual Hesse we have $(5P_m-E_m)^2=13P_m^2$, so we construct a
divisor of square zero from just one of the twelve triple points. Fix
such a point $o$, let $Z_o$ be the reduced fibre of $X_m$ over $o$, and
let $E_{m,o}$ be the sum of the exceptional curves over $Z_o$.

\begin{lemma}[Dual Hesse]\label{lem:dualhesse}
Put $L_m=P_m-E_{m,o}$.
\begin{enumerate}[label=(\alph*)]
\item $E_{m,o}$ consists of $m^5$ disjoint curves of square $-m$, so
 $E_{m,o}^2=-P_m^2$. Hence $L_m^2=0$ and $H_m\cdot L_m=5P_m^2$.
\item There is a morphism
 \[
  \psi_m\colon Y_m\longrightarrow C_m=\{a_1U_1^m+a_2U_2^m+a_3U_3^m=0\}
  \subset\PP^2,\qquad a_1a_2a_3\ne0,
 \]
 with $\psi_m^*\OO_{C_m}(1)=\OO_{Y_m}(L_m)$. It maps each exceptional
 curve over $o$ isomorphically onto the smooth plane curve $C_m$.
\item For every globally generated line bundle $\mathcal N$ of degree
 $\delta$ on $C_m$, the line bundle $\OO_{Y_m}(H_m)\otimes\psi_m^*\mathcal
 N$ is very ample, with numerical class $H_m+(\delta/m)L_m$. In
 particular $H_m+uL_m$ is very ample for every integer $u\ge0$.
\end{enumerate}
\end{lemma}
\begin{proof}
(a) The curves over $Z_o$ are pairwise disjoint and each has square
$-m$ \cite[Proposition~3.4 and the proof of Corollary~3.5]{An1}, so
$E_{m,o}^2=-m^6=-P_m^2$ and
$L_m^2=0$. Since $E_m\cdot E_{m,o}=E_{m,o}^2$, we get
$H_m\cdot L_m=6P_m^2+E_m\cdot E_{m,o}=5P_m^2$.

(b) Let $z_1,z_2,z_3$ be the Kummer coordinates of the three lines
through $o$; their common zero set is $Z_o$. To see that they generate
$\mathcal I_{Z_o}(1)$, fix $q\in Z_o$ and work on a chart $z_j\ne0$
with $j>3$. By \cite[Proposition~3.4 and the proof of Lemma~4.2]{An1},
\[
 \widehat\OO_{X_m,q}\simeq
 \CC[[x_1,x_2,x_3]]/(a_1x_1^m+a_2x_2^m+a_3x_3^m),\qquad a_1a_2a_3\ne0,
\]
where $z_i/z_j$ maps to $x_i$ for $1\le i\le3$. Since $x_1,x_2,x_3$
generate the maximal ideal of $\widehat\OO_{X_m,q}$, faithful flatness
of completion shows that the three ratios $z_i/z_j$ generate $\mm_q$ in
$\OO_{X_m,q}$; compare the proof of \cite[Lemma~4.2]{An1}. The
scheme-theoretic fibre over $o$ is not reduced: the local equations of
the first two lines pull back to $x_1^m$ and $x_2^m$, which generate
its ideal in the completion, with radical $(x_1,x_2,x_3)$. Near the
points over $o$, the centre of the blow-up is the reduced fibre $Z_o$.

On the blow-up chart $x_2=y_2x_1$, $x_3=y_3x_1$, the strict transform
has equation $a_1+a_2y_2^m+a_3y_3^m=0$. The ideal $(x_1,x_2,x_3)$
extends to $(x_1)$, and dividing the three sections by $x_1$ gives
$(1,y_2,y_3)$. The other two charts give the same conclusion. Away from
$Z_o$, at least one of the three coordinates is a unit in a local
trivialization. Thus $\mathcal I_{Z_o}\OO_{Y_m}=\OO_{Y_m}(-E_{m,o})$,
with multiplicity one along each component, as in
\cite[Corollary~3.5, (10)]{An1}. We obtain a surjection
\[
 \OO_{Y_m}^{\oplus3}\twoheadrightarrow
 \bigl(\mathcal I_{Z_o}\OO_{Y_m}\bigr)\otimes\OO_{Y_m}(P_m)
 =\OO_{Y_m}(L_m).
\]
The linear relation among the three line equations gives the same
homogeneous equation for the divided sections as for the cone
coordinates. So the divided sections define a morphism $\psi_m$ to
$C_m$ with $\psi_m^*\OO_{C_m}(1)=\OO_{Y_m}(L_m)$, and the chart
calculation shows that $\psi_m$ maps each exceptional curve over $o$
isomorphically onto $C_m$.

(c) Let $i_m\colon Y_m\hookrightarrow\PP^M$ be the embedding given by
$H_m=6P_m-E_m$ \cite[Lemma~7.1]{An1}. Composing $\psi_m$ with the
morphism $C_m\to\PP^{M'}$ defined by $\mathcal N$ and taking the graph
gives a closed immersion $Y_m\hookrightarrow\PP^M\times\PP^{M'}$, and
the Segre embedding pulls the hyperplane bundle back to
$\OO_{Y_m}(H_m)\otimes\psi_m^*\mathcal N$. Since $C_m$ is a plane curve
of degree $m$, the line bundles $\mathcal N^{\otimes m}$ and
$\OO_{C_m}(\delta)$ have the same degree, so their pullbacks are
numerically equivalent and $\psi_m^*\mathcal N\equiv(\delta/m)L_m$. The
case $\mathcal N=\OO_{C_m}(u)$ gives $H_m+uL_m$. For an integer
$u\ge1$ one can compose $(i_m,\psi_m)\colon Y_m\to\PP^M\times\PP^2$
with the Segre--Veronese embedding of bidegree $(1,u)$. For $u=0$
one uses $i_m$ alone.
\end{proof}

Thus a line bundle on $Y_m$ may lie on the ray $H_m+uL_m$ with $u$ not
an integer. The canonical classes are $K_{Y_m}=(9m-12)P_m-(2m-3)E_m$ for
Hesse, $K_{Y_m}=(6m-9)P_m-(m-2)E_m$ for dual Hesse and
$K_{Y_m}=(m-2)H_m$ for the complete quadrangle
\cite[Proposition~3.6]{An1}.

\begin{lemma}[Degrees and slopes]\label{lem:degslopes}
With $L_m$ as in Lemmas~\ref{lem:pencil} and~\ref{lem:dualhesse},
\[
\begin{array}{lccc}
 \toprule
 \text{Arrangement}&\hat d(u)&\hat\kappa(u)&
 \max\{u\in\ZZ_{\ge0}:\hat d(u)<\hat\sigma\}\\
 \midrule
 \text{Hesse}&7+6u&18m-21+9(m-1)u&\lfloor(m^2-7)/2\rfloor\\
 \text{Dual Hesse}&24+10u&24m-30+(5m-7)u&\lfloor(m^2-19)/5\rfloor\\
 \text{Complete quadrangle}&5+4u&(m-2)(5+2u)&\lfloor(m^2-26)/12\rfloor\\
 \bottomrule
\end{array}
\]
The last column assumes $\hat d(0)<\hat\sigma$. For $m\ge3$ the ratio
$\hat\kappa(u)/\hat d(u)$ decreases strictly in $u$, with limit
$3(m-1)/2$, $(5m-7)/10$ and $(m-2)/2$, respectively.
\end{lemma}
\begin{proof}
The first two columns follow from Lemmas~\ref{lem:pencil}
and~\ref{lem:dualhesse}, the canonical classes above and
$P_m\cdot E_m=0$, $E_m^2=-9P_m^2,-12P_m^2,-4P_m^2$
\cite[Corollary~3.5]{An1}. Write $\hat d(u)=\hat d(0)+cu$, with
$c=6,10,4$. Since the inequality $\hat d(u)<\hat\sigma$ is strict, the
largest such integer $u$ is $\lceil(\hat\sigma-\hat d(0))/c\rceil-1$,
which gives the last column. Finally
$\hat\kappa(u)\hat d'(u)-\hat\kappa'(u)\hat d(u)$ is the constant
$45m-63$, $120m-132$ and $10(m-2)$, respectively, which is positive for
$m\ge3$; the limits are $\hat\kappa'/\hat d'$.
\end{proof}

\begin{proposition}\label{prop:nearboundary}
On the Hesse surfaces for $m\ge4$, the dual Hesse surfaces for $m\ge9$
and the complete quadrangle surfaces for $m\ge10$, there are very ample
divisors $H'_m$ such that, with $d_m=(H'_m)^2$ and
$\lambda_m=K_{Y_m}\cdot H'_m/d_m$,
\[
 1<\frac{\sigma(Y_m)}{d_m}<2,\qquad \lambda_m>5 .
\]
In each family $\sigma(Y_m)/d_m=1+O(m^{-2})$ and $\lambda_m\to\infty$.
The completed local rings at the vertices admit neither weakly lim
Cohen--Macaulay sequences nor nonzero finite maximal Cohen--Macaulay
modules.
\end{proposition}
\begin{proof}
\emph{Integral multiples.} Take $m\ge4$ for Hesse and $m\ge10$ for the
other two families. Choose $u_m$ from the last column of
Lemma~\ref{lem:degslopes}, except at $m=10$ for dual Hesse and the
complete quadrangle, where we take $12$ and $3$, respectively. Put
$H'_m=H_m+u_mL_m$, which is very ample by Lemmas~\ref{lem:pencil}
and~\ref{lem:dualhesse}. For a maximal choice,
$0<\hat\sigma-\hat d(u_m)\le c$ with $c=6,10,4$. Since $\hat\sigma>2c$
in these ranges, $\hat d(u_m)>\hat\sigma/2$, and
\[
 1<\frac{\sigma(Y_m)}{d_m}=1+\frac{\hat\sigma-\hat d(u_m)}{\hat d(u_m)}<2,
 \qquad\frac{\sigma(Y_m)}{d_m}=1+O(m^{-2}).
\]
By Lemma~\ref{lem:degslopes}, $\lambda_m$ exceeds $3(m-1)/2$,
$(5m-7)/10$ and $(m-2)/2$, respectively. Thus $\lambda_m\to\infty$, and
$\lambda_m>5$ for Hesse when $m\ge5$ and for the other two families
when $m\ge12$. For Hesse at $m=4$, dual Hesse at $m=11$ and the
complete quadrangle at $m=11$ we get $\lambda_m=159/31$, $597/112$ and
$57/11$, respectively. At $m=10$ the maximal choices for dual Hesse and
the complete quadrangle give slopes $449/92$ and $136/29$, both below
five; the smaller multiples give, in the same order,
\[
 (\sigma/d_{10},\lambda_{10})=(187/144,121/24)
 \quad\text{and}\quad(30/17,88/17).
\]

\emph{Dual Hesse at exponent nine.} Here $\hat\sigma=149$,
$\hat d(u)=24+10u$ and $\hat\kappa(u)=186+38u$. The inequalities
$\hat d(u)<\hat\sigma<2\hat d(u)$ and $\hat\kappa(u)>5\hat d(u)$ hold
exactly when
\[
 \frac{101}{20}<u<\frac{11}{2},
\]
an interval containing no integer. To realize $u=16/3=48/9$, we
construct a globally generated line bundle of degree $48$ on the plane
curve $C_9$ of Lemma~\ref{lem:dualhesse}. Choose six distinct points
$Q_1,\dots,Q_6$ on $C_9$ and put
\[
 \mathcal N=\OO_{C_9}(6)(-Q_1-\dots-Q_6),
\]
of degree $6\cdot9-6=48$. To obtain a section nonzero at a point
$y\notin\{Q_1,\dots,Q_6\}$, choose one line through each $Q_i$ avoiding
$y$ and take the product of their equations. If $y=Q_i$, choose the
line at $Q_i$ transverse to $C_9$ and the other five lines avoiding
$y$; the product then vanishes to order exactly one at $y$, so its
section of $\mathcal N$ is nonzero there. Thus $\mathcal N$ is globally
generated, and Lemma~\ref{lem:dualhesse}(c) gives a very ample divisor
$H'_9\equiv H_9+(16/3)L_9$. Substitution gives
\[
 d_9/P_9^2=232/3,\qquad K_{Y_9}\cdot H'_9/P_9^2=1166/3,\qquad
 (\sigma/d_9,\lambda_9)=(447/232,583/116).
\]
This proves the numerical assertions in every case. The nonexistence
assertions follow from Theorem~\ref{thm:nonexist} and
Corollary~\ref{cor:mcm}(a).
\end{proof}

All these examples satisfy the graded criterion of
\cite[Theorem~1.3]{PaperI}. Either branch of its local criterion would
require an integer $q\ge\lambda_m/5>1$ with $q^2<\sigma/d_m<2$. The
obstruction $\sigma>2d_m$ to the existence of a small Cohen--Macaulay
module in \cite[Theorem~1.2]{OAI} does not apply either. See also
\cite[Theorems~8.2 and~10.3]{An3}.

\begin{remark}[The first exponents on the three rays]\label{rem:first-exponents}
The lower limits in Proposition~\ref{prop:nearboundary} are sharp on the
numerical rays $H_m+uL_m$, $u\ge0$. Indeed, $\hat\kappa(u)/\hat d(u)$ is
nonincreasing, and its value at $u=0$ rules out $m\le3$ for Hesse,
$m\le6$ for dual Hesse and $m\le7$ for the complete quadrangle. In the
four remaining cases below the stated limits, the two necessary
inequalities give incompatible bounds:
\[
\begin{array}{lcccc}
 \toprule
 &\multicolumn{2}{c}{\text{Dual Hesse}}
 &\multicolumn{2}{c}{\text{Complete quadrangle}}\\
 m&7&8&8&9\\
 \midrule
 2\hat d(u)>\hat\sigma&u>37/20&u>67/20&u>1&u>41/24\\
 \hat\kappa(u)>5\hat d(u)&u<9/11&u<42/17&u<5/8&u<5/3\\
 \bottomrule
\end{array}
\]
If one restricts to integral $u$, the first exponent for dual Hesse is
$10$, as the open interval at $m=9$ shows. In particular, for the
complete quadrangle the threshold $10$ is also sharp among the classes
$P_m+b(2P_m-E_m)$, $b\ge1$, of Lemma~\ref{lem:quadrangle}(b).
\end{remark}

\begin{remark}[The gaps for integral multiples]\label{rem:gaps}
For Hesse the gap $\hat\sigma-\hat d(u_m)$ is $3$ for odd $m$ and $6$
for even $m$. For the complete quadrangle,
$H'_m=P_m+b_m(2P_m-E_m)$ with $b_m=u_m+1$, the class of
Lemma~\ref{lem:quadrangle}(b). For $m\ge11$ the number
$\xi_m=3(\hat\sigma-\hat d(u_m))=m^2-25-12u_m$ lies in
$\{3,8,11,12\}$, according to the square of $m$ modulo $12$, so that
$\sigma/d_m=1+\xi_m/(m^2-10-\xi_m)\le1+12/(m^2-22)$. For
$m\ge11$ the gap $\sigma-d_m$ equals $m^3$ precisely when
$m\equiv\pm2\pmod6$, by reducing $m^2-25-12u_m$
modulo $12$; the first such $m$ is $14$. There
$H'_{14}=31P_{14}-15E_{14}$ is the restriction of $\OO(1,15)$, the
ratio of degree to signature rises from $5/62$ to $61/62$, and
$\lambda_{14}=396/61$; the standard polarization on the same surface is
covered by \cite[Corollary~5.4]{PaperI}. For dual Hesse at $m\ge11$ one
has $\sigma-d_m=m^6$ precisely when $m\equiv\pm2\pmod5$, since
$\hat\sigma-\hat d(u_m)=2m^2-37-10u_m$.
\end{remark}

\subsubsection*{Other line arrangements}
The construction for dual Hesse extends to other line arrangements and
to points of higher multiplicity. A point of multiplicity $r_o$ gives a
curve of degree $m^{r_o-2}$, and pulling back line bundles from this
curve improves the order of $\sigma/d-1$ from $m^{-2}$ to $m^{-r_o}$.

Fix an arrangement $\mathfrak A$ of
$k_{\mathfrak A}\ge4$ distinct complex lines, not all concurrent, and
let $t_j$ be the number of its points of multiplicity $j$. Put
\[
 T_{\mathfrak A}=\sum_{j\ge3}t_j,\qquad
 Q_{\mathfrak A}=3-k_{\mathfrak A}+\sum_{j\ge3}(j-2)t_j .
\]
For the resolutions in \cite[Section~3]{An1} we have
$P_m^2=m^{k_{\mathfrak A}-3}$, and rewriting \cite[Corollary~3.7]{An1}
gives
\[
 \hat\sigma=\frac{\sigma(Y_m)}{P_m^2}
 =1-T_{\mathfrak A}+\frac{Q_{\mathfrak A}(m^2-1)}{3}.
\]
If $Q_{\mathfrak A}<0$, then $\hat\sigma\le-T_{\mathfrak A}$ for
$m\ge2$. If $Q_{\mathfrak A}=0$, then $T_{\mathfrak A}\ge1$ and again
$\hat\sigma\le0$. In either case no ample divisor has square less than
the signature.

Suppose from now on that $Q_{\mathfrak A}>0$, and fix a point $o$ of
multiplicity $r_o\ge3$. Such a point exists, and $r_o\le k_{\mathfrak
A}-2$, since $k_{\mathfrak A}-1$ concurrent lines would give
$Q_{\mathfrak A}=0$. Choose $\nu\ge1$ independent of $m$ such that
$\mathcal I_{\Sigma_m}(\nu)$ is globally generated for every $m$; for
instance, take an upper bound on the degrees of the generators of the
fixed homogeneous ideal $J_{\mathfrak A}$ used in
\cite[Lemma~4.2]{An1}, which is built from the incidence data of
$\mathfrak A$ and does not depend on $m$. On a chart $z_j\ne0$, a generator
of degree at most $\nu$, multiplied by the appropriate power of $z_j$,
gives the same local function after trivialization. Thus $H_m=(\nu+1)P_m-E_m$ is very ample
by \cite[Lemma~4.1]{An1}. Let $E_{m,o}$ be the sum of the exceptional
curves over $o$, and put $L_m=P_m-E_{m,o}$.

\begin{proposition}[Other line arrangements]\label{prop:other-covers}
Suppose that $Q_{\mathfrak A}>0$, and let $o$, $r_o$, $\nu$, $H_m$ and
$L_m$ be as above. For all sufficiently large $m$ there is a very ample
divisor $\widetilde H_m$ on $Y_m$ with the following properties.
\begin{enumerate}[label=(\alph*)]
\item $\widetilde H_m\equiv H_m+uL_m$ for some $u\ge0$, and
 $\widetilde H_m^2$ is the largest square below $\sigma(Y_m)$ among
 classes of line bundles on the ray $H_m+uL_m$, $u\ge0$.
\item As $m\to\infty$,
 \[
  \frac{\sigma(Y_m)}{\widetilde H_m^2}-1\asymp m^{-r_o},\qquad
  \frac{K_{Y_m}\cdot\widetilde H_m}{m\,\widetilde H_m^2}\longrightarrow
  \frac{k_{\mathfrak A}-r_o-1}{2\nu}>0 ,
 \]
 where $\asymp$ denotes upper and lower bounds by positive constant
 multiples.
\end{enumerate}
In particular Theorem~\ref{thm:nonexist} applies to
$(Y_m,\widetilde H_m)$ for all sufficiently large $m$.
\end{proposition}

\begin{proof}
\emph{The curve and its degree.} The $r_o$ Kummer coordinates through
$o$ generate the ideal of the reduced fibre locally at each of its
points, as in the proof of Lemma~\ref{lem:dualhesse}, and they have no
common zero elsewhere. Removing their common exceptional divisor
$E_{m,o}$ gives a morphism
\[
 \psi_m\colon Y_m\longrightarrow C_{m,o}\subset\PP^{r_o-1},\qquad
 \psi_m^*\OO_{C_{m,o}}(1)=\OO_{Y_m}(L_m).
\]
Indeed, the $r_o$ line equations span a pencil. Their $r_o-2$
independent linear relations hold for the $m$th powers of the
coordinates, first off the exceptional locus and then everywhere, and
they cut out the smooth complete intersection $C_{m,o}$ of
\cite[Proposition~3.4]{An1}. On each exceptional curve $E'$ over $o$
the divided sections are its homogeneous coordinates, so $\psi_m$
identifies $E'$ with $C_{m,o}$. In particular
\[
 e_m=\deg\OO_{C_{m,o}}(1)=m^{r_o-2}=L_m\cdot E',\qquad
 2g(C_{m,o})-2=e_m\bigl((r_o-2)m-r_o\bigr).
\]
By \cite[Proposition~3.4, the proof of Corollary~3.5 and
Proposition~3.6]{An1},
\[
 L_m^2=0,\qquad H_m\cdot L_m=\nu P_m^2,\qquad
 K_{Y_m}\cdot L_m=\bigl((k_{\mathfrak A}-r_o-1)m-k_{\mathfrak A}+r_o-1\bigr)P_m^2 .
\]

\medskip\noindent
\emph{Choosing the degree on the curve.} Write
$\hat d_0=H_m^2/P_m^2=(\nu+1)^2-T_{\mathfrak A}$ and
$\hat d(u)=\hat d_0+2\nu u$. The exact gap is
\[
 \hat\sigma-\hat d(u)=\frac{Q_{\mathfrak A}(m^2-1)}{3}-\nu(\nu+2)-2\nu u .
\]
For large $m$ the largest nonnegative integer $u_m$ with
$\hat d(u_m)<\hat\sigma$ is $\lceil(\hat\sigma-\hat d_0)/(2\nu)\rceil-1$,
and the graph argument gives a very ample divisor $H_m+u_mL_m$. Since
$\hat\sigma-\hat d(u_m)$ is a positive multiple of $1/3$ bounded by
$2\nu$, the relative error has order $m^{-2}$.

We can reduce the step from $1$ to $1/e_m$. If $H_m+uL_m$ is the
numerical class of a line bundle, intersecting with $E'$ gives
$e_mu\in\ZZ$. The largest integer $\delta_m$ with
$\hat d(\delta_m/e_m)<\hat\sigma$ is
\[
 \delta_m=\left\lceil\frac{e_m(\hat\sigma-\hat d_0)}{2\nu}\right\rceil-1
 \sim\frac{Q_{\mathfrak A}}{6\nu}\,m^{r_o} .
\]
Since $g(C_{m,o})=O(m^{r_o-1})$, we have $\delta_m\ge2g(C_{m,o})$ for all
sufficiently large $m$. Every line bundle $\mathcal N_m$ of degree
$\delta_m$ on $C_{m,o}$ is then globally generated, since Serre duality gives
$H^1(C_{m,o},\mathcal N_m(-y))=0$ at every point $y$. As in
Lemma~\ref{lem:dualhesse}(c), the line bundle
$\OO_{Y_m}(H_m)\otimes\psi_m^*\mathcal N_m$ is very ample and defines a
divisor $\widetilde H_m\equiv H_m+(\delta_m/e_m)L_m$.

Since $3$ divides $m(m^2-1)$ and $r_o\ge3$, the number
$e_m(\hat\sigma-\hat d_0)$ is an integer. It follows that
\[
 1\le e_m\bigl(\hat\sigma-\widetilde H_m^2/P_m^2\bigr)\le2\nu .
\]
Thus $\widetilde H_m$ has the largest square below $\sigma$ among
classes of line bundles on the ray $H_m+uL_m$, $u\ge0$, which proves
(a). Since
$\widetilde H_m^2/P_m^2\sim Q_{\mathfrak A}m^2/3$,
$K_{Y_m}\cdot H_m/P_m^2=O(m)$ and $\delta_m/e_m\sim Q_{\mathfrak
A}m^2/(6\nu)$, we obtain
\[
 \frac{\sigma(Y_m)}{\widetilde H_m^2}-1\asymp m^{-r_o},\qquad
 \frac{K_{Y_m}\cdot\widetilde H_m}{m\,\widetilde H_m^2}\longrightarrow
 \frac{k_{\mathfrak A}-r_o-1}{2\nu}>0 .
\]
This proves (b). Since $\widetilde H_m$ is very ample and
$\widetilde H_m^2<\sigma(Y_m)$, Theorem~\ref{thm:nonexist} applies.
\end{proof}

\begin{remark}[The three rays of Proposition~\ref{prop:nearboundary}]\label{rem:three-rays}
Dual Hesse is the case $r_o=3$, $\nu=5$ of
Proposition~\ref{prop:other-covers}. For Hesse and the complete
quadrangle we can keep the divisors $L_m=\nu P_m-E_m$ of
Lemma~\ref{lem:pencil}, with $(r_o,\nu)=(4,3)$ and $(3,2)$,
respectively. The $m$th powers of the products used there come from
four distinct members of the Hesse pencil of cubics, or from three
distinct members of the pencil of conics through the four vertices. In
a basis of either pencil, the forms become pairwise nonproportional
linear forms in two variables, just as for $r_o$ lines through a point.
Their relations persist after removal of the common exceptional factor,
giving a map to a smooth complete intersection of the same type as
$C_{m,o}$. Here $L_m\cdot E'=-E'^2=m^{r_o-2}$ for each exceptional
component $E'$, so the map is nonconstant and hence surjective. As
$H_m=P_m+L_m$, we again have $H_m\cdot L_m=\nu P_m^2$. Thus the choice of $\delta_m$ in the proof of
Proposition~\ref{prop:other-covers} maximizes the degree below the
signature on each of the three rays for all large $m$. The lower bound
on the gap needs only intersection numbers. If $H_m+uL_m$ is the numerical
class of a line bundle, intersecting with $E'$ gives $e_mu\in\ZZ$, where
$e_m=m^{r_o-2}$, and $e_m(\hat\sigma-\hat d_0)$ is the integer
$m^2(3m^2-18)$ for Hesse and $m(m^2-25)/3$ for the complete quadrangle.
Hence $\hat\sigma-\hat d(u)\ge1/e_m$ whenever this gap is positive,
which gives the lower bounds in the table below; the matching upper
bounds use the curve maps above. Substituting $u=\delta_m/e_m$ in $\hat d(u)$
and $\hat\kappa(u)$ gives
\[
\begin{array}{lcc}
 \toprule
 \text{Arrangement}&\sigma/\widetilde H_m^2-1&
 \displaystyle\lim_{m\to\infty}\frac{K_{Y_m}\cdot\widetilde H_m}{m\,\widetilde H_m^2}\\
 \midrule
 \text{Hesse}&\asymp m^{-4}&3/2\\
 \text{Dual Hesse}&\asymp m^{-3}&1/2\\
 \text{Complete quadrangle}&\asymp m^{-3}&1/2\\
 \bottomrule
\end{array}
\]
\end{remark}

The numerical checks for this section are in
\path{anc/check_polarizations.py}.

\section{Dependence of the order on the polarized surface}\label{sec:power}

Once the surface and the three sections have been chosen, the same
order $Q$ in Theorem~\ref{thm:finite} works for modules of every rank.
Could we choose $Q$ in terms of $d$ alone? The answer is no. The
construction below keeps $d$ fixed while forcing every entry of a
minimal relation matrix of $R$ over $S$ to vanish to order at least
$q$, for any prescribed $q\ge2$. Algebraically it is the substitution
$x_i=y_i^q$; geometrically it is the fibre product with the $q$th power
map of the plane. We check that the result is still a smooth surface to
which Theorem~\ref{thm:finite} applies. Theorem~\ref{thm:power} extends
the construction to every dimension and shows that the least
admissible order grows linearly in $q$.

\begin{proposition}\label{prop:power}
Fix $(Y,H)$ as in Theorem~\ref{thm:main}, with $\sigma>d$. For every
integer $q\ge2$ there is a smooth connected polarized surface
$(Y',H')$, with $H'$ ample and globally generated, $(H')^2=d$ and
\[
 \sigma(Y')-d=q^2(\sigma(Y)-d).
\]
For a suitable choice of three sections of $\OO_{Y'}(H')$ with no
common zero, write $A'\subset B'$ for the corresponding completed rings
and $\nn'$ for the maximal ideal of $A'$. The module $B'/(\nn')^qB'$ is
nonzero and free over $A'/(\nn')^q$. In particular any admissible order
in Theorem~\ref{thm:finite} for these data is greater than $q$.
\end{proposition}

After a general invertible linear change of $x_0,x_1,x_2$, the three
curves $Y_i=(x_i=0)$ on $Y$ are smooth and integral and meet pairwise
transversely: Bertini gives smoothness, ampleness gives connectedness,
and Bertini on the restrictions gives transversality. The three curves
have no common point. Form the fibre product
\[
 \begin{array}{ccc}
 Y'&\xrightarrow{\varpi}&Y\\
 \downarrow f'&&\downarrow f\\
 \PP^2_y&\xrightarrow{[y_i]\mapsto [y_i^q]}&\PP^2_x ,
 \end{array}
\]
put $H'=(f')^*\OO(1)$, and let $S'=\CC[y_0,y_1,y_2]$ and
$R'=R\otimes_SS'$, with $x_i\mapsto y_i^q$ and the old degrees
multiplied by $q$.

\begin{lemma}[The surface after substitution]\label{lem:subst}
The surface $Y'$ is smooth, $H'$ is ample and globally generated,
$\varpi^*H=qH'$ and $(H')^2=d$.
\end{lemma}
\begin{proof}
The lower map is finite flat of degree $q^2$. Locally on $Y$, the cover
extracts $q$th roots of units and of at most two members of a regular
coordinate system, since at most two of the curves $Y_i$ pass through a
point and they meet transversely there. Thus $Y'$ is smooth. The class
$H'$ is ample and globally generated since $f'$ is finite. Pulling back
$\OO(1)$ along the two paths in the square gives $\varpi^*H=qH'$, and
$(H')^2=\deg f'=d$.
\end{proof}

\begin{lemma}[The full section ring]\label{lem:fullring}
$R'$ is the full section ring of $(Y',H')$. In particular
$H^0(Y',\OO_{Y'})=\CC$, so $Y'$ is connected.
\end{lemma}
\begin{proof}
We must check that the substitution gives all sections of the new
polarization. On the standard chart $y_j\ne0$ one has
\[
 (R')_{(y_j)}\simeq R_{(x_j)}\otimes_{S_{(x_j)}}S'_{(y_j)},
\]
where parentheses denote the degree-zero part after localization.
Indeed, after inverting $x_j$, each old homogeneous element can be made
of degree zero by a power of $x_j=y_j^q$. These identifications give
$\widetilde{R'}=f'_*\OO_{Y'}$ as algebras, by finite base change. Since
$R$ is the full graded section module of $f_*\OO_Y$, we have
$\HH^i_{S_+}(R)=0$ for $i=0,1$. The algebra $S'$ is free over $S$, with
basis $y^\alpha$ for $0\le\alpha_i<q$. Flat base change in the \v Cech
complex and $\sqrt{(y_0^q,y_1^q,y_2^q)}=S'_+$ therefore give
$\HH^i_{S'_+}(R')=0$ for $i=0,1$. The exact sequence relating a graded
module to its section module now identifies $R'$ with the full section
ring of $H'$, by the projection formula. In degree zero this gives
$H^0(Y',\OO_{Y'})=\CC$.
\end{proof}

\begin{lemma}[The signature]\label{lem:sigma-power}
$\sigma(Y')-d=q^2(\sigma(Y)-d)$.
\end{lemma}
\begin{proof}
Adjunction gives $e(Y_i)=-(1+\lambda)d$, and each $Y_i$ loses $2d$
points on its open stratum. Over the complement of the three curves,
over their open strata and over their pairwise intersections, the cover
has $q^2$, $q$ and $1$ points in a fibre, respectively. The reduced
inverse images of the $Y_i$ are divisors of class $H'$. Ramification
and additivity of Euler characteristic give
\begin{align*}
 K_{Y'}&=\varpi^*K_Y+3(q-1)H',\\
 K_{Y'}^2&=q^2K_Y^2+6q(q-1)\lambda d+9(q-1)^2d,\\
 e(Y')&=q^2\bigl[e(Y)+3(\lambda+2)d\bigr]-3q(\lambda+3)d+3d .
\end{align*}
Substituting in $3\sigma(Y')=K_{Y'}^2-2e(Y')$ gives
$3\sigma(Y')=3q^2\sigma(Y)-3(q^2-1)d$, which is the formula.
\end{proof}

\begin{proof}[Proof of Proposition~\ref{prop:power}]
Lemmas~\ref{lem:subst}--\ref{lem:sigma-power} give the surface. In
particular $\sigma(Y')>d$, so Theorem~\ref{thm:finite} applies to it.
Take the sections $y_0,y_1,y_2$, and the minimal graded $S$-presentation
of $R$, with $g$ generators. Its relation matrix has entries in $S_+$,
so after substitution it vanishes modulo $(y_0,y_1,y_2)^q$. Completion
preserves this finite-length quotient. Forgetting the grading gives
isomorphisms of $A'$-modules
\[
 B'/(\nn')^qB'\simeq R'/(y_0,y_1,y_2)^qR'
 \simeq\big(A'/(\nn')^q\big)^{g},
\]
and Theorem~\ref{thm:finite} says that no such module exists at an
admissible order.
\end{proof}

\section{Changing the algebra and the parameters}\label{sec:algebra}

Sections~\ref{sec:setup}--\ref{sec:final} give the estimate
\eqref{eq:length} for one surface and one linear Noether
normalization. The two results of this section are purely algebraic
and allow us to move such an estimate. Theorem~\ref{transfer} carries
it across a map of algebras whose kernel and cokernel have finite
length. Proposition~\ref{change} compares two systems of parameters of
the same ring. Section~\ref{sec:higher} combines them to pass from a
surface section to a variety of higher dimension, and from the chosen
sections to an arbitrary system of parameters.

\subsection{A finite-length change of algebra}\label{subsec:transfer-alg}
Let $\Lambda=\Bbbk[[z_1,\dots,z_h]]$ be a power series ring over a
field, with maximal ideal $\nL$, as in Lemma~\ref{lem:monotone}. Write
$\Lambda_t=\Lambda/\nL^t$ and $M_t=M/\nL^tM$. All algebras are
commutative and unital, and we take lengths over $\Lambda$. In this
subsection $B$ and $\bar B$ denote arbitrary module-finite
$\Lambda$-algebras. In Section~\ref{sec:higher} we take $\Lambda=A$,
and $B$ is the completed cone of a surface.

\begin{theorem}[Transfer]\label{transfer}
Let $h\ge2$ and let $\varphi\colon\bar B\to B$ be a map of
module-finite $\Lambda$-algebras. Assume that $\nL^a$ kills both its
kernel and its cokernel, where $a\ge1$ is an integer. Suppose that, for
some integer $Q\ge2$ and some $0<\theta<1$,
\begin{equation}\label{input}
 \ell(W_Q)\le(1-\theta)L_h(Q)\,\nu_\Lambda(W)
 \quad\text{for every finite $B$-module $W$.}
\end{equation}
Choose $g$ generators of $B$ as a $\Lambda$-module. Put
\[
 Q'=Q+2a,\qquad Q''=Q+3a,\qquad
 \theta'=\frac{\theta L_h(Q)}{\bigl(1+2g^2L_h(Q')\bigr)L_h(Q'')} .
\]
Then every finite $\bar B$-module $M$ satisfies
\begin{equation}\label{output}
 \ell(M_t)\le(1-\theta')L_h(t)\,\nu_\Lambda(M)\quad(t\ge Q''),
 \qquad \rk_\Lambda M\le(1-\theta')\nu_\Lambda(M).
\end{equation}
If $\varphi$ is injective, one can take $Q''=Q'$ in these formulas.
\end{theorem}

\begin{proof}
Write $b=\nu_\Lambda(M)$ and $F_j=\Lambda_j^b$. Let $K''$ be the kernel
of a cover $F_{Q''}\twoheadrightarrow M_{Q''}$. It suffices to bound
$\ell(K'')$ from below. The case $b=0$ is immediate. Write
$\su=z_1^a$ and $\sv=z_2^a$.

\smallskip\noindent\emph{Removing the kernel.}
Put $\mathfrak a=\ker\varphi$ and $B_\varphi=\im\varphi\subset B$. Let
$\bar K''\subset F_{Q''}$ be the inverse image of
$\mathfrak aM_{Q''}$. Since $\su\mathfrak a=0$, the module
$\su\bar K''$ lies in $K''$. Put $M_\varphi=M/\mathfrak aM$, a $B_\varphi$-module. The induced
cover
\[
 \pi\colon F_{Q'}\twoheadrightarrow(M_\varphi)_{Q'}
\]
has kernel $K'$ equal to the image of $\bar K''$ in $F_{Q'}$.
Multiplication by $\su$ embeds $F_{Q'}$ into $F_{Q''}$ and identifies
$K'$ with $\su\bar K''$. In particular $\ell(K')\le\ell(K'')$. For the
improved assertion when $\mathfrak a=0$, take $Q''=Q'$ from the outset
and let $\pi$ be the original cover, so that $K'=K''$. The cover of
$(M_\varphi)_{Q'}$ need not be minimal.

\smallskip\noindent\emph{Division on most columns.}
Write $F=F_{Q'}$ and let $\beta_1,\dots,\beta_g$ be the chosen
$\Lambda$-generators of $B$. The inclusions $\su B,\sv B\subset B_\varphi$
give actions of $\su\beta_i$ and $\sv\beta_i$ on $(M_\varphi)_{Q'}$. Lift
their actions along $\pi$ to $\Lambda_{Q'}$-endomorphisms $U_i,V_i$ of
$F$. The image of $\sv U_i-\su V_i$ lies in $K'$. Its kernel on
constant vectors is a subspace $\mathsf H_i\subset\Bbbk^b$ of
codimension at most $\ell(K'')$.

For $w\in\mathsf H_i$ and $0\le j<Q'-a$, taking degree-$j$ parts in the
lifted vectors gives
\[
 \sv\,(U_iw)_j=\su\,(V_iw)_j
\]
as vectors of homogeneous polynomials, since $j+a<Q'$. The two
monomials $\su,\sv$ are coprime. Thus $\su$ divides $(U_iw)_j$ in every
such degree. Choose a complement
$\Bbbk^b=\mathsf H_i\oplus\mathsf H'_i$. For a basis vector $w$ of
$\mathsf H_i$, define
\[
  U'_iw=\frac{1}{\su}\sum_{0\le j<Q'-a}(U_iw)_j .
\]
This division takes place in $\Bbbk[z_1,\dots,z_h]^b$ before reduction
into $F$. Set $U'_i$ equal to zero on $\mathsf H'_i$ and extend
$\Lambda_{Q'}$-linearly using the chosen bases. Then
\[
 \mathsf E_i=U_i-\su U'_i,\qquad
 \mathsf E_i\mathsf H_i\subset\nL^{Q'-a}F,\qquad
 U_i\mathsf H_i\subset\nL^aF .
\]
The last inclusion uses $Q'-a\ge a$. The summand
$\Lambda_{Q'}\mathsf H'_i$ has length at most $\ell(K'')L_h(Q')$. We
claim that
\begin{equation}\label{error}
 \ell(U_j\mathsf E_iF)\le2\,\ell(K'')L_h(Q')\qquad(1\le i,j\le g).
\end{equation}
Indeed, $\mathsf E_iF\subset\nL^{Q'-a}F+\mathsf
E_i(\Lambda_{Q'}\mathsf H'_i)$. The second summand has length at most
$\ell(K'')L_h(Q')$. On the first summand $U_j$ kills
$\nL^{Q'-a}\Lambda_{Q'}\mathsf H_j$, and
$\nL^{Q'-a}\Lambda_{Q'}\mathsf H'_j$ has length at most
$\ell(K'')L_h(Q')$.

\smallskip\noindent\emph{Construction of the $B$-module.}
In $F_B=B\otimes_\Lambda F$ let $F_B^0$ be the $B$-submodule generated
by
\[
 \beta_i\otimes w-1\otimes U'_iw\qquad (w\in F,\ 1\le i\le g).
\]
Then $W=F_B/F_B^0$ is generated over $\Lambda$ by the $b$ classes
$1\otimes e_j$. Define the $\Lambda$-linear map
\[
 \Psi\colon F_B\longrightarrow(M_\varphi)_{Q'},\qquad
 \Psi(\beta\otimes w)=(\su^2\beta)\pi(w).
\]
This makes sense because $\su^2B\subset B_\varphi$. Multiplying the displayed
generators of $F_B^0$ by the $\beta_j$ suffices to span $F_B^0$ over
$\Lambda$. On these elements
\begin{align*}
 \Psi\bigl(\beta_j(\beta_i\otimes w-1\otimes U'_iw)\bigr)
 &=(\su\beta_j)\bigl((\su\beta_i)\pi(w)-\su\pi(U'_iw)\bigr)\\
 &=\pi(U_j\mathsf E_iw).
\end{align*}
Consequently $\ell(\Psi(F_B^0))\le2g^2\ell(K'')L_h(Q')$ by
\eqref{error}.

The induced map $W\to(M_\varphi)_{Q'}/\Psi(F_B^0)$ takes $1\otimes w$ to the
class of $\su^2\pi(w)$. These elements span its image over $\Lambda$,
so the map factors through $W_Q$ because $Q+2a=Q'$. Multiplication by
$\su^2$ identifies $F_Q$ with $\su^2F_{Q'}$. Passing first through
$\pi$ and then through $(M_\varphi)_{Q'}/\Psi(F_B^0)$ loses at most
$\bigl(1+2g^2L_h(Q')\bigr)\ell(K'')$ in length. By \eqref{input},
\[
 bL_h(Q)-\bigl(1+2g^2L_h(Q')\bigr)\ell(K'')
 \ \le\ \ell(W_Q)\ \le\ (1-\theta)L_h(Q)\,\nu_\Lambda(W)
 \ \le\ (1-\theta)L_h(Q)\,b.
\]
Thus $\ell(K'')\ge\theta'L_h(Q'')\,b$. This gives \eqref{output} at
$Q''$, and Lemma~\ref{lem:monotone} gives both remaining assertions.
\end{proof}

\begin{remark}\label{rem:transfer}
Restriction of scalars gives the converse implication for the existence
of a bound of the form \eqref{input}. The base $\Lambda$ stays fixed.
No depth, reducedness or grading assumption on the two algebras is
needed. If $B\ne0$, the order $Q=1$ is impossible in \eqref{input}, as
one sees by taking $W=B$.
\end{remark}

\subsection{Changing the parameters}\label{subsec:parameters}
We now keep the ring fixed and change its regular subring. We compare
the deficits at finite order using only containments of powers of the
second parameter ideal in powers of the first.

Let $(T,\mm_T,\Bbbk)$ be a complete equicharacteristic Noetherian local
ring of dimension $h\ge1$ with coefficient field $\Bbbk$. For a system
of parameters $\mathbf z$ of $T$ put
\[
 A_{\mathbf z}=\Bbbk[[\mathbf z]],\quad
 \nn_{\mathbf z}=(\mathbf z)A_{\mathbf z},\quad
 J_{\mathbf z}=(\mathbf z)T,\quad
 b_{\mathbf z}(M)=\ell_T(M/J_{\mathbf z}M).
\]
The $\Bbbk$-algebra map from the power series ring in $h$ variables to
$T$ that sends the variables to $\mathbf z$ is finite and injective.
Indeed, lifts of a $\Bbbk$-basis modulo $J_{\mathbf z}$
generate by successive approximation and completeness, and a nonzero
kernel would lower the dimension. Thus
$b_{\mathbf z}(M)=\nu_{A_{\mathbf z}}(M)$. For a finite $T$-module $M$
define the \emph{length deficit}
\[
 \Delta_{\mathbf z}(u,M)=L_h(u)\,b_{\mathbf z}(M)-\ell_T(M/J_{\mathbf z}^uM).
\]
This is the length of the kernel after reducing a minimal
$A_{\mathbf z}$-free cover to order $u$. In particular it is
nonnegative. By Lemma~\ref{lem:monotone} and the Koszul resolution of
$\Bbbk$ over $A_{\mathbf z}$, as in Lemma~\ref{lem:defect}(a),
\[
 \Delta_{\mathbf z}(u,M)/L_h(u)\ \nearrow\
 b_{\mathbf z}(M)-\rk_{A_{\mathbf z}}M=\chi_1(\mathbf z;M).
\]
For the completed cone $B$ of a surface and the sections $\mathbf x$
of Section~\ref{sec:intro} we have $A_{\mathbf x}=A$,
$b_{\mathbf x}(M)=b$, and $\Delta_{\mathbf x}(t,M)$ is the length of
the kernel $K_t$ of the reduced cover in Section~\ref{sec:final}.

\begin{proposition}[Change of parameters]\label{change}
Let $\mathbf x,\mathbf y$ be two systems of parameters of $T$. Suppose
$a,a',Q\ge1$ are integers such that
\[
 J_{\mathbf y}^{a}\subset J_{\mathbf x},\qquad
 J_{\mathbf y}^{a'}\subset J_{\mathbf x}^{Q}.
\]
Put $t=a'+ha$ and $C_h=\binom{2h}{h}-1$. For every finite $T$-module
$M$,
\[
 \frac{\Delta_{\mathbf x}(Q,M)}{L_h(Q)}\ \le\ C_h\,\Delta_{\mathbf y}(t,M).
\]
\end{proposition}
\begin{proof}
All finite lengths in this proof equal $\Bbbk$-dimensions. Write
$N_u=M/J_{\mathbf y}^uM$.

\smallskip\noindent\emph{The relations measured by the first homology.}
Let $0\to K\to F\to M\to0$ be a minimal free cover over
$A_{\mathbf x}$, and put $\nn=\nn_{\mathbf x}$. The induced
presentation of $M/J_{\mathbf x}^QM$ has kernel $K+\nn^QF$ in $F$. Both
covers are minimal. By functoriality of
$\Tor_1^{A_{\mathbf x}}(\Bbbk,-)$, the image of
\[
 H_1(\mathbf x;M)\longrightarrow H_1(\mathbf x;M/J_{\mathbf x}^QM)
\]
identifies with the image of
$K/\nn K\to(K+\nn^QF)/\nn(K+\nn^QF)$. Let $K_Q=(K+\nn^QF)/\nn^QF$ be
the image of $K$ in $F/\nn^QF$, as in Section~\ref{sec:final}. The
projection onto $K_Q/\nn K_Q$ maps this image onto the whole quotient,
since $K\to K_Q$ is surjective. Hence its dimension is at least
$\dim_\Bbbk K_Q/\nn K_Q$. Now $K_Q$ is a module over
$A_{\mathbf x}/\nn^Q$, which has length $L_h(Q)$, so
$\ell(K_Q)\le L_h(Q)\dim_\Bbbk K_Q/\nn K_Q$. As
$\ell(K_Q)=\Delta_{\mathbf x}(Q,M)$, the dimension of the image is at
least $\Delta_{\mathbf x}(Q,M)/L_h(Q)$. Since
$J_{\mathbf y}^{a'}\subset J_{\mathbf x}^Q$ and $t\ge a'$, the
homology map factors through
\[
 H_1(\mathbf x;N_t)\longrightarrow H_1(\mathbf x;N_{a'}).
\]
It suffices to bound the rank of this last map by
$C_h\Delta_{\mathbf y}(t,M)$. We do this by adding the powers of
$\mathbf y$ to the Koszul complex of $\mathbf x$ and tracking cycles
through $h$ reductions.

\smallskip\noindent\emph{One reduction in the $\mathbf y$-adic filtration.}
Write $\mathbf y^a=(y_1^a,\ldots,y_h^a)$, numbering each tuple here
from $1$ to $h$. Reduce a fixed minimal $A_{\mathbf y}$-free cover of
$M$ to obtain
\[
 0\longrightarrow K^{\mathbf y}_u\longrightarrow
 F^{\mathbf y}_u=(A_{\mathbf y}/\nn_{\mathbf y}^u)^{b_{\mathbf y}(M)}
 \longrightarrow N_u\longrightarrow0.
\]
Here $\ell(K^{\mathbf y}_t)=\Delta_{\mathbf y}(t,M)$. For $u\le t$,
$K^{\mathbf y}_u$ is the image of $K^{\mathbf y}_t$, so
$\ell(K^{\mathbf y}_u)\le\Delta_{\mathbf y}(t,M)$. For $a<u\le t$ and
$j>0$, the map
$H_j(\mathbf y^a;F^{\mathbf y}_u)\to H_j(\mathbf y^a;F^{\mathbf y}_{u-a})$
is zero. Indeed the differential raises coefficient degree by $a$. In
degrees below $u-a$ a homogeneous cycle lifts to a polynomial cycle,
hence to a boundary since $y_1^a,\ldots,y_h^a$ is a regular sequence in
$\Bbbk[\mathbf y]$. The remaining components disappear on reduction.
By the homology sequence, the map on $N_u$ kills the image from
$H_j(\mathbf y^a;F^{\mathbf y}_u)$ and its rank is bounded by the
dimension of $H_{j-1}(\mathbf y^a;K^{\mathbf y}_u)$, a subquotient of
$(K^{\mathbf y}_u)^{\binom h{j-1}}$. Thus
\[
 \dim_\Bbbk\im\big(H_j(\mathbf y^a;N_u)\to H_j(\mathbf y^a;N_{u-a})\big)
 \le \binom h{j-1}\Delta_{\mathbf y}(t,M) .
\]
This step only uses the $A_{\mathbf y}$-module structures of the
covers.

\smallskip\noindent\emph{The two Koszul complexes.}
On $N_u$ consider the total Koszul complex for
$(\mathbf x,\mathbf y^a)$. In total homological degree $h+1$ write
$\mathcal F_p(u)$ for the subspace of homology represented by cycles of
$\mathbf x$-degree at most $p$. Then $\mathcal F_0(u)=0$ and
$\mathcal F_h(u)$ is the whole homology group. For $a<u\le t$ and
$1\le p\le h$, reduction induces a map
\[
 \mathcal F_p(u)\longrightarrow\mathcal F_p(u-a)/\mathcal F_{p-1}(u-a)
 \quad\text{of rank at most }\binom{h}{p}^{\!2}\Delta_{\mathbf y}(t,M) .
\]
To bound its rank, work on the space $\mathsf Z_{\le p}(u)$ of cycles
of total degree $h+1$ and $\mathbf x$-degree at most $p$. This space
maps onto $\mathcal F_p(u)$. Put $j=h+1-p$. Since the
$\mathbf x$-differential lowers the $\mathbf x$-degree, the component
of $\mathbf x$-degree $p$ of any such cycle is a tuple of $\binom hp$
cycles in degree $j$ of the Koszul complex of $\mathbf y^a$ on $N_u$.
Taking their classes after reduction gives a map
\[
 \mathsf Z_{\le p}(u)\longrightarrow
 H_j(\mathbf y^a;N_{u-a})^{\binom hp}
 \quad\text{of rank at most }
 \binom hp\binom h{j-1}\Delta_{\mathbf y}(t,M)
 =\binom hp^{\!2}\Delta_{\mathbf y}(t,M) .
\]
If these classes vanish, the reduced component of $\mathbf x$-degree
$p$ is a vertical boundary. For $j<h$, take a primitive of bidegree
$(p,j+1)$ with the sign of the vertical differential in the total
complex. Subtracting its total boundary removes the degree-$p$
component and introduces terms only in $\mathbf x$-degree $p-1$. For
$j=h$, the reduced component itself must be zero. Thus the kernel of
the displayed map is contained in the kernel of the map from
$\mathsf Z_{\le p}(u)$ to the filtration quotient. This proves the rank
bound without having to define the top component on total homology.

For $0\le p\le h$, let $\rho_p$ be the rank of the reduction from
$\mathcal F_p(a'+pa)$ to total homology at level $a'$. We have
$\rho_0=0$. For $p\ge1$ put $u=a'+pa$ and let $V$ be the image of
$\mathcal F_p(u)$ in $\mathcal F_p(u-a)$. The preceding bound gives
$\dim_\Bbbk\bigl(V/(V\cap\mathcal F_{p-1}(u-a))\bigr)
\le\binom hp^{\!2}\Delta_{\mathbf y}(t,M)$. The image of the
intersection at level $a'$ has dimension at most $\rho_{p-1}$.
Consequently
\begin{gather*}
 \rho_p\le\rho_{p-1}+\binom hp^{\!2}\Delta_{\mathbf y}(t,M),\\
 \rho_h\le\sum_{p=1}^h\binom hp^{\!2}\Delta_{\mathbf y}(t,M)
 =\left(\binom{2h}{h}-1\right)\Delta_{\mathbf y}(t,M)
 =C_h\Delta_{\mathbf y}(t,M) .
\end{gather*}

Finally, since $J_{\mathbf y}^a\subset J_{\mathbf x}$, fix a matrix
$U$ over $T$ such that $\mathbf y^a=U\mathbf x$ in column notation. A
triangular change of generators replaces $(\mathbf x,\mathbf y^a)$ by
$(\mathbf x,0,\ldots,0)$ compatibly for all $N_u$. The summand of
exterior degree $h$ in the zero entries identifies
$H_1(\mathbf x;N_u)$ with a direct summand of total homology in degree
$h+1$. The rank bound on total homology therefore holds on this summand
as well.
\end{proof}

\begin{remark}[The hypotheses and the order]\label{rem:change}
The proof uses only $y_i^a\in J_{\mathbf x}$ for each $i$ and
$J_{\mathbf y}^{a'}M\subset J_{\mathbf x}^QM$. For $h=1$ the order
$t=a'+a$ cannot be lowered in general. Take
$T=\Bbbk[[\vartheta^2,\vartheta^3]]$, $\mathbf x=\vartheta^2$,
$\mathbf y=\vartheta^3$, $M=T/\vartheta^2T$ and $Q=3$. Then $a=a'=2$
are the least exponents allowed by the hypotheses and $t=4$, while
\[
 \Delta_{\mathbf x}(3,M)/L_1(3)=4/3,\qquad
 \Delta_{\mathbf y}(3,M)=1,\qquad \Delta_{\mathbf y}(4,M)=2 .
\]
Since $C_1=1$, the inequality of Proposition~\ref{change} fails with
$t$ replaced by $3$ and holds for $t=4$.
\end{remark}

\section{Higher-dimensional cones and arbitrary systems of parameters}\label{sec:higher}

We now prove Theorem~\ref{thm:higher}, and with it the uniformity in
Theorem~\ref{thm:nonexist}. Let $X$, $H$, $R_X$, $\mm_X$, $B_X$,
$d=H^n$ and $I(X,H)$ be as in Section~\ref{subsec:higher}. The proof
restricts to a surface section $Y$ of $X$, to which
Theorem~\ref{thm:finite} applies. Cutting $B_X$ by $n-2$ of the
sections need not give the completed cone $B$ of $Y$. It gives a ring
that maps to $B$ with kernel and cokernel of finite length.
Section~\ref{subsec:surfalg} applies Theorem~\ref{transfer} to such
rings. Section~\ref{subsec:tuples} compares the ideals of two linear
Noether normalizations of $B_X$ with the powers of $\mm_X$, and
Section~\ref{subsec:proofE} applies Proposition~\ref{change}.

\subsection{Algebras of a surface}\label{subsec:surfalg}
In this subsection $(Y,H)$, the sections $x_0,x_1,x_2$ and $f$, $\sA$,
$S$, $A$, $\nn$, $R$, $B$ are as in Sections~\ref{sec:intro}
and~\ref{sec:setup}, and $\ell_t=\binom{t+2}{3}$ as in
Section~\ref{sec:final}.

\begin{corollary}[Surface algebras]\label{Dprime}
Suppose $\sigma>d$. Let $\bar R$ be a nonnegatively graded commutative
$S$-algebra, finite as an $S$-module, with
$\widetilde{\bar R}\simeq\sA$ as sheaves of $\OO_{\PP^2}$-algebras. Put
$\bar B=\bar R\otimes_SA$. There exist an integer $\bar Q\ge3$ and a
real number $0<\bar\theta<1$ such that every finite $\bar B$-module $M$
satisfies
\[
 \ell_A(M/\nn^tM)\le(1-\bar\theta)\,\ell_t\,\nu_A(M)\quad(t\ge\bar Q),
 \qquad \rk_AM\le(1-\bar\theta)\nu_A(M).
\]
In addition, for every constant $\eta$ as in Theorem~\ref{thm:main},
\begin{equation}\label{cohsurface}
 \ell_A\HH^2_{\nn}(M)\ \ge\ (\eta/d)\rk_AM .
\end{equation}
Lengths in local cohomology inequalities may be infinite.
\end{corollary}
\begin{proof}
The graded algebra map
\[
 \bar R\longrightarrow\bigoplus_{j\ge0}H^0\bigl(\PP^2,\widetilde{\bar R}(j)\bigr)
 \simeq\bigoplus_{j\ge0}H^0\bigl(\PP^2,\sA(j)\bigr)=R
\]
is an isomorphism after sheafification. Both modules are finite over
$S$, by hypothesis and by Lemma~\ref{lem:proj}(b). Inverting any $x_i$
identifies all graded pieces with the degree-zero piece by
multiplication by powers of $x_i$. Thus the kernel and cokernel are
supported at $S_+$ and have finite length. Flat base change gives a map
$\bar B\to B$ with the same property. Theorem~\ref{transfer}, with
$\Lambda=A$, applied to the estimate of Theorem~\ref{thm:finite} gives
the first two bounds. More precisely, if $Q$ is an order as in
Theorem~\ref{thm:finite} and $\nn^a$ kills the kernel and cokernel, we
may take $\bar Q=Q+3a$, or $\bar Q=Q+2a$ in the injective case.

For the last bound put $M_B=B\otimes_{\bar B}M$. The map $M\to M_B$
becomes an isomorphism away from $\nn$ on $\operatorname{Spec}A$. Hence
its kernel and cokernel have finite length, so
$\HH^j_{\nn}(M)\simeq\HH^j_{\nn}(M_B)$ for $j\ge2$, and
$\rk_AM=\rk_AM_B=d\,\rk_BM_B$. Now apply Corollary~\ref{cor:mcm}(b) to
$M_B$. Here we use that $\nn B$ is primary to the maximal ideal of $B$
and that $A$ and $B$ have the same residue field.
\end{proof}

\begin{example}[The least admissible order]\label{exampleorder}
Suppose $\sigma>d$. The normalized trace of $\sA=f_*\OO_Y$, twisted in
every degree, splits $R=S\oplus R^0$ as graded $S$-modules, with
$R^0_0=0$. For $j\ge1$ define the graded subalgebra
\[
 R^{[j]}=S\oplus R^0_{\ge j},\qquad B^{[j]}=R^{[j]}\otimes_SA .
\]
The inclusion into $R$ has finite-length cokernel, so
Corollary~\ref{Dprime} applies. Let $Q_j$ be the least admissible
order for $B^{[j]}$, that is, the least integer $Q\ge1$ at which
\eqref{input} holds for $B^{[j]}$, with $\Lambda=A$ and some gap
$\theta>0$ independent of the module. The gap may depend on $j$. Note
that $R^{[1]}=R$.

For $1\le t\le2j$, the subspace $S_{\ge t}\oplus R^0_{\ge j}$ is an
ideal of $R^{[j]}$, because the product of two elements of
$R^0_{\ge j}$ has degree at least $2j$. The quotient algebra is
$S/S_+^t$, giving a free module of rank one over $A/\nn^t$ after
completion. Thus $Q_j\ge2j+1$. In particular $Q_1\ge3$ for the full
section ring.

For $j'>j$ we have
$S_+^{j'-j}R^{[j]}\subset R^{[j']}\subset R^{[j]}$. Restricting
scalars and applying the injective case of Theorem~\ref{transfer} to
$B^{[j']}\hookrightarrow B^{[j]}$ give
\[
 Q_j\le Q_{j'}\le Q_j+2(j'-j).
\]
Consequently $Q_j-2j$ is a nonincreasing sequence of positive integers.
It is therefore constant for all sufficiently large $j$, and its limit
is an integer between $1$ and $Q_1-2$.
\end{example}

\subsection{Linear Noether normalizations of the cone}\label{subsec:tuples}
Let $\mathbf x=(x_0,\dots,x_n)$ be sections of $\OO_X(H)$ with no
common zero. Such tuples exist by global generation, since the
incidence variety of tuples vanishing at a point of $X$ has dimension
$\dim\bigl((R_X)_1^{n+1}\bigr)-1$. As in the proof of Lemma~\ref{lem:proj}(a), with $n$ general
hyperplanes in place of two lines, the tuple $\mathbf x$ defines a finite morphism
$f_{\mathbf x}\colon X\to\PP^n$ of degree $H^n=d$. Its image has dimension
$n$, hence equals $\PP^n$, so the $x_i$ are algebraically independent
and $S_{\mathbf x}=\CC[x_0,\dots,x_n]$ is a polynomial ring. As in the
proof of Lemma~\ref{lem:proj}(b), $R_X$ is finite of rank $d$ over
$S_{\mathbf x}$, $B_X=R_X\otimes_{S_{\mathbf x}}A_{\mathbf x}$, and
$\rk_{A_{\mathbf x}}B_X=d$. As in the proof of
Lemma~\ref{lem:proj}(c), the ring $B_X$ is a complete normal local
domain; it is regular outside its closed point. Indeed, the complement of the
vertex in $\operatorname{Spec}R_X$ is the complement of the zero section
in the total space of $\OO_X(-H)$, which is smooth, and regularity of
the punctured spectrum passes to the completion of the excellent local
ring $(R_X)_{\mm_X}$, since its formal fibres are regular and every
nonmaximal prime of $B_X$ contracts to a nonmaximal prime (compare
\cite[Proposition~6.3]{PaperI}). We write $h=n+1$ for the dimension of $B_X$
and use the notation of Section~\ref{subsec:parameters} for $T=B_X$,
so that $J_{\mathbf x}=(\mathbf x)B_X$ and
$b_{\mathbf x}(M)=\nu_{A_{\mathbf x}}(M)$.

\begin{lemma}\label{lem:sandwich}
For every tuple $\mathbf x$ of $n+1$ sections of $\OO_X(H)$ with no
common zero, the following relations hold in $B_X$:
\begin{equation}\label{sandwich}
 \mm_X^d=J_{\mathbf x}\mm_X^{d-1},\qquad
 \mm_X^{t+d-1}\subset J_{\mathbf x}^t\quad (t\ge1).
\end{equation}
\end{lemma}
\begin{proof}
We first work in $R_X$, which need not be generated in degree one. The
ring $R_X$ is a domain, finite of rank $d$ over $S_{\mathbf x}$, so
$\Frac R_X$ has degree $d$ over $\Frac S_{\mathbf x}$. The field trace
from $\Frac R_X$ to $\Frac S_{\mathbf x}$ maps $R_X$ into
$S_{\mathbf x}$ by integrality and the normality of $S_{\mathbf x}$.
For $u\in\CC^*$ let $\mathsf s_u$ denote dilation, acting by $u^j$ on
$(R_X)_j$. It extends to $\Frac R_X$ and preserves
$\Frac S_{\mathbf x}$, because the $x_i$ lie in $(R_X)_1$. If
$\mathsf e$ is a basis of the field extension, the matrix of
multiplication by $\mathsf s_u(a)$ in the basis
$\mathsf s_u(\mathsf e)$ is obtained by applying $\mathsf s_u$ to the
entries of the matrix of multiplication by $a$ in the basis
$\mathsf e$. Thus $\Tr\mathsf s_u=\mathsf s_u\Tr$. For $a\in(R_X)_j$
the element $\Tr(a)\in S_{\mathbf x}$ is multiplied by $u^j$ under
every dilation, hence is homogeneous of degree $j$.

Take any $a\in(R_X)_+$. Every homogeneous component of $a^i$ has degree
at least $i$, even when $a$ is inhomogeneous. Hence
$\Tr(a^i)\in(S_{\mathbf x})_{\ge i}=(S_{\mathbf x})_+^i$, where the
last equality uses the standard grading of $S_{\mathbf x}$. Write the
characteristic polynomial of multiplication by $a$ on $\Frac R_X$ over
$\Frac S_{\mathbf x}$ as $\sum_{i=0}^d\mathsf c_i\mathsf z^{d-i}$ with
$\mathsf c_0=1$. Newton's identities
\[
 i\,\mathsf c_i=-\sum_{j=1}^i\mathsf c_{i-j}\Tr(a^j)
 \qquad(1\le i\le d)
\]
give $\mathsf c_i\in(S_{\mathbf x})_+^i$ by induction in characteristic
zero. Thus
$\mathsf c_ia^{d-i}\in(\mathbf x)^i(R_X)_+^{d-i}\subset(\mathbf x)(R_X)_+^{d-1}$
for $1\le i\le d$, and Cayley--Hamilton gives
$a^d\in(\mathbf x)(R_X)_+^{d-1}$. For $a_1,\ldots,a_d\in(R_X)_+$,
polarization gives
\[
 d!\,a_1\cdots a_d=
 \sum_{E\subset\{1,\ldots,d\}}(-1)^{d-|E|}
 \Bigl(\sum_{i\in E}a_i\Bigr)^d .
\]
It follows that $(R_X)_+^d=(\mathbf x)(R_X)_+^{d-1}$. Extending this
equality to $B_X$ and iterating gives
$\mm_X^{t+d-1}=J_{\mathbf x}^t\mm_X^{d-1}$, proving \eqref{sandwich}.
\end{proof}

Lemma~\ref{lem:sandwich} does not use the hypothesis $I(X,H)>0$.

\subsection{Proof of Theorems~\ref{thm:higher} and~\ref{thm:nonexist}}\label{subsec:proofE}
\begin{proof}[Proof of Theorem~\ref{thm:higher}(a)]
We write $\mathbf y$ for the tuple of the statement, and first fix,
once and for all, a \emph{reference tuple} $\mathbf x$ as in
Section~\ref{subsec:tuples}.

\smallskip\noindent\emph{The reference tuple and a surface section.}
The sections $x_0,\ldots,x_n$ are linearly independent
(Section~\ref{subsec:tuples}). After a change of basis in their span,
the sections $x_3,\ldots,x_n$ cut out a smooth connected surface $Y$.
Indeed, the restricted linear systems remain base point free, so
Bertini gives successive smooth sections. Each is connected by
ampleness and Kodaira vanishing, applied by duality to the ideal
sequence of that divisor. We call $l_i=x_{2+i}$, $1\le i\le n-2$, the
\emph{cuts}. The change of basis
preserves $A_{\mathbf x}$, its maximal ideal and the Koszul complex up
to isomorphism. Let $\mathfrak p=(x_3,\ldots,x_n)$, a prime ideal of
$S_{\mathbf x}$ and of $A_{\mathbf x}$. The surface $Y$ is the
scheme-theoretic inverse image of the corresponding plane $\Pi$. With
the restriction of $H$ and the sections $x_0,x_1,x_2$ it is a polarized
surface as in Section~\ref{sec:intro}, and we use for it the notation
of Sections~\ref{sec:setup}--\ref{sec:final}. Thus
$f=f_{\mathbf x}|_Y$, $S=S_{\mathbf x}/\mathfrak p$,
$A=A_{\mathbf x}/\mathfrak p$, and $R$, $B$ are the section ring of
$(Y,H|_Y)$ and its completed cone.

The normal bundle of $Y$ is $\OO_Y(H)^{\oplus(n-2)}$, so
\[
 3\sigma(Y)=K_Y^2-2c_2(Y)
 =(K_X^2-2c_2(X))\cdot H^{n-2}-(n-2)d.
\]
Thus $\sigma(Y)-d=I(X,H)/3>0$. Moreover, the projection formula
identifies $\widetilde{R_X}$ with $(f_{\mathbf x})_*\OO_X$ as an
algebra on $\PP^n$. For $\bar R=R_X/\mathfrak pR_X$ affine base change
gives
\[
 \widetilde{\bar R}=\bigl((f_{\mathbf x})_*\OO_X\bigr)|_\Pi=f_*\OO_Y,\qquad
 \bar B=\bar R\otimes_SA=B_X/\mathfrak pB_X .
\]
This verifies all hypotheses of Corollary~\ref{Dprime}. For $n=2$ there
are no cuts: $\mathfrak p=0$, $Y=X$, $\bar R=R$ and $\bar B=B$.

For a finite $B_X$-module $M$ put $\bar M=M/\mathfrak pM$. Reduction
modulo the maximal ideals and localization at the prime $\mathfrak p$
of $A_{\mathbf x}$, with residue field $\Bbbk(\mathfrak p)$, give
\begin{equation}\label{comparison}
 \nu_A(\bar M)=\nu_{A_{\mathbf x}}(M)=:b,\qquad
 \rk_A\bar M=\dim_{\Bbbk(\mathfrak p)}\bigl(M\otimes_{A_{\mathbf x}}\Bbbk(\mathfrak p)\bigr)
 =\nu_{(A_{\mathbf x})_{\mathfrak p}}(M_{\mathfrak p})\ge\rk_{A_{\mathbf x}}M .
\end{equation}
Let $\bar Q$ and $\bar\theta$ be the order and the gap of
Corollary~\ref{Dprime} for this $\bar B$. Take a minimal
$A_{\mathbf x}$-free cover of $M$ and truncate it at order $\bar Q$. By
right exactness, the reduction of the truncated kernel modulo
$\mathfrak p$ maps \emph{onto} the kernel of the corresponding cover of
$\bar M/\nn^{\bar Q}\bar M$. Hence
\[
 \Delta_{\mathbf x}(\bar Q,M)\ \ge\ b\,\ell_{\bar Q}-\ell_A(\bar M/\nn^{\bar Q}\bar M)
 \ \ge\ \bar\theta\,b\,\ell_{\bar Q}.
\]
Thus we have a bound at this one tuple,
\begin{equation}\label{eq:reference}
 \Delta_{\mathbf x}(\bar Q,M)\ \ge\ \theta_{\mathrm{ref}}\,L_h(\bar Q)\,b_{\mathbf x}(M),
 \qquad \theta_{\mathrm{ref}}=\bar\theta\,\ell_{\bar Q}/L_h(\bar Q)>0 .
\end{equation}

\smallskip\noindent\emph{Uniformity.}
Let $\mathbf y$ be an arbitrary system of parameters of $B_X$. Since
$J_{\mathbf y}\subset\mm_X$, Lemma~\ref{lem:sandwich} for the
reference tuple gives $J_{\mathbf y}^d\subset J_{\mathbf x}$ and
$J_{\mathbf y}^{\bar Q+d-1}\subset J_{\mathbf x}^{\bar Q}$.
Proposition~\ref{change}, with $Q=\bar Q$ and the exponents $a=d$ and
$a'=\bar Q+d-1$, and \eqref{eq:reference} yield
\begin{equation}\label{eq:uniform}
 C_h\,\Delta_{\mathbf y}(Q_X,M)\ \ge\ \theta_{\mathrm{ref}}\,b_{\mathbf x}(M),
 \qquad Q_X=\bar Q+(h+1)d-1 .
\end{equation}
Up to this point we have used only $J_{\mathbf y}\subset\mm_X$ to
obtain the two containments. Now let $\mathbf y$ be the tuple of the
statement, that is, $n+1$ sections of $\OO_X(H)$ with no common zero.
Then Lemma~\ref{lem:sandwich} for $\mathbf y$ also gives
$J_{\mathbf x}^d\subset J_{\mathbf y}$. Since $M/J_{\mathbf y}M$ is a
quotient of $M/J_{\mathbf x}^dM$, whose length is at most
$L_h(d)b_{\mathbf x}(M)$, we get
$b_{\mathbf y}(M)\le L_h(d)b_{\mathbf x}(M)$ and
\[
 \Delta_{\mathbf y}(Q_X,M)\ \ge\ \frac{\theta_{\mathrm{ref}}}{C_hL_h(d)}\,b_{\mathbf y}(M).
\]
Lemma~\ref{lem:monotone} gives \eqref{eq:hd-length} for this tuple at
all $t\ge Q_X$, and \eqref{eq:hd-gap} by taking the limit, since
$\rk_{A_{\mathbf y}}M=d\,\rk_{B_X}M$. We may take
\[
 \theta_X=\frac{\theta_{\mathrm{ref}}}{C_hL_h(d)L_h(Q_X)}.
\]
The constants $Q_X$ and $\theta_X$ are determined by the estimates for
the one chosen reference projection and surface section. They are
independent of the tuple of the statement and of $M$. These formulas do
not bound the order in terms of the degree alone
(Section~\ref{sec:power} and Theorem~\ref{thm:power}). Finally, a
nonzero free module as in the statement would attain the full length,
contradicting \eqref{eq:hd-length}.
\end{proof}

\begin{remark}[The kernel of $\bar B\to B$]\label{rem:kernel}
For the reference tuple of the preceding proof, the map
$\bar B=B_X/\mathfrak pB_X\to B$ constructed in the proof of
Corollary~\ref{Dprime} need not be an isomorphism, and for $n\ge4$ it need not be injective, so that the
general case of Theorem~\ref{transfer} is needed. This already happens
for the products of Section~\ref{products}: $X=Z\times\PP^{n-2}$ with
$H=H_Z\boxtimes\OO(1)$, where $Z$ is a smooth connected projective
surface, $H_Z$ is ample and globally generated, $n\ge3$ and
$I(X,H)>0$, that is, $\sigma(Z)>(n-1)^2H_Z^2$. There the quotient of
$R_X$ by the first cut is already a proper subring of the section ring
of the divisor that this cut defines. Indeed,
Lemma~\ref{lem:surface}, applied on the polarized surface $(Z,H_Z)$ to
$W=\OO_Z$ with $w=1$, gives $H^1(Z,tH_Z)\ne0$ for some $t$, necessarily
nonnegative by duality and Kodaira vanishing. By K\"unneth and Serre
vanishing there is a largest $t$ with $H^1(X,tH)\ne0$. Let $X_i$ be the
smooth section of $X$ defined by the cuts $l_1,\ldots,l_i$. By \cite[Lemma~6.4]{PaperI}, the injection of
$R_X/l_1R_X$ into the section ring of $(X_1,H|_{X_1})$ has
finite-length cokernel $\mathsf G$. Its degree-$(t+1)$ piece is the
kernel of multiplication by $l_1$ on $H^1(X,tH)$ and is nonzero. Since
the full section ring of $X_1$ has depth at least two at the vertex,
the depth lemma gives depth one for the first quotient.

When $n=3$ the first cut is the only one, so the injective case of
Theorem~\ref{transfer} applies. For $n\ge4$, tensor the short exact
sequence with $S_{\mathbf x}/(l_2)$. Regularity of $l_2$ on the full
section ring of $X_1$ identifies the kernel after the next cut with
$(0:_{\mathsf G}l_2)(-1)$. This is nonzero because $\mathsf G$ is
nonzero of finite length and $l_2$ acts nilpotently on it. The
finite-length torsion remains nonzero after each subsequent cut.
Indeed, if $R_X^{(i)}=R_X/(l_1,\dots,l_i)R_X$ and
$\mathsf T_i=\HH^0_{(S_{\mathbf x})_+}(R_X^{(i)})$, then
$R_X^{(i)}/\mathsf T_i$ embeds in the full section ring of $X_i$ by
sheafification, as in the proof of Corollary~\ref{Dprime}. Hence
$l_{i+1}$ is regular on $R_X^{(i)}/\mathsf T_i$, and
$\mathsf T_i/l_{i+1}\mathsf T_i$ injects into $\mathsf T_{i+1}$. A
nonzero $\mathsf T_i$ has nonzero quotient by graded Nakayama. Thus the
final algebra $\bar R=R_X^{(n-2)}$ has depth zero and a nonzero nilpotent
ideal, since its finite-length torsion lies in positive degrees.
\end{remark}

\begin{remark}[The lower limit on the order]\label{rem:ordertwo}
Even without the signature hypothesis, no linear Noether normalization
$A_{\mathbf x}\subset B_X$ admits a positive gap at order two. A linear
retraction $(R_X)_1\to(S_{\mathbf x})_1$ extends by the identity on
constants and zero in degrees at least two to an
$S_{\mathbf x}$-algebra map
$R_X\to S_{\mathbf x}/(S_{\mathbf x})_+^2$. After completion this gives
$A_{\mathbf x}/\nn_{\mathbf x}^2$ itself as a $B_X$-module. For
surfaces this recovers the case $j=1$ of Example~\ref{exampleorder}.
\end{remark}

\begin{corollary}[All systems of parameters]\label{allsop}
Assume $I(X,H)>0$. The integer $Q_X$ of Theorem~\ref{thm:higher}(a) can
be chosen so that, in addition, there exists $\varepsilon_X>0$,
independent of $\mathbf y$ and of the module, with the following
property. Let $T=B_X$ or $T=(R_X)_{\mm_X}$ and put $h=n+1$. For every
system of parameters $\mathbf y$ of $T$, with
$J_{\mathbf y}=(\mathbf y)T$, and every finite $T$-module $M$,
\[
 \chi_1(\mathbf y;M)\ \ge\
 \ell_T(M/J_{\mathbf y}M)-\frac{\ell_T(M/J_{\mathbf y}^tM)}{L_h(t)}
 \ \ge\ \varepsilon_X\,\nu_T(M)\qquad(t\ge Q_X).
\]
The same inequalities hold for every finite graded $R_X$-module $M$ and
every homogeneous system of parameters $\mathbf y$ of $R_X$, with
$\nu_{R_X}(M)$ the minimal number of homogeneous generators and lengths
replaced by complex dimensions. For $T=B_X$ and $t\ge Q_X$ no nonzero
finite $T/J_{\mathbf y}^t$-module is free over
$A_{\mathbf y}/\nn_{\mathbf y}^t$.
\end{corollary}
\begin{proof}
Take $Q_X=\bar Q+(n+2)d-1$ as in the proof of
Theorem~\ref{thm:higher}(a). For an arbitrary system of parameters
$\mathbf y$ of $B_X$, \eqref{eq:uniform} gives
$C_h\Delta_{\mathbf y}(Q_X,M)\ge\theta_{\mathrm{ref}}b_{\mathbf x}(M)
\ge\theta_{\mathrm{ref}}\nu_{B_X}(M)$. By monotonicity and the limit
formula for the deficit,
$\varepsilon_X=\theta_{\mathrm{ref}}/(C_hL_h(Q_X))$ works. A nonzero
finite $T/J_{\mathbf y}^t$-module that is free over
$A_{\mathbf y}/\nn_{\mathbf y}^t$ would have zero deficit at order $t$.
Completion preserves generator counts, the lengths
of the quotients $M/J_{\mathbf y}^tM$ and the lengths of Koszul
homology for parameters from $(R_X)_{\mm_X}$, so it gives the same
bounds over $(R_X)_{\mm_X}$. For graded modules localize at $(R_X)_+$.
Graded Nakayama gives the same generator count, and the quotients and
Koszul homology have finite length supported at $(R_X)_+$, so total
complex dimensions give the local lengths.
\end{proof}

\begin{proof}[Proof of Theorem~\ref{thm:higher}(b) and of
Theorem~\ref{thm:nonexist}]
Corollary~\ref{allsop} gives the inequality of
Theorem~\ref{thm:higher}(b). Hence
$\chi_1(\mathbf y;M_j)\ge\varepsilon_X\nu_T(M_j)$ for every sequence of
nonzero finite $T$-modules $M_j$ and every system of parameters
$\mathbf y$, so $T$ admits no weakly lim Cohen--Macaulay sequence. This
argument does not use the parameter independence of the weak condition.
As in the proof of Corollary~\ref{cor:mcm}(a), the same bound excludes
ordinary sequences and nonzero finite maximal Cohen--Macaulay modules.
In particular the closed point of $B_X$ is singular,
since otherwise $B_X$ itself would be maximal Cohen--Macaulay.

For $n=2$ we have $X=Y$, $R_X=R$ and $B_X=B$. In this case the
inequality of Theorem~\ref{thm:higher}(b) and the graded assertion of
Corollary~\ref{allsop} are Theorem~\ref{thm:nonexist}, with
$\varepsilon=\varepsilon_X$.
\end{proof}

\begin{remark}[Why the normalization matters]\label{rem:normalization}
Since
$b_{\mathbf y}(M)\le\ell(B_X/J_{\mathbf y})\,\nu_{B_X}(M)$, for each
fixed $\mathbf y$ the relative gap
$\varepsilon_X/\ell(B_X/J_{\mathbf y})$ works as well. There is no
common positive lower bound for $\chi_1(\mathbf y;M)/b_{\mathbf y}(M)$
over unrestricted $\mathbf y$. Take $M=B_X$ and
$\mathbf y=(x_0^j,\ldots,x_n^j)$, for a tuple $\mathbf x$ as in
Section~\ref{subsec:tuples} and $j\ge1$. Then
$\rk_{A_{\mathbf y}}B_X=dj^h$. Choose
$A_{\mathbf x}^d\hookrightarrow B_X$ with torsion cokernel $U$. Since
$\nn_{\mathbf x}^{hj}\subset(x_0^j,\ldots,x_n^j)A_{\mathbf x}$,
reduction gives
\[
 dj^h\le b_{\mathbf y}(B_X)\le dj^h+\ell(U/\nn_{\mathbf x}^{hj}U)=dj^h+O(j^{h-1}).
\]
Thus $\chi_1(\mathbf y;B_X)=b_{\mathbf y}(B_X)-dj^h=O(j^{h-1})$ and
$\chi_1(\mathbf y;B_X)/b_{\mathbf y}(B_X)=O(1/j)$.
\end{remark}

\section{Local cohomology and maximal Cohen--Macaulay modules in higher dimension}\label{coh}

Corollary~\ref{cor:mcm}(b) bounds the second local cohomology of every
finite module over the completed cone of a surface. In higher dimension
the same argument, applied after the cuts, bounds from below a weighted
sum of the lengths of the intermediate local cohomology modules.

\begin{theorem}\label{weighted}
Assume $I(X,H)>0$. Fix a reference tuple $\mathbf x$, a smooth surface
section $Y$ and the induced projection $f$ as in the first step of the
proof of Theorem~\ref{thm:higher}(a). For every finite $B_X$-module
$M$,
\begin{equation}\label{weightedestimate}
 \sum_{j=0}^{n-2}\binom{n-2}{j}\ell\HH^{2+j}_{\mm_X}(M)
 \ \ge\ \gamma\,\rk_{B_X}M ,
\end{equation}
where $\gamma$ can be taken to be the maximum of a constant $\eta$ as
in Theorem~\ref{thm:main} for this $Y$ and $f$ and the constants
\[
 c_q=\begin{cases}
 q(\sigma_{X,H}-q^2d)/8 & \lambda_{X,H}<5q,\\
 q((\sigma_{X,H}-q^2d)/8-2)&\lambda_{X,H}=5q
 \end{cases}
\]
over all integers $q\ge1$ satisfying \cite[(38)]{PaperI}. If there are
none, take $\gamma=\eta$. No finiteness hypothesis on
$\HH^1_{\mm_X}(M)$ is required.
\end{theorem}

For $n=2$ the left side is $\ell\HH^2_\mm(M)$, and the statement
combines Corollary~\ref{cor:mcm}(b) with \cite[Theorem~1.2]{PaperI}.

\begin{proof}
If any term on the left has infinite length there is nothing to prove.
Otherwise let $h=n+1$. Local duality over $A_{\mathbf x}$ implies that
$\Ext^i_{A_{\mathbf x}}(M,A_{\mathbf x})$ has finite length for
$1\le i\le h-2$. At any prime of height at most $h-2$ the localization
of $M$ is free over the localized regular ring. Indeed, positive
projective dimension $i$ there would be at most the height and would
give nonzero $\Ext^i$ by a minimal free resolution.

For the cuts $l_i=x_{2+i}$ put $M^{(i)}=M/(l_1,\dots,l_i)M$, with
$M^{(0)}=M$. For
$i<n-2$ the kernel $K^{(i)}=0:_{M^{(i)}}l_{i+1}$ has dimension at most
one. To see this, localize at a prime of height at most $h-2$. Either
one of the first $i+1$ coordinates being cut is a unit, or these
coordinates form a regular sequence on the localized free module
whenever it is nonzero. In every case $K^{(i)}$ vanishes at the prime
in question. Thus for $j\ge2$ the quotient by $K^{(i)}$ preserves
$\HH^j_{\mm_X}$, and the exact sequence
\[
 0\longrightarrow M^{(i)}/K^{(i)}\xrightarrow{\,l_{i+1}\,} M^{(i)}
 \longrightarrow M^{(i+1)}\longrightarrow0
\]
gives
$\ell\HH^j_{\mm_X}(M^{(i+1)})\le\ell\HH^j_{\mm_X}(M^{(i)})+\ell\HH^{j+1}_{\mm_X}(M^{(i)})$.
Iteration from degree two bounds $\ell\HH^2_{\nn}(\bar M)$, for
$\bar M=M^{(n-2)}=M/\mathfrak pM$, above by the left side of
\eqref{weightedestimate}. Here $\mm_X$ and $\nn_{\mathbf x}B_X$ have the
same radical, and $\nn_{\mathbf x}$ acts on $\bar M$ through $\nn$, so
these ideals define the same local cohomology of $\bar M$, with the
same lengths because all residue fields are $\CC$.

For the lower bound, adjunction gives $K_Y\cdot H/d=\lambda_{X,H}$, so
that $\lambda=\lambda_{X,H}$ for the surface section. For
$\bar M_B=B\otimes_{\bar B}\bar M$, each of the constants $c_q$ gives
$\ell\HH^2_{\nn}(\bar M_B)\ge c_q\,\rk_B\bar M_B$ by
\cite[Theorem~1.2]{PaperI}, which permits infinite length. The proof of
\eqref{cohsurface} therefore also works with $\gamma$ in place of
$\eta$. Now apply \eqref{comparison} and
$\rk_{A_{\mathbf x}}M=d\,\rk_{B_X}M$.
\end{proof}

\begin{remark}[Ordinary lim sequences]\label{rem:ordinary-hd}
For modules with finite lower local cohomology,
\eqref{weightedestimate} also follows from \cite[Proposition~6.5 and
Theorem~1.2]{PaperI} and Corollary~\ref{cor:mcm}(b). In
\cite[Theorem~6.6(b)]{PaperI} one may replace $c_q$ by $\gamma$ under
$I(X,H)>0$. Indeed, fix any system of parameters $\mathbf y$ of $B_X$
and put
\[
 C_{\mathbf y}=(n+1)\bigl(1+\beta_{\mathbf y}\bigr)^n
 \binom{n-2}{\lfloor(n-2)/2\rfloor}\sum_{j=2}^n\ell\HH^j_{\mm_X}(B_X),
 \qquad
 \beta_{\mathbf y}=\sum_{i\ge0}\dim_\CC\Tor_i^{A_{\mathbf y}}(\CC,B_X).
\]
Write $\ell^{\max}_{\mathbf y}(M)=\max_{i\ge1}\ell H_i(\mathbf y;M)$.
Applying \eqref{weightedestimate} to the replacement module of
\cite[Proposition~6.2]{PaperI} and using \cite[(33)]{PaperI} gives
\[
 \gamma\,\rk_{B_X}M\le C_{\mathbf y}\,\ell^{\max}_{\mathbf y}(M) .
\]
The rank of the second syzygy over $A_{\mathbf y}$ is nonnegative, so
$\nu_{B_X}(M)\le\nu_{A_{\mathbf y}}(M)\le e_{\mathbf y}(B_X)\rk_{B_X}M+\ell^{\max}_{\mathbf y}(M)$,
where $e_{\mathbf y}(B_X)=\rk_{A_{\mathbf y}}B_X$. Together these imply
\[
 \ell^{\max}_{\mathbf y}(M)\ge
 \frac{\gamma}{C_{\mathbf y}\,e_{\mathbf y}(B_X)+\gamma}\,\nu_{B_X}(M).
\]
This explicit bound involves a maximum of lengths. The alternating sum
in \eqref{eq:hd-gap} needs its own argument.
\end{remark}

\begin{remark}[Maximal Cohen--Macaulay modules]\label{rem:mcm-hd}
The nonexistence of maximal Cohen--Macaulay modules in
Theorem~\ref{thm:higher} can also be deduced from
Theorem~\ref{thm:exact}, as for surfaces in
Corollary~\ref{cor:mcm}(a). Assume $I(X,H)>0$ and keep $\mathbf x$,
$\mathfrak p$, $Y$, $A$ and $\bar B$ as in the first step of the proof
of Theorem~\ref{thm:higher}(a). If $0\ne M$ is a maximal
Cohen--Macaulay $B_X$-module, then $M$ is free over $A_{\mathbf x}$ by
Auslander--Buchsbaum, so $\bar M=M/\mathfrak pM$ is free over $A$. The
finite-length kernel of the map $\varphi\colon\bar B\to B$ kills
$\bar M$ by positive depth. Write $B_\varphi$ for the image of
$\varphi$, a local quotient of $\bar B$. Evaluation at
$1$ yields $\Hom_{B_\varphi}(B,\bar M)\simeq\bar M$, since
$\Hom_{B_\varphi}(B/B_\varphi,\bar M)$ and
$\Ext^1_{B_\varphi}(B/B_\varphi,\bar M)$ vanish by
depth. Transporting the action $(b\psi)(b')=\psi(bb')$ through this
isomorphism gives $\bar M$ a compatible $B$-action. The parameters
$x_0,x_1,x_2$ are regular on $\bar M$, and $(x_0,x_1,x_2)B$ is primary
to the maximal ideal of $B$. Thus $\bar M$ is a nonzero maximal
Cohen--Macaulay $B$-module, contradicting Theorem~\ref{thm:exact}. Of
the surface theory, this argument uses only
Sections~\ref{sec:setup}--\ref{sec:exact}.
\end{remark}

\section{Products with projective spaces and the range of the result}\label{products}

We return to the surfaces of Section~\ref{sec:mixed} and take their
products with projective spaces. In this section $m$ again denotes the
exponent of a Kummer cover and $n$ the dimension of $X$; the letter
$\mu$ stands for the integer $n-1$, not for a slope.

Let $Z$ be a smooth connected complex projective surface with $H_Z$
ample and globally generated. On $X=Z\times\PP^{n-2}$ take
$H=H_Z\boxtimes\OO(1)$ in line bundle notation. Put $d_Z=H_Z^2$ and
$\lambda_Z=K_Z\cdot H_Z/d_Z$. By \cite[Corollary~6.7 and (40)]{PaperI},
\[
 d=\binom n2 d_Z,\quad
 \sigma_{X,H}=\sigma(Z)-\binom{n-1}2d_Z,\quad
 \lambda_{X,H}=\frac{2\lambda_Z+n-2}{n}.
\]
Thus $I(X,H)>0$ is precisely $\sigma(Z)>(n-1)^2d_Z$.

For the three families of Section~\ref{subsec:standard}, with their
standard polarizations $H_m$, this condition reads as in the second
column below. The other columns give the first exponent $m$ at which it
holds; these are the first numbers in the pairs of
\cite[Table~5]{An3}. From these exponents on, Theorem~\ref{thm:higher}
excludes weakly lim Cohen--Macaulay sequences on the completed cones
over $Y_m\times\PP^{n-2}$. The column $n=2$ repeats the last column of
the table in Section~\ref{subsec:standard}.
\[
\begin{array}{llccccc}
 \toprule
 \text{Arrangement}&\text{Condition}&n=2&3&4&5&6\\
 \midrule
 \text{Hesse}&3m^2-11>7(n-1)^2&3&4&5&7&8\\
 \text{Dual Hesse}&2m^2-13>24(n-1)^2&5&8&11&15&18\\
 \text{Complete quadrangle}&m^2-10>15(n-1)^2&6&9&13&16&20\\
 \bottomrule
\end{array}
\]
This supplies complete normal local domains with residue field $\CC$,
isolated singularities and no weakly lim Cohen--Macaulay sequences in
every dimension $n+1\ge3$.

\begin{corollary}[The first Hesse exponent]\label{firsthesse}
For every $n\ge3$, put $\mu=n-1$ and
\[
 m_n=\left\lfloor\sqrt{(7\mu^2+11)/3}\right\rfloor+1 .
\]
The product of the standard Hesse surface of exponent $m_n$ with
$\PP^{n-2}$ satisfies the hypothesis of Theorem~\ref{thm:higher}. It
lies outside both \cite[(38)]{PaperI} and the small Cohen--Macaulay
criterion of \cite[Corollary~10.9]{An3}.
\end{corollary}
\begin{proof}
By construction $3m_n^2-11>7\mu^2$. Also $m_n\le\lceil5\mu/3\rceil$,
since $4\mu^2/3>11$ for $\mu\ge3$ and for $\mu=2$ (that is, $n=3$) we
have $m_n=4$. Hence
\[
 3m_n^2-11\le (25\mu^2+20\mu -29)/3<7\mu(3\mu+1)/2 ,
\]
where the last inequality follows from $13\mu^2-19\mu+58>0$. Thus
$d<\sigma_{X,H}<2d$, excluding the small Cohen--Macaulay criterion
$\sigma(Z)>\mu(3\mu+1)d_Z/2$ of \cite[Corollary~10.9]{An3} and every
$q\ge2$ in \cite[(38)]{PaperI}.
The slope $\lambda_{X,H}$ is greater than five precisely when
$36m_n>28\mu+84$, by $\lambda_Z=(18m_n-21)/7$; see the table in
Section~\ref{subsec:standard}. For $\mu\ge4$ use $m_n>3\mu/2$, and for
$\mu=2,3$ use $m_n=4,5$, respectively. This also excludes $q=1$.
\end{proof}

For instance $n=3$ gives a four-dimensional cone with
$d=21\cdot4^9$, $\sigma_{X,H}=30\cdot4^9$, $I(X,H)=27\cdot4^9$ and
$\lambda_{X,H}=109/21$.

\begin{example}[Approaching the boundary in every fixed dimension]\label{boundary}
Fix $n\ge3$ and put $\mu=n-1$. Take the complete quadrangle surface
$Z=Y_m$ with the classes $P_m,E_m$ of Lemma~\ref{lem:quadrangle}. For
sufficiently large $m$ put
\[
 b_m=\left\lfloor\frac{m^2-11-3\mu^2}{12\mu^2}\right\rfloor,\qquad
 H_Z=P_m+b_m(2P_m-E_m).
\]
Here $b_m\ge1$, so $H_Z$ is very ample by
Lemma~\ref{lem:quadrangle}(b). The intersection numbers of
Lemma~\ref{lem:quadrangle}(c) and~(d) give
\[
 d_Z=(4b_m+1)m^3,\quad
 \sigma(Y_m)=\frac{m^2-10}{3}m^3,\quad
 \lambda_Z=(m-2)\frac{2b_m+3}{4b_m+1}.
\]
Setting $\xi_m=m^2-10-3\mu^2(4b_m+1)$ gives $1\le\xi_m\le12\mu^2$.
Consequently
\[
 \frac{\sigma_{X,H}}d=1+\frac{\xi_m}{3\binom n2(4b_m+1)}
   \longrightarrow 1^+,\qquad
 \lambda_{X,H}\sim m/n\longrightarrow\infty .
\]
Eventually only $q=1$ could satisfy the signature inequality of
\cite[(38)]{PaperI}, and its slope condition fails. Also
$\sigma(Y_m)/d_Z\to\mu^2$ from above, whereas the small
Cohen--Macaulay criterion of \cite[Corollary~10.9]{An3} requires a
ratio greater than $\mu^2+\binom n2=\mu(3\mu+1)/2$. This gives an infinite family outside both criteria
for each such $n$. For $\mu=1$, that is, on the surface itself, the
same formulas give for $m\ge11$ the divisors $H'_m$ and the numbers
$b_m$, $\xi_m$ of Remark~\ref{rem:gaps}.
\end{example}

\begin{remark}[Scope]\label{rem:scope}
Theorem~\ref{thm:higher} shows that the existence of a small
Cohen--Macaulay module over the completed cone forces $I(X,H)\le0$.
This recovers in the local setting the numerical obstruction of
\cite[Proposition~5.1 and Theorem~5.2]{An2} and answers affirmatively
the first question in \cite[Section~12, item~5]{An3}. The theorem also
settles the weak behaviour left open at the end of
\cite[Section~8.3, Question~(3)]{PaperI} for $I(X,H)>0$. The main
question there, a local cohomology obstruction directly on $B_X$
without restriction to a surface section, is not answered here, since
our proof still uses one. The questions recalled in
Section~\ref{sec:intro}, on the coefficient $(\sigma-d)/8$ of
\cite[Section~8.3, Question~(1)]{PaperI} and, in mixed characteristic,
on dimension three and on isolated singularities, remain open.
\end{remark}

\section{The least order under power substitutions}\label{sec:power-hd}

Section~\ref{sec:power} shows, for surfaces, that the order in
Theorem~\ref{thm:finite} is not bounded in terms of $d$. The same
substitution works in every dimension. Combined with
Theorem~\ref{thm:higher} it shows that the least admissible order
grows linearly in the exponent of the substitution, up to a bounded
error.

Fix $(X,H)$ with $I(X,H)>0$ and put $h=n+1$. Choose sections
$\mathbf x=(x_0,\dots,x_n)$ of $\OO_X(H)$ with no common zero, with
projection $f=f_{\mathbf x}\colon X\to\PP^n$. After a general linear
change of the $x_i$, the divisors $(x_i=0)$ have simple normal
crossings. Indeed, successive applications of Bertini give smooth
intersections of the expected dimension for every subset of at most $n$
of these divisors.

For $q\ge1$ let $[q]\colon\PP^n\to\PP^n$ be the $q$th power map. We
write $x_0^{1/q},\dots,x_n^{1/q}$ for the homogeneous coordinates of
its source, so that $[q]^*x_i=(x_i^{1/q})^q$, and
$\mathbf x^{1/q}$ for this tuple. Write $X_q$ for the fibre product of
$f$ and $[q]$, with projections $\varpi_q\colon X_q\to X$ and
$f_q\colon X_q\to\PP^n$ onto the source of $[q]$, and put
$H_q=f_q^*\OO(1)$. Let
\begin{gather*}
 S^{(q)}=\CC[\mathbf x^{1/q}]\supset S_{\mathbf x},\qquad
 A^{(q)}=\CC[[\mathbf x^{1/q}]]\supset A_{\mathbf x},\\
 R^{(q)}=R_X\otimes_{S_{\mathbf x}}S^{(q)},\qquad
 B^{(q)}=B_X\otimes_{A_{\mathbf x}}A^{(q)},
\end{gather*}
and let $\nn^{(q)}$ be the maximal ideal of $A^{(q)}$. In $R^{(q)}$ we
multiply the degrees of $R_X$ by $q$ and give the $x_i^{1/q}$ degree
one. For $n=2$ these are the surface $(Y',H')$, the maps $f'$, $\varpi$,
the rings $S'$, $A'$, $R'$, $B'$ and the ideal $\nn'$ of
Section~\ref{sec:power}, with $y_i=x_i^{1/q}$. For
a finite $B^{(q)}$-module $M$ the deficit of
Section~\ref{subsec:parameters} is
\[
 \Delta_{\mathbf x^{1/q}}(t,M)=L_h(t)\,\nu_{A^{(q)}}(M)-\ell\bigl(M/(\nn^{(q)})^tM\bigr).
\]
As in Section~\ref{sec:intro}, an order $t$ is \emph{admissible} for
$B^{(q)}$ if there is a constant $\theta>0$, called a relative gap,
with
$\Delta_{\mathbf x^{1/q}}(t,M)\ge\theta L_h(t)\nu_{A^{(q)}}(M)$ for
every finite $B^{(q)}$-module $M$. This is the estimate
\eqref{eq:hd-length} at the single order $t$. For $q=1$ it refers to
the normalization $A_{\mathbf x}\subset B_X$ of the chosen tuple; it
depends only on the span of $\mathbf x$, whereas $X_q$ depends on the
tuple itself. For $n=2$ the least admissible order for $q=1$ is the
number $Q_1$ of Example~\ref{exampleorder} for this span.

\begin{theorem}\label{thm:power}
\leavevmode
\begin{enumerate}[label=(\alph*)]
\item The varieties $X_q$ are smooth and connected, the divisors $H_q$
 are ample and globally generated, $R^{(q)}$ is the section ring of
 $(X_q,H_q)$ and $B^{(q)}$ its completion at the vertex, and
 \[
  H_q^n=d,\qquad I(X_q,H_q)=q^2 I(X,H).
 \]
\item Let $Q^{(q)}$ be the least admissible order for $B^{(q)}$, and
 put $a_q=Q^{(q)}-1$. For all $q,q'\ge1$ one has
 \[
  q'a_q\le a_{qq'}\le q'a_q+h(q'-1).
 \]
 In particular $a_\infty=\sup_{q\ge1}a_q/q$ is finite and
 \[
  0\le q\,a_\infty-a_q\le h\qquad(q\ge1) .
 \]
\end{enumerate}
\end{theorem}

\begin{proof}
(a) The morphism $[q]$ is finite and flat of degree $q^n$. At a point
of the fibre product, use an affine chart with a nonvanishing
coordinate. In the directions of the nonzero affine coordinates the
differential of $[q]$ is surjective. The remaining affine coordinates
vanish at the point, and their pullbacks to $X$ are part of a regular
system of parameters there, because the divisors $(x_i=0)$ have simple
normal crossings, so $df$ followed by the projection onto these
coordinate directions is surjective, while
the differential of $[q]$ covers the others. Thus the sum of the two
differentials is surjective, and the two maps are transverse. This proves
smoothness and gives the exact sequence
\[
 0\longrightarrow T_{X_q}\longrightarrow
 \varpi_q^*T_X\oplus f_q^*T_{\PP^n}
 \longrightarrow (f\varpi_q)^*T_{\PP^n}\longrightarrow0 .
\]
The finite projection $f_q$ has degree $d$, so $H_q$ is ample and
globally generated with $H_q^n=d$. Also $\varpi_q^*H=qH_q$. Write
$p_1(E)=c_1(E)^2-2c_2(E)$. By additivity of $p_1$ and the Euler
sequence on projective space,
\[
 p_1(T_{X_q})=\varpi_q^*p_1(T_X)-h(q^2-1)H_q^2 .
\]
Intersecting with $H_q^{n-2}$ and using $\deg\varpi_q=q^n$ gives the
assertion about $I$. For $n=2$ this is another proof of
Lemmas~\ref{lem:subst} and~\ref{lem:sigma-power}.

The proof of Lemma~\ref{lem:fullring} applies with $n+1$ variables in
place of three, with $X$, $R_X$, $S_{\mathbf x}$ in place of $Y$, $R$,
$S$, and with $X_q$, $H_q$, $f_q$, $S^{(q)}$, $R^{(q)}$, $x_i^{1/q}$ in
place of $Y'$, $H'$, $f'$, $S'$, $R'$, $y_i$. It gives
$\widetilde{R^{(q)}}=(f_q)_*\OO_{X_q}$ as algebras, identifies
$R^{(q)}$ with the full section ring of $(X_q,H_q)$, and shows that
$H^0(X_q,\OO_{X_q})=\CC$, so that $X_q$ is connected. Completing at
the vertex gives $B^{(q)}$. For $q>1$ we also have
$(R^{(q)})_1=(S^{(q)})_1$, so every linear Noether normalization of
$B^{(q)}$ as in Theorem~\ref{thm:higher}(a) gives the subring
$A^{(q)}$.

(b) As in the proof of Proposition~\ref{prop:power}, let $g$ be the
minimal number of homogeneous $S_{\mathbf x}$-generators of $R_X$. All
entries of a minimal graded relation matrix lie in
$(S_{\mathbf x})_+$, so after the substitution they vanish modulo
$(\nn^{(q)})^q$, and right exactness gives the explicit free truncation
\[
 B^{(q)}/(\nn^{(q)})^qB^{(q)}\simeq\bigl(A^{(q)}/(\nn^{(q)})^q\bigr)^g
\]
as $A^{(q)}$-modules. Theorem~\ref{thm:higher}(a), applied to
$(X_q,H_q)$ and the tuple $\mathbf x^{1/q}$, gives $Q^{(q)}<\infty$,
and Lemma~\ref{lem:monotone} shows that an estimate at one order
persists at every larger order. Remark~\ref{rem:ordertwo} shows that
$a_q\ge2$.

Fix $q,q'\ge1$ and write $\Lambda=A^{(q)}$ and $\Lambda'=A^{(qq')}$,
with maximal ideals $\nL$ and $\nn_{\Lambda'}$. Then $\Lambda'$ is free of rank
$(q')^h$ over $\Lambda$, and
$B^{(qq')}=B^{(q)}\otimes_\Lambda\Lambda'$. For each $t\ge1$ one has
\[
 \nn_{\Lambda'}^{q'(t-1)+h(q'-1)+1}\subset\nL^t\Lambda'\subset\nn_{\Lambda'}^{q't}.
\]
Indeed, a monomial in the $x_i^{1/(qq')}$ with exponent vector $\alpha$
outside the middle ideal satisfies
$\sum_i\lfloor\alpha_i/q'\rfloor\le t-1$.

For the lower bound choose nonzero finite $B^{(q)}$-modules $M_j$ with
$\Delta_{\mathbf x^{1/q}}(a_q,M_j)/\nu_\Lambda(M_j)\to0$. Such a
sequence exists by minimality of $Q^{(q)}$. The base changes
$M'_j=M_j\otimes_\Lambda\Lambda'$ retain their generator counts over
the respective regular rings. Reducing the base-changed covers modulo
$\nL^{a_q}\Lambda'$ multiplies the old kernel lengths by $(q')^h$.
Their kernels map onto the kernels after reduction modulo
$\nn_{\Lambda'}^{q'a_q}$, since both are images of the same relations.
Consequently
\[
 \Delta_{\mathbf x^{1/(qq')}}(q'a_q,M'_j)\le (q')^h\,\Delta_{\mathbf x^{1/q}}(a_q,M_j).
\]
There is no positive relative gap at order $q'a_q$, giving
$a_{qq'}\ge q'a_q$.

For the upper bound put $Q=Q^{(q)}$ and $t=q'(Q-1)+h(q'-1)+1$. Let
$\theta>0$ be a relative gap at order $Q$ for $B^{(q)}$. A finite
$B^{(qq')}$-module $M$ with $b=\nu_{\Lambda'}(M)$ satisfies
$\nu_\Lambda(M)\le (q')^hb$. Applying the estimate at order $Q$ over
$\Lambda$ gives
\[
 \ell_\Lambda(M/\nL^QM)\le(1-\theta)(q')^hL_h(Q)\,b .
\]
Thus a minimal $\Lambda'$-free cover reduced modulo $\nL^Q\Lambda'$ has
kernel of length at least $\theta(q')^hL_h(Q)b$. The residue fields
agree, so the length is the same over either ring. Since
$\nn_{\Lambda'}^t\subset\nL^Q\Lambda'$, the kernel at order $t$ surjects onto
this kernel. Hence
\[
 \Delta_{\mathbf x^{1/(qq')}}(t,M)\ge\theta(q')^hL_h(Q)\,b.
\]
This gives $Q^{(qq')}\le t$, as claimed. In fact
$t+h-1=q'(Q+h-1)$, so the relative gap at $t$ is at least
$\theta\,h!\,L_h(Q)/(Q+h-1)^h$, independently of $q'$.

Finally the upper bound with $q=1$ gives $a_\infty\le a_1+h$.
Interchanging $q$ and $q'$ in the lower bound and combining it with the
upper bound gives $q\,a_{q'}\le a_{qq'}\le q'a_q+h(q'-1)$. Dividing by $q'$ and taking the supremum
proves $q\,a_\infty\le a_q+h$. The inequality $a_q\le q\,a_\infty$
follows from the definition.
\end{proof}

Taking $q=1$ in the lower bound gives
$Q^{(q)}\ge q\,a_1+1\ge2q+1$, although $n$ and $d$ are fixed. This
sharpens the bound $Q^{(q)}>q$ given by the free truncation, which is
Proposition~\ref{prop:power} for surfaces.

\appendix
\section{Constants for the comparison lemma}\label{app:constants}

In Proposition~\ref{prop:matrix} we choose the width $w$ first and the
number $m$ of transitions afterwards. This requires constants in
Lemma~\ref{lem:neariso} that may depend on $w$ and the twists, but not
on $m$ or on the size of the matrices. We give explicit constants with
this property.

Let $u=\max_{t\in J_w}|t|$. Let $n_Y$ be the least nonnegative integer
such that $H^i(Y,\OO_Y(nH))=0$ for $i>0$ and all $n\ge n_Y$. It exists
by Serre vanishing and depends only on $(Y,H)$. The presentation of
Section~\ref{subsec:presentation} gives $n_Y\le\max\{0,C_{\rm
rel}-2\}$. Indeed, for $n\ge C_{\rm rel}-2$, the bundles of generators
and relations in the sheafified presentation of $(f_*\OO_Y)(n)$ are sums
of line bundles of twists at least $-2$. The image of the relations has zero second
cohomology as a quotient of the relation bundle, and the generator
bundle has zero first and second cohomology; the assertion follows
from the two exact sequences. Use the thresholds
\[
 T=\max(1,n_Y)+u,\qquad
 a_0=\max\{1,n_Y+2u,\lceil\lambda\rceil+u+1\}.
\]
Then $T>u$, and all the vanishings used in Section~\ref{sec:neariso}
hold by the choice of $n_Y$ and Serre duality. In particular
$\lambda-t-a<0$ whenever $t\in J_w$ and $a\ge a_0$. The following
constants correspond, in order, to Lemma~\ref{lem:firstdiff},
Lemma~\ref{lem:boundary}, Lemma~\ref{lem:replace-coker}(b) and the
sections used in Lemma~\ref{lem:replace-ker}. Put
\begin{align*}
 \Theta_n&=1+d(w+|n|+|\lambda|+1),&
 \Xi&=T(6\Theta_T+dw),\\
 \Psi&=2w+\Xi,&
 \Phi_t&=(1+\Xi)(1+d(|\lambda|+|t|))+d\Psi ,
\end{align*}
and
\[
 \Gamma_1=1+\sum_{t\in J_w}\Phi_t,\qquad
 \Gamma_2(t)=4T\Theta_T+a_0\Phi_t+F_d(|t|)\Gamma_1 .
\]

\begin{proposition}\label{prop:constants}
The sheaf $W$ constructed in the proof of Lemma~\ref{lem:neariso}
satisfies
\[
 \rk W\le\rho+\Gamma_1\varepsilon,\qquad
 h^1(W(t))\le\dim\im H^1(g(t))+\Gamma_2(t)\varepsilon\quad(t\in J_w).
\]
\end{proposition}
\begin{proof}
We track the estimates in the order of the proof. Let
$r_K=\rk K_g$, $r_C=\rk C_g$ and $e_0=|\deg F-\deg E|$, so that
$\varepsilon=r_K+r_C+e_0$. Since $0\le\deg C_g$ and
$\deg K_g\le wr_K$, we have $-e_0\le\deg K_g\le wr_K$ and
$\deg C_g\le wr_K+e_0$. The quotient and subsheaf estimates of
Lemma~\ref{lem:firstdiff}(a) therefore hold with bounds $-w\varepsilon$
for quotients of $K_g$ and $w\varepsilon$ for subsheaves of $C_g$.

For $C_g(n)$ and $K_g(n)$ the images of global sections have degree at
most $(w+|n|)\varepsilon$. For $K_g^\vee\otimes\omega_Y(1-n)$ the
corresponding bound is $(w+|\lambda|+1+|n|)\varepsilon$, by the
estimate on quotients. The curve estimate and the difference formula
for the Euler characteristic in the proof of
Lemma~\ref{lem:firstdiff} give
\begin{align*}
 0\le\Delta h^0(C_g(n)),\ \Delta h^0(K_g(n))&\le\Theta_n\varepsilon,\\
 |\Delta h^2(K_g(n))|,\ |\Delta\chi(K_g(n))|&\le\Theta_n\varepsilon,\\
 |\Delta h^1(K_g(n))|&\le3\Theta_n\varepsilon .
\end{align*}
Consequently $0\le\Delta\dim\mathsf L_n\le2\Theta_n\varepsilon$ and
$|\Delta\dim\mathsf N_n|\le5\Theta_n\varepsilon$.

In the proof of Lemma~\ref{lem:boundary}(b),
\[
 |\gamma_+-\gamma'_+|\le6\Theta_T\varepsilon,\qquad
 \rk C_+\le\gamma_+,\qquad
 \rk K_+\le d\varepsilon,\qquad \deg K_+\le dw\varepsilon .
\]
Thus $\gamma_+\le(6\Theta_T+dw)\varepsilon$ and
$\deg K_+\ge-6\Theta_T\varepsilon$. Since $\deg C_+\le T\gamma_+$, each
rank and each absolute degree in Lemma~\ref{lem:boundary}(b) is at most
$\Xi\varepsilon$. The image of $H^0(\PP^2,\sV_+(t))$ in $\mathsf L_t$
has codimension at most $2(T+t)\Theta_T\varepsilon\le
4T\Theta_T\varepsilon$, which bounds the error in
Lemma~\ref{lem:replace-coker}(a).

Our normalization gives $\deg_Y(f^*C_+)=\deg_{\PP^2}C_+$. Thus
$\deg\mathcal D'\ge-w\varepsilon$, while every subsheaf of
$\mathcal D'$ has degree at most $\Xi\varepsilon$. Also
$\rk\mathcal K'\le(1+\Xi)\varepsilon$. Every quotient of $\mathcal D'$
has degree at least $-(w+\Xi)\varepsilon$, so in
Lemma~\ref{lem:replace-coker}(b) one may use $-\Psi\varepsilon$. Every
subsheaf $U$ of $\mathcal T_t=\HHom(\mathcal K',\omega_Y)(-t)$
therefore satisfies $\deg U\le(\lambda-t)\rk U+\Psi\varepsilon$. In
Lemma~\ref{lem:generators} this bounds the number of summands for
$\mathcal T_t$ by $\Phi_t\varepsilon$ and the codimension on sections
by $a_0\Phi_t\varepsilon$. The latter bounds the kernel in second
cohomology, by duality.

Finally $\rk\mathcal P'-\rho\le\rk C_g\le\varepsilon$, so the added
summands give $\rk W\le\rk W_0\le\rho+\Gamma_1\varepsilon$. Since
$\rk W\ge\rho$, the negative-slope quotient $W_0/W$ has rank at most
$\Gamma_1\varepsilon$, and its sections after twisting by $t$ cost at
most $F_d(|t|)\Gamma_1\varepsilon$. Adding this to the two preceding
cohomological errors gives $\Gamma_2(t)\varepsilon$.
\end{proof}

\section{Reflexive hulls need not preserve the weak condition}
\label{hull:section}

This appendix illustrates the cancellation discussed in
Section~\ref{sec:intro} and Remark~\ref{rem:depthtwo}, following
\cite[Proposition~A.1]{Sone}. Its notation is independent of the
geometric setting: $A=\Bbbk[[x,y,z]]$ for a field $\Bbbk$, and
$k(M)=\nu_A(M)-\rk_AM$ for a finite $A$-module $M$. A weakly lim Ulrich
sequence is a weakly lim Cohen--Macaulay sequence for which the ratio
of maximal-ideal multiplicity to the number of generators tends to one
\cite[Definition~2.9]{Ma}.

\begin{proposition}\label{hull:regular}
For every field $\Bbbk$, the regular local ring $A=\Bbbk[[x,y,z]]$
admits a weakly lim Ulrich sequence $(G_j)$ of torsion-free modules
whose reflexive hulls do not form a weakly lim Cohen--Macaulay
sequence. Every quotient $G_j^{**}/G_j$ has finite length.
\end{proposition}

The idea is to take reflexive modules of rank two with many
generators, and to find inside each of them a submodule generated by
just four elements with the same reflexive hull. For $s\ge3$ put
\[
 \varphi_s\colon A^s\longrightarrow A^{s+2},\qquad
 f_i\longmapsto xe_i+ye_{i+1}+ze_{i+2}\quad(0\le i\le s-1),
 \qquad Q_s=\coker\varphi_s .
\]

\begin{lemma}\label{hull:Q}
$Q_s$ is reflexive of rank two, of depth two, with $\nu_A(Q_s)=s+2$ and
$k(Q_s)=s$.
\end{lemma}
\begin{proof}
On coefficient vectors of polynomials, $\varphi_s$ is multiplication by
$x+yt+zt^2$. This gives injectivity over $A$ and over the residue field
of each nonmaximal prime. Consequently $Q_s$ is free of rank two off
the closed point. The displayed resolution is minimal, so
$\depth Q_s=2$ and $\nu_A(Q_s)=s+2$. A module of depth two that is free
off the closed point is torsion-free and satisfies $S_2$, so $Q_s$ is
reflexive.
\end{proof}

\begin{lemma}\label{hull:F}
Let $F_s\subset Q_s$ be generated by $e_0,e_1,e_s,e_{s+1}$, and put
$C_s=Q_s/F_s$. Then $C_s$ has finite length and $s-2$ minimal
generators, $F_s^{**}=Q_s$, and
\[
 \nu_A(F_s)=4,\qquad \rk_AF_s=2,\qquad k(F_s)=2 .
\]
\end{lemma}
\begin{proof}
The presentation matrix of $C_s$ consists of rows $2,\dots,s-1$ of
$\varphi_s$. Its maximal minors include $x^{s-2}$ and $z^{s-2}$, and
another one is congruent to $y^{s-2}$ modulo $(x,z)$. So its
maximal-minor ideal is $(x,y,z)$-primary, and $C_s$ has finite length.
Hence $F_s$ and $Q_s$ agree at height one, and $F_s^{**}=Q_s$ by
Lemma~\ref{hull:Q}. The four selected classes are independent in
$Q_s/(x,y,z)Q_s$, so they generate $F_s$ minimally, and the remaining
$s-2$ basis vectors give minimal generators of $C_s$.
\end{proof}

\begin{proof}[Proof of Proposition~\ref{hull:regular}]
Put $G_j=A^j\oplus F_{j+3}$. By Lemmas~\ref{hull:Q} and~\ref{hull:F},
\[
\begin{array}{c|ccc}
 &\rk_A&\nu_A&k\\ \hline
 G_j&j+2&j+4&2\\
 G_j^{**}=A^j\oplus Q_{j+3}&j+2&2j+5&j+3.
\end{array}
\]
The multiplicity of a torsion-free module over $A$ is its rank. Thus
$k(G_j)/\nu_A(G_j)\to0$ and $e_{(x,y,z)}(G_j)/\nu_A(G_j)\to1$, whereas
$k(G_j^{**})/\nu_A(G_j^{**})\to1/2$. Finally $G_j^{**}/G_j=C_{j+3}$ has
finite length and $j+1$ minimal generators.
\end{proof}

\begin{remark}\label{hull:lengths}
The two positive Koszul homology lengths of $G_j$ are $j+3$ and $j+1$,
the numbers quoted in Section~\ref{sec:intro}. Indeed, the resolution
of $Q_s$ gives $\Tor_2^A(\Bbbk,F_s)\simeq\Tor_3^A(\Bbbk,C_s)$, which
has dimension $s-2$ by \cite[Lemma~A.2]{Sone} (the Buchsbaum--Rim
resolution of the presentation above). Since $G_j$ is torsion-free,
its third Betti number vanishes. Hence
\[
 \beta_2^A(G_j)=j+1,\qquad
 \beta_1^A(G_j)=k(G_j)+\beta_2^A(G_j)=j+3 .
\]
For a realization on a singular quadric cone see
\cite[Proposition~A.3]{Sone}.
\end{remark}

\section{Rational actions and the cost of poles}\label{sec:poles}

This appendix is not used elsewhere in the paper, and its notation is
independent of Sections~\mbox{\ref{sec:exact}--\ref{sec:final}}.

Recall the matrices of Section~\ref{subsec:presentation}. Their entries
lie in $A$, but the relations need only hold after passing to the
quotient $M$. What happens if we insist that the relations hold exactly,
and allow denominators in the matrices instead?

Write $F=\operatorname{Frac}A$, $L=\operatorname{Frac}B=B\otimes_AF$ and
$G_F=G\otimes_AF$ for an $A$-module $G$. An exact action on $G_F$ makes
it a vector space over $L$. Given a free $A$-module $G$ inside $G_F$, we
measure the denominators by how far $G$ is from being stable under the
action of $B$. We first compute the minimum of this cost over all
actions in a given rank (Theorem~\ref{quant:determinant} and
Proposition~\ref{quant:polar-gap}). We then require the action to
induce the prescribed one on a quotient
(Proposition~\ref{quant:compatible}), and show that the cost can be
kept linear in the size of the cover
(Theorem~\ref{quant:uniform-compatible}). The upper bound linear in
the number of generators is unconditional. The lower bounds, and the
upper bound in terms of the Euler defect, use $\sigma>d$. Throughout
this appendix $\eta$ denotes the constant of Theorem~\ref{thm:main}
when $\sigma>d$, and $\eta=0$ otherwise.

\subsection{The determinant of a module}\label{quant:intrinsic}
Let $M$ be a finite torsion-free $B$-module of positive rank $r$. Since
$A$ is factorial, the rank-one reflexive module
$\det_AM=(\bigwedge_A^{dr}M)^{**}$ is free, where duals are taken over
$A$. Fix a trivialization, unique up to a unit, and put
\[
 \mathfrak d_A(M)=\im\bigl(\textstyle\bigwedge_A^{dr}M\longrightarrow
 \det_AM\bigr),\qquad s_A(M)=\ord_{\nn}\mathfrak d_A(M),
\]
the least order of a nonzero element of the ideal. Equivalently, choose
$dr$ elements of $M$ that form a basis over $F$ after tensoring with
$F$. Their wedge gives a nonzero element of $A$ in the chosen
trivialization, and $s_A(M)$ is the least possible order of such an
element.

\begin{theorem}[The determinant ideal and the Euler defect]\label{quant:determinant}
For $N=M_A^{**}$ one has
\begin{equation}\label{quant:determinant-gap}
 s_A(M)\ \ge\ s_A(N)\ \ge\ \nu_A(N)-dr\ \ge\ \eta r .
\end{equation}
\end{theorem}
\begin{proof}
The $B$-action extends to $N$ by functoriality. The inclusion
$M\subset N$ is an equality at every height-one prime of $A$, so it
identifies the reflexive determinants and gives
$\mathfrak d_A(M)\subset\mathfrak d_A(N)$. For $\sigma>d$ the last
inequality is Theorem~\ref{thm:main} applied to $N$; otherwise it
holds since $\nu_A(N)\ge\rk_AN=dr$.

For the middle inequality, put $q=\nu_A(N)-dr$. Since
$\depth_AN\ge2$, Auslander--Buchsbaum gives a minimal free resolution
\[
 0\longrightarrow A^q\xrightarrow{U}A^{dr+q}\longrightarrow N
 \longrightarrow0 .
\]
Wedging any $dr$ lifts of elements of $N$ with the $q$ columns of $U$
defines a map $\bigwedge_A^{dr}N\to A$. It is well defined by
alternation, and it is an isomorphism at every height-one prime since
the resolution splits there. Its double dual therefore trivializes
$\det_AN$. Taking the lifts among the standard basis vectors shows that
$\mathfrak d_A(N)$ is the ideal of $q$-minors of $U$. By minimality this
ideal lies in $\nn^q$, so $s_A(N)\ge q$.
\end{proof}

The last step of \eqref{quant:determinant-gap} uses the Euler gap only
for the reflexive module $N$. Given a positive constant $c_0$ as in
Remark~\ref{rem:depthtwo}, one may therefore replace $\eta$ by
$\max\{\eta,\delta\}$ in \eqref{quant:determinant-gap} and in the
\emph{lower} bounds of Proposition~\ref{quant:polar-gap}. The upper
bound in terms of $k$ in Theorem~\ref{quant:uniform-compatible} uses
the Euler gap for $M$ itself, which can have depth one.

The order of a determinant can be read off at height one. For a free
$A$-sublattice $G_0\subset M$ of full rank, let $a$ be the determinant
of a basis of $G_0$ in $\det_AM\simeq A$. For each height-one prime
$\mathfrak p$ of $A$ choose a prime generator $z_{\mathfrak p}$.
Diagonalizing the inclusion over $A_{\mathfrak p}$ gives
$\ell_{A_{\mathfrak p}}((M/G_0)_{\mathfrak p})=v_{\mathfrak p}(a)$,
where $v_{\mathfrak p}$ is the normalized valuation. Since the
$\nn$-adic order is additive on products in $A$,
\begin{equation}\label{quant:lattice-index}
 \ord_{\nn}(a)=\sum_{\operatorname{ht}\mathfrak p=1}
 \ell_{A_{\mathfrak p}}\bigl((M/G_0)_{\mathfrak p}\bigr)
 \ord_{\nn}(z_{\mathfrak p}).
\end{equation}
From any set of $A$-generators of $M$ one can select $dr$ elements
attaining $s_A(M)$, since the maximal wedges generate the ideal.

\subsection{The total cost of poles}\label{quant:poles}
On a free lattice $G=A^m$, an \emph{exact rational action} is a unital
$A$-algebra homomorphism $\rho\colon B\to\operatorname{End}_F(G_F)$. It
extends to an $L$-vector space structure on $G_F$, so $d\mid m$. Let
$G_\rho=\rho(B)G$ be the finite $B$-module generated by $G$ inside
$G_F$, and define the \emph{pole cost}
\begin{equation}\label{quant:pole-definition}
 \mathcal P(\rho,G)=\sum_{\operatorname{ht}\mathfrak p=1}
 \ell_{A_{\mathfrak p}}\bigl((G_\rho/G)_{\mathfrak p}\bigr)
 \ord_{\nn}(z_{\mathfrak p}).
\end{equation}
Only finitely many terms are nonzero, and the length counts the sum of
the pole orders in the elementary divisors at $\mathfrak p$. For a
related lower bound under a local cohomology hypothesis, proved by
multiplicity, see \cite[Proposition~3.2]{Sone}. Here we also identify
the minimum cost.

\begin{proposition}[Total-pole obstruction]\label{quant:polar-gap}
For each $r\ge1$,
\[
 \min_{\rho}\mathcal P(\rho,A^{dr})=\min_{\rk_BM=r}s_A(M)\ \ge\ \eta r ,
\]
where the minima range over exact rational actions on $A^{dr}$ and over
finite torsion-free $B$-modules, respectively. The second minimum is
unchanged if one requires $A$-reflexivity. For any action on $G=A^m$,
let $\{\beta_i\}$ generate $B$ as an $A$-module, choose
$Z_i\in\operatorname{End}_A(G)$, and let $0\ne D\in A$ clear the
denominators of all $\rho(\beta_i)$. Then
\begin{equation}\label{quant:denominator-gap}
 \frac{\eta m}{d}\ \le\ \mathcal P(\rho,G)\ \le\
 w_{\rm err}\ord_{\nn}(D),
 \qquad w_{\rm err}=\dim_F\sum_i\im_F(\rho(\beta_i)-Z_i).
\end{equation}
\end{proposition}
\begin{proof}
Both sets of values are nonempty subsets of the nonnegative integers,
as one sees using $B^r$ and the regular representation. Choose
$G_0\subset M$ attaining $s_A(M)$ as above. The action on $M_F$ gives a
rational action $\rho$ on $G_0$, and $G_0\subset\rho(B)G_0\subset M$,
so \eqref{quant:lattice-index} gives $\mathcal P(\rho,G_0)\le s_A(M)$.
Conversely, for an action on $G=A^{dr}$ take $M=G_\rho$. The
determinant of the basis of $G$ in $\det_AM$ has order
$\mathcal P(\rho,G)$ by the same formula, so
$s_A(M)\le\mathcal P(\rho,G)$. Theorem~\ref{quant:determinant},
including its first inequality, gives the lower bound and the
statement about reflexive modules.

For the upper bound in \eqref{quant:denominator-gap}, write
$E=\sum_i\im_F(\rho(\beta_i)-Z_i)$. Since
$D(\rho(\beta_i)-Z_i)G_{\mathfrak p}$ lies in $E\cap G_{\mathfrak p}$,
\[
 (G_\rho)_{\mathfrak p}\subset
 G_{\mathfrak p}+D^{-1}(E\cap G_{\mathfrak p}).
\]
The intersection is a saturated direct summand of rank $w_{\rm err}$
over $A_{\mathfrak p}$, so the length in
\eqref{quant:pole-definition} is at most $w_{\rm err}v_{\mathfrak
p}(D)$. Summing gives the bound.
\end{proof}

\subsection{Actions compatible with a quotient}
Again let $M$ be torsion-free of positive rank, and let
$\pi\colon G=A^b\twoheadrightarrow M$ be a minimal $A$-free cover, with
$b=dr+k$ as in Section~\ref{subsec:presentation}. We now require
$\pi_F$ to be $B$-linear for the corrected action. This is a condition
on the full cover, whereas the first construction in
Proposition~\ref{quant:polar-gap} uses a free sublattice of $M$.

There is an immediate restriction on the size of the cover. Since
$[L:F]=d$, the $F$-dimension of an $L$-vector space is divisible by
$d$. We can meet this requirement either by adding generators that map
to zero or by taking $d$ copies of the cover. In both cases we measure
the cost of the regular representation through $s_A(B)$; compare
\cite[Theorem~3.3]{Sone}.

\begin{proposition}\label{quant:compatible}
Put $b'=d\lceil b/d\rceil$ and $k'=b'-dr$, and extend $\pi$ by zero to
$\pi'\colon G'=A^{b'}\twoheadrightarrow M$. There is an exact rational
action $\rho$ on $G'$ compatible with $\pi'_F$ and satisfying
\[
 \mathcal P(\rho,G')\le s_A(M)+(k'/d)s_A(B).
\]
For the cover $\pi^{\oplus d}$ there is a compatible action of cost at
most $d\,s_A(M)+k\,s_A(B)$.
\end{proposition}
\begin{proof}
Select a coordinate summand $G_I$ of $G'$ whose $dr$ basis vectors map
to elements attaining $s_A(M)$, and let $Q\colon G'\to A^{k'}$ be the
projection to the remaining coordinates. The map $(\pi',Q)$ embeds
$G'$ into $M\oplus A^{k'}$ and becomes an isomorphism over $F$; by
elimination of the second coordinate, its cokernel is
$M/\pi'(G_I)$. Use the action on $M_F$ in the first factor. On
$F^{k'}$ take $k'/d$ copies of an action on $F^d$ whose cost on $A^d$
is at most $s_A(B)$, as constructed in the proof of
Proposition~\ref{quant:polar-gap}, and write $\rho_0$ for the direct
sum action on the second factor. Transporting the two actions back to
$G'_F$ gives the required compatibility. In the indicated coordinates,
\[
 G'\subset G'_\rho\subset M\oplus\rho_0(B)A^{k'},
 \qquad G'\subset M\oplus A^{k'}\subset M\oplus\rho_0(B)A^{k'} .
\]
The second chain bounds the cost of the first inclusion, by
\eqref{quant:lattice-index} and additivity of lengths at height one.
For $d$ copies of $\pi$, take the same choice of coordinates in each
copy; no padding is needed, and the second factor has dimension $dk$.
\end{proof}

On the padded cover, a compatible action can be chosen to be integral
at any prescribed finite set of height-one primes
\cite[Proposition~1.14]{Stwo}; the action may depend on the set. Under
$\sigma>d$, \eqref{quant:denominator-gap} rules out a single action
that is integral at every height-one prime of $A$.

The term $s_A(M)$ in Proposition~\ref{quant:compatible} can be
arbitrarily large at bounded $k$. For instance, let
$M_j=(x_0^j,x_1^j)B$ for $j\ge1$. Then $\rk_BM_j=1$ and
$\nu_A(M_j)\le2\nu_A(B)$. At any height-one prime of $A$ at least one
of $x_0,x_1$ is a unit, so $M_j$ and $B$ have the same reflexive
determinant, while multilinearity gives
$\mathfrak d_A(M_j)=(x_0^j,x_1^j)^d\mathfrak d_A(B)$ and hence
$s_A(M_j)=dj+s_A(B)$. See also \cite[Proposition~1.15]{Stwo}.

We can avoid this determinant by first taking a larger cover with a
fixed action on each summand, and then removing the redundant
generators by a rational quotient. The point is to choose the subspace
being removed so that a maximal minor has controlled order.

\begin{theorem}[Uniform compatible corrections]\label{quant:uniform-compatible}
Let $\pi\colon G=A^b\twoheadrightarrow M$ be a minimal $A$-free cover of
a finite torsion-free $B$-module $M$ of positive rank, as above. There
is a constant $C$ depending only on the linear normalization
$A\subset B$ such that $\pi^{\oplus d}$ admits a compatible exact
rational action with $\mathcal P(\rho,G^{\oplus d})\le Cb$. This holds
for every surface and choice of sections as in Section~\ref{sec:intro},
without a signature assumption. If $\sigma>d$, the cost is therefore at
most $C(1+d/\eta)k$. Both bounds hold as well for the padded cover
$\pi'$ of Proposition~\ref{quant:compatible}.
\end{theorem}

\subsection{Proof of Theorem~\ref{quant:uniform-compatible}}
We first treat $\pi^{\oplus d}$. Over $A$ we need a free summand that
still maps onto $M^{\oplus d}$; over $F$ we need a complementary
subspace stable under $L$. We will choose a matrix $\Pi$ whose kernel
gives the first summand and whose restriction to the second has
determinant of controlled order in a suitable basis. Orders are
measured over a discrete valuation ring, which we construct first.

\begin{lemma}[A discrete valuation ring above the order]\label{quant:dvr}
The $\nn$-adic order extends to a discrete valuation of $F$, whose
valuation ring $V$ has uniformizer $x=x_0$ and contains
$\kappa=\CC(x_1/x,x_2/x)$, which maps isomorphically onto its residue
field. Let $\kappa'=\CC(Y)$ be the field of degree-zero fractions of
$R$ inside $L$. Then $[\kappa':\kappa]=d$, and
$W=V\otimes_\kappa\kappa'$ is a discrete valuation ring with maximal
ideal $xW$, finite free of rank $d$ over $V$, contained in $L$ and with
fraction field $L$.
\end{lemma}
\begin{proof}
Since $\operatorname{gr}_{\nn}A$ is a polynomial ring, $\ord_{\nn}$ is
additive on products, and it extends to a discrete valuation of $F$. A
fraction of order zero reduces to the ratio of the lowest homogeneous
parts of its numerator and denominator, which identifies $\kappa$ with
the residue field. The inclusion $\kappa\subset\kappa'$ is induced by
$f\colon Y\to\PP^2$, so $[\kappa':\kappa]=\deg f=d$. Thus $W$ is finite
free of rank $d$ over $V$, and $W/xW=\kappa'$. Every maximal ideal of
$W$ lies over the maximal ideal of $V$, so $W$ is local with maximal
ideal $xW$; it has dimension one and is therefore a discrete valuation
ring. The multiplication map $W\to L$ is injective, since its kernel is
a prime avoiding $x$, and its image has fraction field $L$ by degree.
\end{proof}

Fix a $\kappa$-basis $\xi_1,\dots,\xi_d$ of $\kappa'$; it is also a
$V$-basis of $W$.

\medskip\noindent
\emph{A cover with a fixed action.} Fix a surjection $P_0\to B$ from a
finite free $A$-module, adding summands mapping to zero so that its
rank $m_0$ is divisible by $d$. Give $(P_0)_F$ an $L$-action compatible
with its quotient $L$, by splitting the surjection over $F$ and putting
a sum of regular representations on its kernel, and let $C_0$ be its
pole cost on $P_0$. Choose $0\ne D\in A$ clearing the matrices of all
$\xi_i$ on $P_0$, and set $c_D=\ord_{\nn}(D)$.

Put $a=\nu_B(M)\le b$. Using $a$ generators of $M$, take the cover
\[
 P=P_0^{\oplus ad}\longrightarrow(B^a)^{\oplus d}\longrightarrow
 M^{\oplus d}.
\]
It has rank $m_P=m_0ad$, and the direct sum action on $P_F$ is
compatible with this quotient and has cost $adC_0$. Put $s=m_0a-b$, so
that $ds=m_P-bd$. By right exactness of reduction modulo $\nn$, the
kernel of the cover contains $ds$ vectors $w_l$ of $P$ that are
independent modulo $\nn$. Put $P_V=P\otimes_AV$. The vectors $w_l$
remain independent modulo $x$, because
$P_V/xP_V=(P/\nn P)\otimes_\CC\kappa$.

\begin{lemma}[An invariant subspace of the kernel]\label{quant:invariant}
Suppose $s>0$. There are $s$ of the vectors $w_l$, say
$v_1,\dots,v_s$, such that the $ds$ columns
\[
 h_{ij}=D\xi_iv_j\qquad(1\le i\le d,\ 1\le j\le s)
\]
lie in $P$, map to zero in $M^{\oplus d}$, span over $F$ the $L$-span of
the $v_j$, of $F$-dimension $ds$, and have a $ds$-minor in the original
basis of $P$ of order at most $2c_Dds$.
\end{lemma}
\begin{proof}
The $ds$ vectors $w_l$ account for the redundant generators, but their
$F$-span need not be stable under $L$. Inside $P_F$ put $U=WP_V$. It is
a finite torsion-free $W$-module, hence free of rank $m_P/d$, and
$P_V\subset U\subset x^{-c_D}P_V$ by the choice of $D$. Choose a
$W$-basis $u_i$ of $U$ that puts $U_0=\sum_lWw_l$ in Smith form,
\[
 U_0=\bigoplus_{i=1}^{t_0}Wx^{e_i}u_i,\qquad 0\le e_1\le\dots\le e_{t_0}.
\]
At least $s$ exponents are at most $c_D$. Indeed, if exactly $t$ of
them are, every other summand lies in $xP_V$, so all $w_l$ belong to
$\bigl(P_V\cap\sum_{i=1}^tLu_i\bigr)+xP_V$. After inverting $x$ the
intersection becomes $\sum_{i=1}^tLu_i$, so it has $V$-rank $dt$, and
its image modulo $xP_V$ has dimension at most $dt$. Independence of the
$w_l$ modulo $x$ gives $ds\le dt$.

Project $U_0$ onto $J_s=\bigoplus_{j=1}^sWx^{e_j}u_j$. The projections
of the $w_l$ generate $J_s$. We reduce modulo $xJ_s$ here, since a
generator $x^{e_j}u_j$ with $e_j>0$ would disappear modulo $xU$. Choose
$s$ of the $w_l$, say $v_1,\dots,v_s$, whose projections give a basis
of $J_s/xJ_s$; by Nakayama's lemma their projections form a $W$-basis of
$J_s$. The columns $h_{ij}$ lie in $P$ by the choice of $D$. They map to
zero in $M^{\oplus d}$, by compatibility over $F$ and torsion-freeness
of $M$, and their $F$-span is the $L$-span of the $v_j$. In the
$V$-basis $\xi_iu_j$ of $U$, the square minor on the first $s$ blocks of
$d$ rows has order
\[
 c_Dds+d\sum_{j=1}^se_j\le2c_Dds,
\]
since the projections before multiplication by $D$ give a $V$-basis of
$J_s$. The inclusion $P_V\subset U$ has entries in $V$. By Cauchy--Binet
the displayed minor is a $V$-linear combination of $ds$-minors in the
original basis of $P$, so one of them has order at most $2c_Dds$.
\end{proof}

The original columns $w_l$ are independent modulo $\nn$, and the new
columns $h_{ij}$ span an invariant subspace over $F$. We use the first
property to keep the surjection over $A$, and the second to define the
action over $F$. Write $w$ and $h$ for the two column matrices.

\begin{lemma}[A common projection]\label{quant:projection}
Suppose $s>0$. There is a constant matrix $\Pi\colon P\to A^{ds}$ with
\[
 \det(\Pi w)\in A^\times,\qquad \ord_{\nn}\det(\Pi h)\le2c_Dds .
\]
Put $H_0=\ker\Pi$ and $I=\sum_{i,j}Ah_{ij}$. Then $H_0$ is a free
summand of $P$ of rank $bd$ that maps onto $M^{\oplus d}$,
$P_F=(H_0)_F\oplus I_F$, and projection along $I_F$ transports the
quotient action on $P_F/I_F$ to a compatible exact rational action on
$(H_0)_F$.
\end{lemma}
\begin{proof}
Both conditions on $\Pi$ are open conditions on its complex entries.
For the second it suffices to test nonvanishing modulo
$\nn^{2c_Dds+1}$, and the coefficients are polynomial in the entries of
$\Pi$. Selecting the rows of a suitable minor (for the second, the one
given by Lemma~\ref{quant:invariant}) shows that each open set is
nonempty. They intersect since the ambient affine space is irreducible.

The first condition makes $H_0$ a free summand of rank $bd$ that maps
onto $M^{\oplus d}$, since the columns of $w$ lie in the kernel of the
cover and map onto a basis of $A^{ds}$ under $\Pi$. The second gives
$P_F=(H_0)_F\oplus I_F$. As $I_F$ is $L$-stable and contained in the
kernel, projection along $I_F$ transports the quotient action.
\end{proof}

\begin{proof}[Proof of Theorem~\ref{quant:uniform-compatible}]
If $s=0$, the cover $P$ is already minimal and its cost is at most
$adC_0\le dC_0b$. Suppose $s>0$, and let $\Pi$, $H_0$, $I$ be as in
Lemma~\ref{quant:projection}. Write $\operatorname{pr}$ for the
projection along $I_F$, and set $P_B=BP$ and $(H_0)_B=BH_0$ for the
original and the transported actions. Since $\operatorname{pr}$ is
$L$-linear for these actions, fixes $H_0$ and kills $I$,
\[
 P_B/(H_0+I)\twoheadrightarrow\operatorname{pr}(P_B)/H_0
 \supset(H_0)_B/H_0 .
\]
Moreover $\Pi$ identifies $P/(H_0+I)$ with $\coker(\Pi h)$, giving
\[
 0\longrightarrow\coker(\Pi h)\longrightarrow P_B/(H_0+I)
 \longrightarrow P_B/P\longrightarrow0 .
\]
Taking lengths at height one and summing as in
\eqref{quant:lattice-index} gives
\[
 \mathcal P(\rho,H_0)\le adC_0+\ord_{\nn}\det(\Pi h)
 \le adC_0+2c_Dds\le d(C_0+2c_Dm_0)b .
\]
The cover on $H_0$ is isomorphic over $M^{\oplus d}$ to $\pi^{\oplus d}$
by a change of $A$-basis, which preserves the cost.

For the padded cover $\pi'$, start from $P_0^{\oplus a}\to B^a\to M$.
Since $b'$ is the least multiple of $d$ that is at least $b$, and
$m_0a\ge b$ is divisible by $d$, we have $s'=(m_0a-b')/d\ge0$. There
are at least $ds'$ redundant vectors independent modulo $\nn$; remove
$ds'$ generators by the same construction, leaving the cover unchanged
if $s'=0$. The resulting cover of rank $b'$ is isomorphic over $M$ to
$\pi'$, since any free cover over a local ring splits as a minimal
cover and a summand mapping to zero. Its cost is at most
$aC_0+2c_Dds'\le(C_0+2c_Dm_0)b$.

Both bounds are linear in $b$ and hold without any assumption on the
signature. If $\sigma>d$, then $k\ge\eta r$ by Theorem~\ref{thm:main},
so $b=dr+k\le(1+d/\eta)k$.
\end{proof}

\begin{remark}
For $\pi^{\oplus d}$ the lower bound in Proposition~\ref{quant:polar-gap}
is $\eta b$. Since $k\le b$, the minimum compatible cost is therefore
bounded above and below by positive constant multiples of $k$ when
$\sigma>d$. This answers \cite[Section~4, Question~(2)]{Sone} for these
completed cones with the chosen linear normalization. In the upper bound
we used Theorem~\ref{thm:main} only to pass from $b$ to $k$; the lower
bound already uses it for the reflexive hull. A correction preserving
prescribed graded shifts would require a further argument.
\end{remark}

\section*{Statements and declarations}
\noindent\emph{Use of generative AI.}
ChatGPT and Claude were used for exploratory computations, literature
search and editorial assistance. The authors are solely responsible
for the final text.

\medskip\noindent\emph{Code availability.}
The directory \path{anc/} contains the numerical checks for
Propositions~\ref{prop:nearboundary} and~\ref{prop:other-covers} and
Remark~\ref{rem:three-rays},
the certificates and verification scripts for \cite[Theorem~3.1]{Stwo},
and instructions for reproducing the computations.


\begin{thebibliography}{Stacks}
\bibitem[An1]{An1} C.~Anghel, \emph{Smooth counterexamples to the
Eisenbud--Schreyer--Weyman Ulrich existence problem},
\href{https://arxiv.org/abs/2609.02718v1}{\mbox{arXiv:2609.02718v1}} (2026).
\bibitem[An2]{An2} C.~Anghel, \emph{Polarized varieties without
arithmetically Cohen--Macaulay bundles and section rings without graded
maximal Cohen--Macaulay modules in characteristic zero},
\href{https://arxiv.org/abs/2609.15589v1}{\mbox{arXiv:2609.15589v1}} (2026).
\bibitem[An3]{An3} C.~Anghel, \emph{The recent counterexamples to the
Eisenbud--Schreyer--Weyman Ulrich problem (2003) and to Hochster's small
Cohen--Macaulay conjecture (1973): a survey, with a generalization to
arbitrary dimension}, \href{https://arxiv.org/abs/2610.30027v1}{\mbox{arXiv:2610.30027v1}} (2026).
\bibitem[AC]{Polygons}
C.~Anghel and F.~Chindea,
\emph{Boij--S\"oderberg and Harder--Narasimhan polygons of vector
bundles on projective space},
\href{https://arxiv.org/abs/2611.15790v2}{\mbox{arXiv:2611.15790v2}} (2026).
\bibitem[I]{PaperI}
C.~Anghel and F.~Chindea,
\emph{Geometric obstructions to lim Cohen--Macaulay sequences},
\href{https://arxiv.org/abs/2611.41725v1}{\mbox{arXiv:2611.41725v1}} (2026).
\bibitem[S1]{Sone}
C.~Anghel and F.~Chindea,
\emph{Euler defects, saturation and rational action corrections},
Supplement~1 to this article (2026),
\path{anc/Euler_defects_supplement.pdf}.
\bibitem[S2]{Stwo}
C.~Anghel and F.~Chindea, \emph{Candidate families and an exact
countertest for weakly lim Cohen--Macaulay sequences},
Supplement~2 to this article (2026),
\path{anc/Examples_and_countertests.pdf}.
\bibitem[BBG]{BBG}
T.~Bauer, G.~Blachar and B.~Greenfeld,
\emph{Rank-stability of polynomial equations},
Int. Math. Res. Not. IMRN \textbf{2025}, no.~13,
\href{https://doi.org/10.1093/imrn/rnaf173}{rnaf173}.
Numbering as in \href{https://arxiv.org/abs/2401.04676v2}{\mbox{arXiv:2401.04676v2}}.
\bibitem[BHM]{BHM} B.~Bhatt, M.~Hochster and L.~Ma,
\emph{Lim Cohen--Macaulay sequences of modules}, J. Reine Angew. Math.
\textbf{835} (2026), \href{https://doi.org/10.1515/crelle-2026-0021}{111--169}.
Numbering follows \href{https://arxiv.org/abs/2410.18372v2}{\mbox{arXiv:2410.18372v2}}.
\bibitem[Ch]{Ch}
L.~Chen, \emph{A local cohomology obstruction to small
Cohen--Macaulay modules},
\href{https://arxiv.org/abs/2609.24142v1}{\mbox{arXiv:2609.24142v1}} (2026).
\bibitem[HL]{HL}
D.~Huybrechts and M.~Lehn,
\emph{The geometry of moduli spaces of sheaves},
second edition, \href{https://doi.org/10.1017/CBO9780511711985}{Cambridge University Press, 2010}.
\bibitem[Ho]{Ho}
M.~Hochster, \emph{Homological conjectures and lim Cohen--Macaulay
sequences}, in \emph{Homological and Computational Methods in
Commutative Algebra}, Springer INdAM Series \textbf{20}, Springer,
Cham, 2017,
\href{https://doi.org/10.1007/978-3-319-61943-9_11}{173--197}.
Numbering follows the
\href{https://sites.lsa.umich.edu/hochster/wp-content/uploads/sites/1337/2024/08/DSlim2.pdf}{author's manuscript of 1 June 2017}.
\bibitem[Hor]{Hor}
G.~Horrocks, \emph{Vector bundles on the punctured spectrum of a local
ring}, \href{https://doi.org/10.1112/plms/s3-14.4.689}{Proc. London Math. Soc. (3) \textbf{14} (1964), 689--713}.
\bibitem[J]{J}
A.~Jiang (contributor), \emph{Nonexistence of lim Cohen--Macaulay
modules following \textup{[Che26]} and \textup{[Ang26]}},
\href{https://hexagonmath.org/2610.00465v1}{Hexagon 2610.00465v1}
(22 October 2026); labelled there as primarily AI-generated, not peer
reviewed.
\bibitem[Ma]{Ma}
L.~Ma, \emph{Lim Ulrich sequences and Lech's conjecture},
Invent. Math. \textbf{231} (2023), no.~1, \href{https://doi.org/10.1007/s00222-022-01149-2}{407--429}.
Numbering as in \href{https://arxiv.org/abs/2005.02338v2}{\mbox{arXiv:2005.02338v2}}.
\bibitem[OAI]{OAI}
OpenAI, \emph{A complete local domain without a small Cohen--Macaulay
module}, \href{https://github.com/openai/math/blob/main/preprints/A-Complete-Local-Domain-Without-a-Small-Cohen-Macaulay-Module-September-23-2026/paper.pdf}{manuscript of 23 September 2026}, produced by an AI model, not peer
reviewed.
\bibitem[Stacks]{Stacks}
The Stacks Project Authors, \emph{The Stacks Project},
Tags \href{https://stacks.math.columbia.edu/tag/01YS}{01YS},
\href{https://stacks.math.columbia.edu/tag/077G}{077G},
\href{https://stacks.math.columbia.edu/tag/0AAK}{0AAK} and
\href{https://stacks.math.columbia.edu/tag/0C23}{0C23}.
\bibitem[Xie]{Xie} L.~Xie, \emph{On an instance of the small
Cohen--Macaulay conjecture II}, Bull. London Math. Soc. \textbf{58}
(2026), \href{https://doi.org/10.1112/blms.70545}{e70545}.
\href{https://arxiv.org/abs/2608.10962}{\mbox{arXiv:2608.10962}}.
\bibitem[Yh]{Yh} F.~C.~Yhee, \emph{Ulrich modules and weakly lim Ulrich
sequences do not always exist}, Forum Math. Sigma \textbf{11} (2023),
\href{https://doi.org/10.1017/fms.2023.68}{e71}.
\href{https://arxiv.org/abs/2104.05766}{\mbox{arXiv:2104.05766}}.
\end{thebibliography}
\end{document}